%% file: spectral-estimate-GMSZZ.tex
\documentclass[10pt,reqno]{amsart}
\usepackage[a4paper,margin=26mm,headheight=14pt]{geometry}
\usepackage[T1]{fontenc}
\usepackage{lmodern}
\usepackage[expansion=false]{microtype}
\usepackage{amssymb,mathrsfs}
\usepackage{tikz,float}
\usepackage{enumerate}
\usepackage{comment}
\usepackage[hidelinks]{hyperref}
\usepackage{pgfplots}
\pgfplotsset{compat=1.18}
\usetikzlibrary{arrows.meta,calc,patterns}

\newcommand{\norm}[1]{\left\lVert#1\right\rVert}

\usepackage{booktabs}
\allowdisplaybreaks[2]
\numberwithin{equation}{section}
\newtheorem{theorem}{Theorem}[section]
\newtheorem{proposition}[theorem]{Proposition}
\newtheorem{lemma}[theorem]{Lemma}

\newtheorem{corollary}[theorem]{Corollary}

\newtheorem{remark}{Remark}
\newcommand{\R}{\mathbb R}
\DeclareMathOperator{\Vol}{Vol}
\title[Dirichlet eigenfunctions on the $d$-dimensional ball]{Quasimodes estimates on the ball}

\author[H. Guo]{Huanqing Guo}
	\address{Huanqing Guo
		\newline \indent The Graduate School of China Academy of Engineering Physics, Beijing, 100088,\  China}
	\email{guohuanqing23@gscaep.ac.cn}

\author[C. Miao]{Changxing Miao}
\address{Changxing Miao
\newline \indent  School of Mathematics and Physics, University of Science and Technology Beijing, Beijing 100083, China}
\email{miao\_changxing@ustb.edu.cn, miao\_changxing@iapcm.ac.cn}

\author[Y. Song]{Yilin Song}
	\address{Yilin Song
		\newline \indent The Graduate School of China Academy of Engineering Physics, Beijing, 100088,\  China}
	\email{songyilin21@gscaep.ac.cn}

	\author[R. Zhang]{Ruixiao Zhang}
	\address{Ruixiao Zhang
		\newline \indent Department of Mathematics,
		Northeastern University, Shenyang, 110819, People's Republic of China.}
	\email{zhangrx@mail.neu.edu.cn}
	
	\author[J. Zheng]{Jiqiang Zheng}
	\address{Jiqiang Zheng
		\newline \indent Institute of Applied Physics and Computational Mathematics, Beijing, 100088, China.
		\newline\indent National Key Laboratory of Computational Physics, Beijing, 100088, China}
	\email{zheng\_jiqiang@iapcm.ac.cn, zhengjiqiang@gmail.com}	
	
\begin{document}
\begin{abstract}
We establish sharp $L^p$ estimates for eigenfunctions and spectral clusters of the Dirichlet Laplacian on the
$d$-dimensional unit ball, $d\geq3$, for the full range
$2\leq p\leq\infty$.
In particular, we prove the endpoint estimate
\[
\|\chi_\lambda f\|_{L^{\frac{6d+4}{3d-4}}(\Omega)}
\lesssim \lambda^{\frac{3d-2}{2(3d+2)}}\|f\|_{L^2(\Omega)}.
\]
where $\chi_\lambda$ denotes the spectral projector onto the frequency interval $[\lambda,\lambda+1]$.
These bounds give the exponents conjectured by Smith and Sogge \cite{SmithSogge2007}.   The key ingredient in our proof is to exploit the angular oscillation
to gain almost orthogonality in the radial summation through a 
translation in an angular variable.
After a dyadic decomposition of the radial factors according to the turning
points, we combine this almost orthogonality with a vector-valued
bilinear oscillatory integral estimate to obtain the desired bound.
\end{abstract}

\maketitle

\section{Introduction}
The infinite spherical well is the $d$-dimensional spherically symmetric analog of the 1d infinite square well. Its potential is defined by
\[
V(r)=\begin{cases} 0, & \text{if } r\le1\\\infty, & \text{if } r>1\end{cases}
\]
Its Hamiltonian is  characterized by the Dirichlet Laplacian on the $d$-dimensional ball $\Omega=\{x\in\R^d:|x|<1\}$, $d\geq3$, with the wavefunction vanishing at the boundary. We denote by $-\Delta_\Omega$ the Dirichlet Laplacian on $\Omega$. Under the polar coordinates $x=(x_1,\ldots,x_d)=r\omega$, $r\in [0,+\infty)$ and $\omega\in \mathbb{S}^{d-1}$, we can verify that
\begin{equation*}
	\Delta_{\Omega} = \frac{\partial^2}{\partial r^2} + \frac{d-1}{r}\frac{\partial}{\partial r} + \frac{1}{r^2}\Delta_{\mathbb{S}^{d-1}}.
\end{equation*}
Here, $\Delta_{\mathbb{S}^{d-1}}$ denotes the Laplace-Beltrami operator on $\mathbb{S}^{d-1}$. Since the potential is spherically symmetric, the wavefunction separates into angular and radial parts.  Indeed, an orthonormal eigenbasis of the Dirichlet Laplacian in $L^2(\Omega)$ is given by
\begin{equation}\label{equ:enkdef}
	e_{n,k}^{m}(r\omega)=R_{n,k}(r)Y_{n,m}(\omega),\,\,\,
	R_{n,k}(r)=a_{n,k}r^{-\frac{d-2}{2}}J_\nu(\lambda_{n,k}r),
\end{equation}
where the associated eigenfunction satisfies
\begin{equation}\label{eq:dirichlet}
	-\Delta_\Omega e_{n,k}^{m}=\lambda_{n,k}^{\,2}e_{n,k}^{m},\,\,\,
	e_{n,k}^{m}|_{\partial\Omega}=0.
\end{equation}
Here, $\lambda_{n,k}:=j_{\nu,k}$ is the $k$-th positive zero of the Bessel function $J_\nu$ with $\nu=n+\frac{d-2}{2}$.
Let $E_n$ be the space of spherical harmonics of degree $n$ in $L^2(\mathbb S^{d-1})$ and set
\[
 N_n:=\dim E_n=\frac{(2n+d-2)(n+d-3)!}{n!(d-2)!}.
\]
Here $\{Y_{n,m}\}_{m=n+1-N_n}^n$ is an orthonormal basis of $E_n$.
We choose $a_{n,k}>0$ so that $\|e_{n,k}^m\|_{L^2(\Omega)}=1$.
For fixed $(n,k)$ the $N_n$ manys of $m$ give orthogonal modes with the
same energy $\lambda_{n,k}^2$. In particular, for $d=3$, we have
$N_n=2n+1$ and $-n\leq m\leq n$. The three quantum numbers are the angular
degree $n$, the radial index $k$ and the magnetic quantum number $m$.

In this paper, we are mainly interested in the behavior of these wave functions given in \eqref{equ:enkdef}. In particular, we shall concern about the $L^p$  norms of eigenfunctions. The fundamental result of Sogge \cite{Sog88} states that
\begin{align}
	\label{eigenboundreview}
	\|f\|_{L^p(M)}\leq C \lambda^{\gamma(d,p)}\|f\|_{L^2(M)},\,\,\, -\Delta_g f=\lambda^2 f, 
\end{align}
where   $M$ is a $d$-dimensional smooth, connected and compact manifold without boundary and $\gamma(d,p)$ is given by
\begin{equation}
	\label{eq:convexity bound}
	\gamma(d,p)=
\begin{cases}
	\frac{d-1}{2}\left(\frac{1}{2}-\frac{1}{p}\right), \ &\mbox{if}\quad 2\leq p\leq \frac{2(d+1)}{d-1},\\
	d\left(\frac{1}{2}-\frac{1}{p}\right)-\frac{1}{2}, \ &\mbox{if}\quad p\geq\frac{2(d+1)}{d-1}.
\end{cases}
\end{equation}
These exponents were shown to be optimal by Sogge \cite{Sog86} on the standard spheres. It turns out that the behavior of eigenfunction over manifolds with boundary is quite different 
and much more complicated compared to the boundaryless case. 
In dimension two, Grieser \cite{Grieser1992} proved that the same  exponents as \eqref{eq:convexity bound} 
remain valid near geodesically concave boundary points, 
while near strictly convex boundary the eigenfunction bounds  must be enlarged.
Indeed, in the unit disk the classical Rayleigh whispering-gallery modes
provide eigenfunctions with $ \|f\|_{L^6(\Omega)}\gtrsim\lambda^{\frac29}\|f\|_{L^2(\Omega)} $ 
whereas \eqref{eq:convexity bound} gives $\gamma(2,6)=1/6$.
For manifolds with boundary the conjectured exponent is
\begin{equation}
	\label{eq:frequency-exponent}
	\mu(d,p)=
	\begin{cases}
		\left(\frac16+\frac{d-1}{2}\right)\left(\frac12-\frac1p\right), \ &\mbox{if}\quad 2\leq p\leq q_d,\\
		d\left(\frac12-\frac1p\right)-\frac12, \ &\mbox{if}\quad q_d\leq p\leq\infty,
	\end{cases}\qquad q_d=\frac{6d+4}{3d-4}.
\end{equation}
The following theorem verifies this eigenfunction estimate on the unit ball.
\begin{theorem}\label{thm:frequency}
For every $n\in\mathbb N_0$, $k\in\mathbb N$, $c=(c_m)_{m=n+1-N_n}^{n}\in\mathbb C^{N_n}$, 
and $2\leq p\leq\infty$, we have
\begin{equation}\label{eq:frequency-bound}
\Big\|\sum_{m=n+1-N_n}^{n} c_m e_{n,k}^{m}\Big\|_{L^p(\Omega)}
\lesssim_p \lambda_{n,k}^{\mu(d,p)}
\Big(\sum_{m=n+1-N_n}^{n}|c_m|^2\Big)^{1/2}.
\end{equation}
\end{theorem}

\begin{remark}The corresponding positive-frequency Neumann modes have the form
\begin{gather}
 \tilde e_{n,k}^{m}(r\omega)
 =\tilde a_{n,k}r^{-\frac{d-2}{2}}J_\nu(\tilde\lambda_{n,k}r)Y_{n,m}(\omega),
 \,\,\, \nu=n+\tfrac{d-2}{2},\quad
 \|\tilde e_{n,k}^{m}\|_{L^2(\Omega)}=1,
 \label{eq:N-eigenfunction}
\end{gather}
where $\tilde\lambda_{n,k}$   is the $k$-th positive zero of the following equation
\begin{equation}\label{eq:N-frequency-equation}
 sJ_\nu'(s)-\frac{d-2}{2}J_\nu(s)=0.
\end{equation}
The Neumann mode in \eqref{eq:N-eigenfunction} has the same angular factor as its Dirichlet counterpart $e_{n,k}^{m}$. We believe the eigenfunction estimate still holds for Neumann boundary condition.  We leave it for interesting readers.
\end{remark}

Theorem~\ref{thm:frequency} controls arbitrary linear combinations of modes with fixed $(n,k)$. For quasi-modes \cite{Sogge-Zelditch} or approximate eigenfunctions, Smith and Sogge \cite{SmithSogge2007} conjectured the following sharp spectral projection estimate
\begin{equation}\label{eq:CS-spectral}
	\norm{\chi_\lambda f}_{L^q(M)}\lesssim \lambda^{\mu(d,q)}\norm{f}_{L^2(M)},
\end{equation}
where $\chi_\lambda$ denotes the spectral projector onto frequencies $[\lambda,\lambda+1]$. In the same paper, they proved \eqref{eq:CS-spectral} in dimension two. We prove the sharp $L^p$ spectral cluster estimate on the $d$-dimensional unit ball, $d\geq3$.
	
\begin{theorem}\label{thm:spectral-projection}
For every $\lambda\geq1$, $f\in L^2(\Omega)$ and $2\leq p\leq\infty$,
we have the sharp spectral projection estimate
\begin{equation}\label{eq:main}
 \|\chi_\lambda f\|_{L^p(\Omega)}
 \lesssim_p\lambda^{\mu(d,p)}\|f\|_{L^2(\Omega)},
\end{equation}
where $\chi_\lambda=\mathbf1_{[\lambda,\lambda+1]}(\sqrt{-\Delta_\Omega})$.
\end{theorem}

After completing this paper, we learned of two independent works carried out in parallel with ours.
For the isotropic Friedlander model in dimension $d\geq3$, Masserini \cite[Theorem 1.2]{Mas} proves  a smoothed spectral projector version of \eqref{eq:main}, with an $\epsilon$-loss.  
 Ivanovici and Planchon \cite{IP-ball} established
the same spectral projection estimates on the unit ball and
also treated the isotropic Friedlander model.  The proofs in \cite{IP-ball} and the present paper both
make use of bilinear restriction estimates. The main difference lies
in the way of exploiting the interaction between the radial
and angular oscillations. On the ball, Ivanovici and Planchon
make use of the localization of the azimuthal frequencies of
spherical harmonics relative to their degrees, see
\cite[Sections~9 and~10]{IP-ball}. In our argument, we introduce
an additional modulation together with a common translation
in the angular variable to exploit the angular oscillations
in estimating the radial sum. More precisely, in the proof of
Proposition~\ref{prop:moment}, we first use the oscillation in
$\tau$ to localize $n-m$ and then exploit the radial oscillation
to separate the values of $n+m$.
 We  expect that our argument will
be useful in exploiting the interaction between the normal
and tangential oscillations on general smooth bounded
domains, where separation of variables is no longer available. This will be addressed elsewhere.

The paper is organized as follows.
Section~\ref{sec:pre} collects facts about Bessel functions.
In Section~\ref{sec:PT1}, we prove Theorem~\ref{thm:frequency} and give
the examples that show sharpness. Section~\ref{sec:heuristics} describes
the WKB approximation and the geometry of the spectral window.
In Section~\ref{sec:spectral-projection}, we prove
Theorem~\ref{thm:spectral-projection}, assuming Proposition~\ref{sp:prop:shell}.
In Section~\ref{sec:shell}, we prove Proposition~\ref{sp:prop:shell} by combining the radial estimate (Proposition \ref{prop:moment}) and angular
estimates (Proposition \ref{lem:caps}) at $q=q_d$. In Appendix \ref{sec:common-phase}, we prove 
a vector-valued bilinear estimate for oscillatory integrals.

\subsection*{Acknowledgments}
\begingroup\emergencystretch=4em
C. Miao was supported by the National Key R\&D program of China, No. 2022YFA1005700 and NSFC Grants 12371095 and 12531005. J. Zheng was supported by  National key R\&D program of China, No. 2021YFA1002500 and  NSFC Grants 12671284 and 12626202.\par\endgroup

\subsection*{Declaration of AI Use} ChatGPT 6 Astra was used to 
assist in the proof of vector-valued bilinear restriction estimate which is based Tao's argument  \cite{Tao}. The authors also used LLMs  for language editing and for checking proofs. The authors reviewed all AI-assisted revisions and take full
responsibility for the mathematical content and conclusions of the paper.

\section{Preliminaries}\label{sec:pre}
\label{sec:preliminaries}
We first recall the classical identities and asymptotic formulas for
Bessel functions in  \cite{DLMF}.
Throughout the paper, unless otherwise stated, we may assume that $\nu=n+\frac{d-2}{2}$, $n\in\mathbb N_0$. 

We denote by $\Gamma$  the classical Gamma function. The first and second kind Bessel functions are two linearly independent solutions of the following  Bessel equation 
\begin{equation}\label{eq:bessel-ode}
 s^2F''+sF'+(s^2-\nu^2)F=0.
\end{equation}
In particular, we take the first-kind Bessel function $J_\nu$ as,
\begin{equation}\label{eq:series}
 J_\nu(s)=\frac{(s/2)^\nu}{\Gamma(\nu+1)}
 \sum_{\ell=0}^\infty
 \frac{(-s^2/4)^\ell\Gamma(\nu+1)}{\ell!\,\Gamma(\nu+\ell+1)}.
\end{equation}
For the case that  $\nu$ is not an integer,  the second-kind Bessel function $Y_\nu$ can be expressed  by
 \begin{equation}\label{eq:prelim-Y-connection}
 Y_\nu(s)=\frac{\cos(\pi\nu)J_\nu(s)-J_{-\nu}(s)}{\sin(\pi\nu)}.
\end{equation}
For integral orders $\nu\in\Bbb N$, $Y_\nu$ is defined by the continuous limit in $\nu$.

Define the modulus function by
\begin{equation}\label{eq:modulus-definition}
 M_\nu(s):=\bigl(J_\nu(s)^2+Y_\nu(s)^2\bigr)^{\tfrac12}>0
\end{equation}
and the real continuous phase by
\begin{equation}\label{eq:phase-definition}
 J_\nu(s)+iY_\nu(s)=M_\nu(s)e^{i\theta_\nu(s)},\,\,\,
 \lim_{s\to0+}\theta_\nu(s)=-\frac\pi2.
\end{equation}
Equivalently, we have $J_\nu=M_\nu\cos\theta_\nu$ and
$Y_\nu=M_\nu\sin\theta_\nu$. Then, the Wronskian of \eqref{eq:bessel-ode} gives
\begin{equation}\label{eq:phase-derivative}
\theta_\nu'(s)=\frac2{\pi sM_\nu(s)^2}>0.
\end{equation}
For every positive $\nu$, the following statements hold for $0<s\leq\nu$,
\begin{equation}
\label{eq:turning-signs}
J_\nu(s)>0,\,\,\, J_\nu'(s)>0,\,\,\, Y_\nu(s)<0.
\end{equation}
Consequently,
\begin{equation}
\label{eq:phase-at-turning}
-\frac\pi2<\theta_\nu(\nu)<0.
\end{equation}
Moreover, for $\nu\geq\frac12$ and $s>0$,
\begin{equation}\label{eq:phase-speed}
M_\nu(s)^2\geq\frac2{\pi s},\,\,\, 0<\theta_\nu'(s)\leq1.
\end{equation}

We denote the $k$-th positive zero of $J_\nu$ by $j_{\nu,k}$, so that
$\lambda_{n,k}=j_{n+\tfrac{d-2}{2},k}$. We denote by $\operatorname{Ai}(x)$  the
standard Airy function of the first kind, decaying at $+\infty$ and can be represented as
$$\operatorname{Ai}(x) =\frac{1}{\pi}\int_0^\infty \cos\Bigl(\frac{t^3}{3}+xt\Bigr)\,dt, \,\,\, x\in\mathbb R.$$
 Its rescaled negative zeros are denoted by
\begin{equation}\label{eq:prelim-Airy-zeros}
 0<\alpha_1<\alpha_2<\cdots,\,\,\,
 \operatorname{Ai}(-2^{\frac13}\alpha_k)=0.
\end{equation}

\begin{lemma}\label{lem:classical-zeros}
Let $\nu=n+\frac{d-2}{2}$, $n\geq0$. The positive zeros of $J_\nu$ form an
infinite sequence of simple zeros $j_{\nu,1}<j_{\nu,2}<\cdots$.
\begin{itemize}
      \item[(a)] For $k\geq1$, $\theta_\nu(j_{\nu,k})=\left(k-\frac12\right)\pi$, $j_{\nu,k}\geq\pi k$ and for every $m\geq1$, $j_{\nu,m+1}-j_{\nu,m}\geq\pi$.
      \item[(b)] The zeros satisfy $j_{\nu,k}<j_{\nu+1,k}<j_{\nu,k+1}$. For each fixed $k$, $j_{\nu,k}$ is strictly increasing for $\nu>0$.
      \item[(c)] For every real $\nu>0$ and every $k\geq1$, we have
      \begin{equation}
            \label{eq:prelim-Qu-Wong}
            \nu+\alpha_k\nu^{\frac13}<j_{\nu,k}<\nu+\alpha_k\nu^{\frac13}+\frac3{10}\alpha_k^2\nu^{-\frac13}.
      \end{equation}
      \item[(d)] For $k\geq1$, the following estimates hold uniformly
      \begin{equation}\label{eq:zeros-two-ranges}
      j_{\nu,k}-\nu\sim
      \begin{cases}
      \nu^{\frac13}k^{\frac23},&1\leq k\leq\nu,\\
      k,&k\geq\nu.
      \end{cases}
      \end{equation}
      In particular, $j_{\nu,k}\sim\nu$ if $1\leqslant k\leqslant \nu$ and $j_{\nu,k}\sim k$ if $k\geqslant \nu$.
      \item[(e)] For $m\geq1$, the following estimates hold uniformly
      \begin{gather}
      j_{\nu,m+1}\sim j_{\nu,m},\,\,\,
      j_{\nu,m+1}-\nu\sim j_{\nu,m}-\nu,
      \label{eq:consecutive-comparisons}\\
      j_{\nu,m+1}-j_{\nu,m}
      \sim\frac{j_{\nu,m}}{\sqrt{j_{\nu,m}^2-\nu^2}}
      \sim1+(\nu/m)^{\frac13}.
      \label{eq:zero-spacing}
      \end{gather}
      \end{itemize}
\end{lemma}

\begin{proof}
(a) For fixed $\nu>0$, by \cite{DLMF}, we have
\[
 M_\nu(s)^2=\frac{2}{\pi s}(1+O_\nu(s^{-2})),\qquad s\to\infty .
\]
Hence \eqref{eq:phase-derivative} implies that $\theta_\nu'(s)\to1$
as $s\to\infty$. Since $\theta_\nu$ is strictly increasing from
$-\frac{\pi}{2}$ to $+\infty$, the positive zeros of
$J_\nu=M_\nu\cos\theta_\nu$ are the unique solutions of
$\theta_\nu(s)=(k-\frac12)\pi$.
They are simple by \eqref{eq:phase-derivative}, and
\eqref{eq:turning-signs} gives $j_{\nu,1}>\nu$.
Moreover,
      \[\pi k=\theta_\nu(j_{\nu,k})-\theta_\nu(0+)=\lim_{\varepsilon\to0+}\int_\varepsilon^{j_{\nu,k}}\theta_\nu'(s)\,ds \leq j_{\nu,k}.\]
     
     Finally, \eqref{eq:phase-speed} gives
      \[\pi=\theta_\nu(j_{\nu,m+1})-\theta_\nu(j_{\nu,m})=\int_{j_{\nu,m}}^{j_{\nu,m+1}}\theta_\nu'(s)\,ds\leq j_{\nu,m+1}-j_{\nu,m}.\]

      (b) and (c) are classical results. The interlacing and order monotonicity can be found in \cite{DLMF}. 
      The inequalities in (c) are proved by Qu and Wong~\cite{QuWong}.

      (d) The case $\nu=\tfrac12$ follows directly from
$j_{\frac12,k}=\pi k$.  Hence, it remains to consider  $\nu\geq1$.
For the zeros $\alpha_k$ defined in \eqref{eq:prelim-Airy-zeros},
the Airy-zero formulas
\cite{DLMF} give
\begin{equation}\label{eq:prelim-Airy-zero-growth}
 \alpha_k=2^{-\frac13}
 \left[\frac{3\pi}{2}\left(k-\frac14\right)\right]^{\frac23}
 \bigl(1+O(k^{-2})\bigr),\,\,\, k\to\infty.
\end{equation}
Thus $\alpha_k\sim k^{\frac23}$ for all $k\geq1$.
As a consequence of (c), for $1\leq k\leq\nu$, we obtain
\begin{align*}
 \nu^{\frac13}k^{\frac23}
 &\lesssim j_{\nu,k}-\nu
 \lesssim\nu^{\frac13}k^{\frac23}+\nu^{-\frac13}k^{\frac43}=\nu^{\frac13}k^{\frac23}\bigl(1+(k/\nu)^{\frac23}\bigr)
 \leq2\nu^{\frac13}k^{\frac23}.
\end{align*}
For $k\geq\nu$, since $\nu\leq\lceil\nu-\frac12\rceil+\frac12$ and
$\lceil\nu-\frac12\rceil\leq k$, repeated interlacing and the order monotonicity give
\begin{align*}
 \pi k\leq j_{\nu,k}
 &\leq j_{\lceil\nu-\frac12\rceil+\frac12,k}
 <j_{\frac12,k+\lceil\nu-\frac12\rceil}=\pi\Big(k+\left\lceil\nu-\frac12\right\rceil\Big),
\end{align*}
and hence
\[
 (\pi-1)k\leq\pi k-\nu\leq j_{\nu,k}-\nu
 <\pi\left(k+\left\lceil\nu-\frac12\right\rceil\right)-\nu
 \leq2\pi k.
\]
This estimate together with the bound for $1\leq k\leq \nu$ yields
\eqref{eq:zeros-two-ranges}.

(e) Notice that
\[
 \nu+m+1\sim\nu+m,\,\,\,
 \nu^{\frac13}(m+1)^{\frac23}+m+1
 \sim\nu^{\frac13}m^{\frac23}+m,
\]
we prove \eqref{eq:consecutive-comparisons}.

For $u(s):=s^{\frac12}J_\nu(s)$,
\eqref{eq:bessel-ode} can be reformulated as
\begin{equation}
      \label{eq:prelim-transformed-ode}
      u''(s)+\left(1-\frac{\nu^2-\frac14}{s^2}\right)u(s)=0.
\end{equation}
Notice that
\[
 \nu^2-\frac14
 =\left(n+\frac{d-2}{2}\right)^2-\frac14
 \geq0.
\]
The coefficient in \eqref{eq:prelim-transformed-ode}
is positive and nondecreasing on $[j_{\nu,m},j_{\nu,m+1}]$. By the Sturm  comparison theorem \cite{Watson},
we obtain
\begin{equation}\label{eq:prelim-Sturm-spacing}
 \frac{\pi j_{\nu,m+1}}
 {\sqrt{j_{\nu,m+1}^2-\nu^2+\frac14}}
 \leq j_{\nu,m+1}-j_{\nu,m}
 \leq\frac{\pi j_{\nu,m}}
 {\sqrt{j_{\nu,m}^2-\nu^2+\frac14}}.
\end{equation}
By \eqref{eq:zeros-two-ranges} and \eqref{eq:consecutive-comparisons},
we deduce that
\begin{gather*}
 j_{\nu,m}^2-\nu^2
 =(j_{\nu,m}-\nu)(j_{\nu,m}+\nu)\gtrsim\nu^{\frac43}\gtrsim1,\\
 j_{\nu,m+1}^2-\nu^2
 =(j_{\nu,m+1}-\nu)(j_{\nu,m+1}+\nu)
 \sim j_{\nu,m}^2-\nu^2.
\end{gather*}
Thus, both bounds in \eqref{eq:prelim-Sturm-spacing} are comparable
to $j_{\nu,m}/\sqrt{j_{\nu,m}^2-\nu^2}$. Finally, \eqref{eq:zeros-two-ranges} implies
\[
 \frac{j_{\nu,m}}{\sqrt{(j_{\nu,m}-\nu)(j_{\nu,m}+\nu)}}
 \sim\begin{cases}
 (\nu/m)^{\frac13},&1\leq m\leq\nu,\\
 1,&m\geq\nu,
 \end{cases}
 \sim1+(\nu/m)^{\frac13}.
\]
This relation implies \eqref{eq:zero-spacing}.
\end{proof}

\section{Proof of Theorem \ref{thm:frequency} }
\label{sec:PT1}
For $n\in\mathbb N_0$, let $E_n:=\ker(-\Delta_{\mathbb S^{d-1}}-n(n+d-2))$,
and let $\{Y_{n,m}\}_{m=n+1-N_n}^{n}$ be the orthonormal basis fixed in \eqref{equ:enkdef}.
For each $k\geq1$ the eigenfunction $e_{n,k}^m$ can be expanded by
\begin{equation}\label{eq:eigenbasis}
	e_{n,k}^{m}(r\omega)=R_{n,k}(r)Y_{n,m}(\omega),
	\,\,\, n+1-N_n\leq m\leq n.
\end{equation}
We have the following properties
\begin{equation}\label{eq:addition-formula}
 \sum_{m=n+1-N_n}^{n}Y_{n,m}(\omega)\overline{Y_{n,m}(\omega')}
 =\frac{N_n}{|\mathbb S^{d-1}|}P_n(\omega\cdot\omega'),
 \,\, P_n(t)=\frac{C_n^{\frac{d-2}{2}}(t)}{C_n^{\frac{d-2}{2}}(1)},
\end{equation}
where $C_n^{\frac{d-2}{2}}$ is the Gegenbauer polynomial of degree $n$.
In particular,
\begin{equation}\label{eq:addition}
 \sum_{m=n+1-N_n}^{n}|Y_{n,m}(\omega)|^2
 =\frac{N_n}{|\mathbb S^{d-1}|}
 \sim(n+1)^{d-2}.
\end{equation}
Indeed, the left side is rotation invariant and its integral over $\mathbb S^{d-1}$
equals $N_n$. The latter is the difference of the dimensions of
the homogeneous polynomials of degrees $n$ and $n-2$ on $\mathbb R^d$.

For $H_n\in E_n$ with $\norm{H_n}_{L^2(\mathbb S^{d-1})}=1$, Sogge \cite{Sog88} proved the following eigenfunction estimate
\begin{equation}\label{eq:sogge}
 \|H_n\|_{L^p(\mathbb S^{d-1})}\lesssim_p(n+1)^{\gamma(d-1,p)},
\end{equation}
Fix $n\geq0$, $k\geq1$, and coefficients $c_m\in\mathbb C$ for $n+1-N_n\leq m\leq n$. Put
\[
H_n=\sum_{m=n+1-N_n}^{n}c_mY_{n,m},\,\,\,
u=\sum_{m=n+1-N_n}^{n}c_m e_{n,k}^{m}.
\]
By \eqref{equ:enkdef}, we can write
\begin{align*}
	u(r\omega)&=a_{n,k}r^{-\frac{d-2}{2}}J_\nu(\lambda_{n,k}r)H_n(\omega).
\end{align*}
Its $L^2$ norm enjoys 
\begin{align*}
  	\|u\|_{L^2(\Omega)}&=\|H_n\|_{L^2(\mathbb S^{d-1})}
	=\Bigl(\sum_{m=n+1-N_n}^{n}|c_m|^2\Bigr)^{1/2}.
\end{align*}
Theorem~\ref{thm:frequency} states that for $2\le p\le\infty$,
\begin{equation}\label{eq:single}
	\|u\|_{L^p(\Omega)}
	\lesssim_p\lambda_{n,k}^{\mu(d,p)}
	\Big(\sum_{m=n+1-N_n}^{n}|c_m|^2\Big)^{1/2}.
\end{equation}
For a single mode $u$, interference occurs between different angular modes $Y_{n,m}$ for $m\in \{n+1-N_n,\cdots,n\}$, which is dealt with by Sogge's eigenfunction estimate \eqref{eq:sogge}.
Hence, the main difficulty in the proof of eigenfunction estimate lies in the radial part $R_{n,k}$. This is exactly what we shall do in this section.

\subsection{The properties of \texorpdfstring{$R_{n,k}$}{the radial factor}}
To estimate the radial factor $R_{n,k}$ of the modes $e_{n,k}^{m}$, we need
uniform control of the modulus $M_\nu(s)$ and the phase derivative
$\theta_\nu'(s)$.

\begin{lemma}
	\label{lem:modulus}
	Uniformly for $s\geq\nu\geq\frac12$, we have
	\begin{equation}\label{eq:modulus}
		M_\nu(s)\sim\bigl(s^2-\nu^2+\nu^{4/3}\bigr)^{-1/4},
		\quad
		s\theta_\nu'(s)=\frac{2}{\pi M_\nu(s)^2}
		\sim\sqrt{s^2-\nu^2+\nu^{4/3}}.
	\end{equation}
	In particular,
	\begin{equation}\label{eq:modulus-ranges}
		M_\nu(s)\sim
		\begin{cases}
			\nu^{-1/3},&\nu\leq s\leq j_{\nu,1},\\[3pt]
			(s^2-\nu^2)^{-1/4},&s>j_{\nu,1},
		\end{cases}
		\,\,
		\theta_\nu'(s)\sim
		\begin{cases}
			\nu^{-1/3},&\nu\leq s\leq j_{\nu,1},\\[3pt]
			\dfrac{\sqrt{s^2-\nu^2}}{s},&s>j_{\nu,1}.
		\end{cases}
	\end{equation}
\end{lemma}

\begin{proof}
	We use two classical monotonicity properties of the Bessel modulus
	\cite{Horsley}. The function $M_\nu(s)$ decreases on $(0,\infty)$,
	while $\sqrt{s^2-\nu^2}\,M_\nu(s)^2$ increases to $2/\pi$ on $(\nu,\infty)$.

	For $a=0,1$, by \cite{DLMF} we have
	\[
	\lim_{\nu\to\infty}\nu^{2/3}M_\nu(\nu+a\nu^{1/3})^2
	=2^{2/3}\bigl(\operatorname{Ai}(-2^{1/3}a)^2
	+\operatorname{Bi}(-2^{1/3}a)^2\bigr)>0.
	\]
	Let $s_\nu=\nu+\nu^{1/3}$, by continuity we have
	$M_\nu(\nu)\sim M_\nu(s_\nu)\sim\nu^{-1/3}$.

	For $\nu\leq s\leq s_\nu$, the monotonicity gives
	\[
	\nu^{-1/3}\sim M_\nu(s_\nu)\leq M_\nu(s)\leq M_\nu(\nu)\sim\nu^{-1/3}.
	\]
	For $s\geq s_\nu$, the monotonicity gives
	\[
	1\sim\sqrt{s_\nu^2-\nu^2}\,M_\nu(s_\nu)^2
	\leq\sqrt{s^2-\nu^2}\,M_\nu(s)^2<\frac2\pi.
	\]
	Combining these estimates with \eqref{eq:phase-derivative} proves
	\eqref{eq:modulus}. Finally, \eqref{eq:prelim-Qu-Wong} with $k=1$ gives
	$j_{\nu,1}\sim\nu$ and $j_{\nu,1}^2-\nu^2\sim\nu^{4/3}$,
	so that we get \eqref{eq:modulus-ranges}.
\end{proof}

For $\nu=n+\tfrac{d-2}{2}$, recall the normalized radial factor in \eqref{equ:enkdef},
\begin{equation}\label{eq:radial-normalization}
	R_{n,k}(r)=a_{n,k}r^{-\frac{d-2}{2}}J_{\nu}(\lambda_{n,k}r).
\end{equation}
We next determine $a_{n,k}$ and give the asymptotic of this normalization.
\begin{lemma}\label{lem:normalization}
	For $\lambda:=\lambda_{n,k}=j_{\nu,k}$ and $n\geq0$, it holds
	\begin{align}
		a_{n,k}
		&\sim
		\begin{cases}
			\nu^{\frac23}k^{-\frac16},&1\leq k\leq\nu,\\
			k^{\frac12},&k\geq\nu.
		\end{cases}
		\label{eq:normalization-scales}
	\end{align}
\end{lemma}

\begin{proof}
	First, we claim that for $\nu=n+\frac{d-2}{2}$ and $n\geq0$,
	\begin{equation}\label{eq:normalization-exact}
		a_{n,k}
		=\frac{\sqrt2}{|J_\nu'(\lambda)|}
		=\frac{\pi\lambda M_\nu(\lambda)}{\sqrt2}.
	\end{equation}
	By \eqref{eq:bessel-ode},
	\[
	(tJ_\nu'(t))'
	=\left(\frac{\nu^2}{t}-t\right)J_\nu(t).
	\]
	Hence,
	\begin{align*}
		\frac{d}{dt}\left[(tJ_\nu'(t))^2-(\nu^2-t^2)J_\nu(t)^2\right]
		&=2tJ_\nu(t)^2.
	\end{align*}
	The classical asymptotic shows that the expression in brackets tends to
	zero as $t\to0+$. Integrating gives
	\begin{equation}
		\label{eq:forbidden-energy-identity}
		(tJ_\nu'(t))^2-(\nu^2-t^2)J_\nu(t)^2
		=2\int_0^t rJ_\nu(r)^2\,dr\geq0.
	\end{equation}
	Therefore, \eqref{eq:forbidden-energy-identity} implies
	\begin{equation}\label{eq:normalization-integral-general}
		\int_0^1rJ_\nu(\lambda r)^2\,dr
		=\frac12\left[J_\nu'(\lambda)^2+
		\left(1-\frac{\nu^2}{\lambda^2}\right)J_\nu(\lambda)^2\right].
	\end{equation}
	At $\lambda=j_{\nu,k}$, we have
	\begin{equation}\label{eq:normalization-integral-zero}
		\int_0^1rJ_\nu(\lambda r)^2\,dr=\frac12J_\nu'(\lambda)^2.
	\end{equation}
By \eqref{eq:radial-normalization} and the normalization of $Y_{n,m}$,
\[
 1=\|e_{n,k}^m\|_{L^2(\Omega)}^2
 =a_{n,k}^2\int_0^1 r^{-(d-2)}J_\nu(\lambda r)^2 r^{d-1}\,dr
 =\frac{a_{n,k}^2}{2}J_\nu'(\lambda)^2.
\]
This proves the first formula in \eqref{eq:normalization-exact}.
For the second one, differentiating the exact phase representation gives
$J_\nu'=M_\nu'\cos\theta_\nu-M_\nu\theta_\nu'\sin\theta_\nu$.
Since $\cos\theta_\nu(\lambda)=0$ and $|\sin\theta_\nu(\lambda)|=1$,
we deduce that
	\begin{equation}\label{eq:derivative-at-zero}
		|J_\nu'(\lambda)|=M_\nu(\lambda)\theta_\nu'(\lambda)
		=\frac2{\pi\lambda M_\nu(\lambda)}.
	\end{equation}

	Now the exact formula \eqref{eq:normalization-exact} and Lemma~\ref{lem:modulus} imply
	$a_{n,k}\sim\frac{\lambda}{(\lambda^2-\nu^2)^{1/4}}.$
	If $k\leq\nu$, then Lemma \ref{lem:classical-zeros} (d) shows that $\lambda\sim\nu$ and
	$\lambda^2-\nu^2\sim\nu^{\frac43}k^{\frac23}$.
	If $k\geq\nu$, then Lemma \ref{lem:classical-zeros} shows that $\lambda\sim k$ and
	$\lambda^2-\nu^2\sim k^2$. These estimates give \eqref{eq:normalization-scales}.
\end{proof}

\begin{lemma}[Pointwise estimates for Bessel functions]
	\label{lem:bessel-forbidden}
	Let $\nu=n+\tfrac{d-2}{2}$ with $n\geq0$. For some absolute constant $c>0$, we have
	\begin{align}
		|J_\nu(s)|&\lesssim \nu^{-\frac12}e^{-c\nu}(2s/\nu)^\nu,
		&&0<s\leq\nu/2,
		\label{eq:origin-uniform}\\
		|J_\nu(s)|&\lesssim \nu^{-\frac13}
		\exp\left(-c\frac{(\nu-s)^{\frac32}}{\nu^{\frac12}}\right),
		&&\nu/2\leq s\leq\nu.
		\label{eq:forbidden-uniform}
	\end{align}
\end{lemma}

\begin{proof}
	\emph{The region $0<s\leq\nu/2$.}
	The recurrence relation for the Gamma function gives
	\[
	\frac{\Gamma(\nu+\ell+1)}{\Gamma(\nu+1)}
	=\prod_{j=1}^{\ell}(\nu+j)\geq(\nu+1)^\ell.
	\]
	Together with \eqref{eq:series}, this yields
	\begin{align}
		|J_\nu(s)|
		\leq\frac{(s/2)^\nu}{\Gamma(\nu+1)}
		\sum_{\ell=0}^\infty\frac{(s^2/(4(\nu+1)))^\ell}{\ell!}=\frac{(s/2)^\nu}{\Gamma(\nu+1)}
		\exp\left(\frac{s^2}{4(\nu+1)}\right).
		\label{eq:series-upper}
	\end{align}
	Since $s^2/(4(\nu+1))\leq\nu/16$, Stirling's inequality gives
	\[
	|J_\nu(s)|\lesssim\nu^{-\frac12}\left(\frac{es}{2\nu}\right)^\nu e^{\nu/16}
	=\nu^{-\frac12}e^{-c\nu}\left(\frac{2s}{\nu}\right)^\nu.
	\]
	This proves \eqref{eq:origin-uniform}.

	\smallskip\noindent
	\emph{The region $\nu/2\leq s\leq\nu$.}
	Since $J_\nu,J_\nu'>0$ on $(0,\nu]$ by \eqref{eq:turning-signs},
	the energy identity \eqref{eq:forbidden-energy-identity} gives
	\begin{equation}\label{eq:forbidden-log-derivative}
		\frac{J_\nu'(t)}{J_\nu(t)}
		\geq\frac{\sqrt{\nu^2-t^2}}{t},\,\,\, 0<t<\nu.
	\end{equation}
	Integrating from $s$ to $\nu$, we obtain
	\begin{equation}\label{eq:forbidden-action-bound}
		J_\nu(s)\leq J_\nu(\nu)
		\exp\left(-\int_s^\nu\frac{\sqrt{\nu^2-t^2}}{t}\,dt\right).
	\end{equation}
	For $0<t\leq\nu$, we have $\nu(\nu+t)\geq2t^2$, so
	\[
	\int_s^\nu\frac{\sqrt{\nu^2-t^2}}{t}\,dt
	\geq\int_s^\nu\sqrt{\frac{2(\nu-t)}{\nu}}\,dt
	=\frac{2\sqrt2}{3}\frac{(\nu-s)^{\frac32}}{\nu^{\frac12}}.
	\]
	For $n\geq0$, Lemma~\ref{lem:modulus} gives
	$J_\nu(\nu)\leq M_\nu(\nu)\lesssim\nu^{-\frac13}$.
	Thus \eqref{eq:forbidden-action-bound} yields
	\begin{equation}\label{eq:comparison-cosh}
		J_\nu(s)\lesssim\nu^{-\frac13}
		\exp\left(-\frac{2\sqrt2}{3}
		\frac{(\nu-s)^{\frac32}}{\nu^{\frac12}}\right),
		\,\,\, 0<s\leq\nu.
	\end{equation}
	Therefore, we obtain \eqref{eq:forbidden-uniform}.
\end{proof}

\subsection{Weighted Bessel integrals}
\label{sec:WBI}
In this subsection, we establish the weighted estimates associated with the Bessel functions, which will be used for estimating the radial part.

\begin{lemma}\label{lem:forbidden}
For $\nu=n+\frac{d-2}{2}$ with $n\geq0$ and $1\leq p\leq\infty$, we have
\begin{equation}\label{eq:forbidden-integral}
 \|s^{-\frac{d-2}{2}}J_\nu(s)\|_{L^p([0,\nu],s^{d-1}ds)}
 \lesssim_p\nu^{\frac{3d-2}{3p}-\frac{3d-4}{6}}.
\end{equation}
\end{lemma}

\begin{proof}
For $1\leq p<\infty$, we split the integral at $s=\frac{\nu}{2}$ to obtain
\begin{align*}
 &\|s^{-\frac{d-2}{2}}J_\nu(s)\|_{L^p([0,\nu],s^{d-1}ds)}^p
 =\int_0^{\frac{\nu}{2}}s^{d-1-\frac{d-2}{2}p}|J_\nu(s)|^p\,ds
 +\int_{\frac{\nu}{2}}^\nu s^{d-1-\frac{d-2}{2}p}|J_\nu(s)|^p\,ds.
\end{align*}
For the first integral, since $\nu-\frac{d-2}{2}=n$, \eqref{eq:origin-uniform} yields
\[
 s^{-\frac{d-2}{2}}|J_\nu(s)|
 \lesssim\nu^{-\frac{d-1}{2}}e^{-c\nu}\left(\frac{2s}{\nu}\right)^n,
 \,\,\, 0<s\leq\frac{\nu}{2}.
\]
Hence
\begin{align}
 \int_0^{\frac{\nu}{2}}s^{d-1-\frac{d-2}{2}p}|J_\nu(s)|^p\,ds
 &\lesssim e^{-cp\nu}\nu^{-\frac{d-1}{2}p}
       \int_0^{\frac{\nu}{2}}s^{d-1}\left(\frac{2s}{\nu}\right)^{np}\,ds\notag\\
 &\lesssim e^{-cp\nu}\nu^{d-\frac{d-1}{2}p}
 \lesssim\nu^{\frac{3d-2}{3}-\frac{3d-4}{6}p}.
 \label{eq:origin-weighted}
\end{align}
For the second integral, we use \eqref{eq:forbidden-uniform} and set
$t=\frac{\nu-s}{\nu^{\frac13}}$ to obtain
\begin{align}
 \int_{\frac{\nu}{2}}^\nu s^{d-1-\frac{d-2}{2}p}|J_\nu(s)|^p\,ds
 &\lesssim\nu^{d-1-\frac{d-2}{2}p-\frac p3}
 \int_{\frac{\nu}{2}}^\nu
 \exp\left(-cp\left(\frac{\nu-s}{\nu^{\frac13}}\right)^{\frac32}\right)\,ds\notag\\
 &\lesssim\nu^{\frac{3d-2}{3}-\frac{3d-4}{6}p}
 \int_0^\infty e^{-cp t^{\frac32}}\,dt
 \lesssim\nu^{\frac{3d-2}{3}-\frac{3d-4}{6}p}.
 \label{eq:near-turning-weighted}
\end{align}
Taking the $p$-th root proves \eqref{eq:forbidden-integral} for $p<\infty$.

For $p=\infty$ and $0<s\leq\frac{\nu}{2}$, \eqref{eq:origin-uniform} gives
\[
 s^{-\frac{d-2}{2}}|J_\nu(s)|
 \lesssim\nu^{-\frac{d-1}{2}}e^{-c\nu}\left(\frac{2s}{\nu}\right)^n
 \lesssim\nu^{-\frac{3d-4}{6}}.
\]
For $\frac{\nu}{2}\leq s\leq\nu$, notice that  $s^{-\frac{d-2}{2}}\lesssim\nu^{-\frac{d-2}{2}}$ in \eqref{eq:forbidden-uniform}, we prove the case $p=\infty$.
\end{proof}

\begin{lemma}\label{lem:first-interval}
      For $n\geq0$ and $1\leq p\leq\infty$, we have
      \begin{equation}\label{eq:first-integral}
      \|s^{-\frac{d-2}{2}}J_\nu(s)\|_{L^p([\nu,\,j_{\nu,1}],s^{d-1}\,ds)}
      \sim\nu^{\frac{3d-2}{3p}-\frac{3d-4}{6}}.
      \end{equation}
      Furthermore, for each $k\geq1$,
      \begin{equation}\label{eq:full-bessel-sup}
      \|s^{-\frac{d-2}{2}}J_\nu(s)\|_{L^\infty([0,\,j_{\nu,k}],s^{d-1}\,ds)}\sim\nu^{-\frac{3d-4}{6}}.
      \end{equation}
\end{lemma}

\begin{proof}
Lemma~\ref{lem:classical-zeros} gives $j_{\nu,1}-\nu\sim\nu^{\frac13}$.
On $[\nu,j_{\nu,1}]$, \eqref{eq:modulus-ranges} gives
\begin{equation}\label{eq:first-interval-scales}
	M_\nu(s)\sim \nu^{-\frac 13},\,\,  \theta_\nu'(s)\sim\nu^{-\frac 13}.
\end{equation}
It follows that for $p<\infty$,
\begin{align*}
 \int_\nu^{j_{\nu,1}}s^{d-1-\frac{d-2}{2}p}|J_\nu(s)|^p\,ds
 &\leq\int_\nu^{j_{\nu,1}}s^{d-1-\frac{d-2}{2}p}|M_\nu(s)|^p\,ds\\
 &\lesssim\nu^{d-1-\frac{d-2}{2}p}\nu^{-\frac p3}\nu^{\frac13}
 =\nu^{\frac{3d-2}{3}-\frac{3d-4}{6}p}.
\end{align*}
We recall that \eqref{eq:phase-at-turning} shows that $\theta_\nu(\nu)<0$ and Lemma \ref{lem:classical-zeros} (a) shows $\theta_\nu(j_{\nu,1})=\frac\pi2$. Thus, we can take $s_0,s_1\in(\nu,j_{\nu,1})$ satisfying
$\theta_\nu(s_0)=0$ and $\theta_\nu(s_1)=\frac\pi4$.
So, \eqref{eq:first-interval-scales} implies
\[
 \frac\pi4=\int_{s_0}^{s_1}\theta_\nu'(s)\,ds
 \sim\nu^{-\frac 13}(s_1-s_0).
\]
For $s\in[s_0,s_1]$, we also have
\begin{align}\label{eq:first-core}
 J_\nu(s)=M_\nu(s)\cos\theta_\nu(s)
 \geq2^{-\frac12}M_\nu(s)\gtrsim\nu^{-\frac13}.
\end{align}
This yields
\[
 \int_\nu^{j_{\nu,1}}s^{d-1-\frac{d-2}{2}p}|J_\nu(s)|^p\,ds
 \geq\int_{s_0}^{s_1}s^{d-1-\frac{d-2}{2}p}|J_\nu(s)|^p\,ds
 \gtrsim\nu^{\frac{3d-2}{3}-\frac{3d-4}{6}p}.
\]

Next, it remains to prove the pointwise estimate. First, we notice that \eqref{eq:forbidden-integral} gives the estimate for $0<s\leq\nu$. For $s\geq\nu$, the monotonicity of $M_\nu$ gives
\[
 s^{-\frac{d-2}{2}}|J_\nu(s)|\leq s^{-\frac{d-2}{2}}M_\nu(s)
 \leq\nu^{-\frac{d-2}{2}}M_\nu(\nu)\sim \nu^{-\frac{3d-4}{6}}.
\]
At $s=s_0$, \eqref{eq:first-core} gives the reverse inequality. Since $s_0<j_{\nu,1}\leq j_{\nu,k}$, this proves \eqref{eq:first-integral} and \eqref{eq:full-bessel-sup} for each $k$ at $p=\infty$.
\end{proof}
Next, we consider the Bessel integral in the nodal interval $s\in[j_{\nu,m},j_{\nu,m+1}]$.

\begin{lemma}\label{lem:averaging}
For $m\geq1$ and $2\leq p<\infty$, it holds that
\begin{equation}\label{eq:exact-averaging}
 \int_{j_{\nu,m}}^{j_{\nu,m+1}}s^{d-1-\frac{d-2}{2}p}|J_\nu(s)|^p\,ds
 \sim
 j_{\nu,m}^{d-\frac{d-2}{2}p}(j_{\nu,m}^2-\nu^2)^{-\frac{p+2}4}.
\end{equation}
\end{lemma}

\begin{proof}
By Lemma \ref{lem:classical-zeros} $(e)$ and Lemma~\ref{lem:modulus}, for every $s\in[j_{\nu,m},j_{\nu,m+1}]$, we have
\[M_\nu(s)\sim (j_{\nu,m}^2-\nu^2)^{-\frac14},\quad \theta_\nu'(s)\sim(j_{\nu,m}^2-\nu^2)^{\frac12}j^{-1}_{\nu,m}.\]
Since $\theta_\nu^\prime(s)>0$ on $[j_{\nu,m},j_{\nu,m+1}]$,
we can make the change of variables $\tau=\theta_\nu(s)$ on this interval. With $s=\theta_\nu^{-1}(\tau)$, we find that
\begin{align*}
 \int_{j_{\nu,m}}^{j_{\nu,m+1}}s^{d-1-\frac{d-2}{2}p}|J_\nu(s)|^p\,ds
 &=\int_{(m-\frac12)\pi}^{(m+\frac12)\pi}
 \frac{s^{d-1-\frac{d-2}{2}p}M_\nu(s)^p}{\theta_\nu'(s)}|\cos\tau|^p\,d\tau\\
 &\quad\sim j_{\nu,m}^{d-\frac{d-2}{2}p}(j_{\nu,m}^2-\nu^2)^{-\frac{p+2}{4}}
 \int_{(m-\frac12)\pi}^{(m+\frac12)\pi}|\cos\tau|^p\,d\tau,
\end{align*}
where the last integral is positive, finite and
independent of $m$. Hence, we complete the proof of Lemma \ref{lem:averaging}.
\end{proof}
By splitting the interval $[0,j_{\nu,k}]$ into $\bigcup_{m=0}^{k-1}[j_{\nu,m},j_{\nu,m+1}]$ with $j_{\nu,0}=0$ and using Lemma \ref{lem:forbidden}--Lemma \ref{lem:averaging}, we have the following result.
\begin{corollary}\label{cor:master-integral}
For every $n\geq0$, $k\geq1$ and $2\leq p<\infty$,
\begin{equation}\label{eq:master-integral}
\begin{aligned}
 &\int_0^{j_{\nu,k}}s^{d-1-\frac{d-2}{2}p}|J_\nu(s)|^p\,ds\sim\nu^{\frac{3d-2}{3}-\frac{3d-4}{6}p}
 +\int_{j_{\nu,1}}^{j_{\nu,k}}s^{d-1-\frac{d-2}{2}p}(s^2-\nu^2)^{-\frac p4}\,ds.
\end{aligned}
\end{equation}
\end{corollary}
\begin{proof}
By Lemmas~\ref{lem:forbidden} and~\ref{lem:first-interval},
\[
 \int_0^{j_{\nu,1}} s^{d-1-\frac{d-2}{2}p}|J_\nu(s)|^p\,ds
 \sim_p \nu^{\frac{3d-2}{3}-\frac{3d-4}{6}p}.
\]
This proves the assertion when $k=1$. It remains to consider $k\ge2$.

For $1\le m\le k-1$ and $s\in[j_{\nu,m},j_{\nu,m+1}]$,
\eqref{eq:consecutive-comparisons} gives
$s\sim j_{\nu,m}$ and $s^2-\nu^2\sim j_{\nu,m}^2-\nu^2$.
Together with Lemma~\ref{lem:modulus}, this yields
\[
 \frac{s^{d-1-\frac{d-2}{2}p}(s^2-\nu^2)^{-\frac p4}}{\theta_\nu'(s)}
 \sim_p
 j_{\nu,m}^{d-\frac{d-2}{2}p}
 (j_{\nu,m}^2-\nu^2)^{-\frac{p+2}{4}}.
\]
Since $\theta_\nu(j_{\nu,m})=(m-\frac12)\pi$, the change
of variable $\tau=\theta_\nu(s)$ with $s(\tau)=\theta_\nu^{-1}(\tau)$ gives
\begin{align*}
 \int_{j_{\nu,m}}^{j_{\nu,m+1}}
 s^{d-1-\frac{d-2}{2}p}(s^2-\nu^2)^{-\frac p4}\,ds
 &=
 \int_{(m-\frac12)\pi}^{(m+\frac12)\pi}
 \frac{s(\tau)^{d-1-\frac{d-2}{2}p}
       (s(\tau)^2-\nu^2)^{-\frac p4}}
      {\theta_\nu'(s(\tau))}\,d\tau\\
 &\sim
 j_{\nu,m}^{d-\frac{d-2}{2}p}
 (j_{\nu,m}^2-\nu^2)^{-\frac{p+2}{4}}\\
 &\sim
 \int_{j_{\nu,m}}^{j_{\nu,m+1}}
 s^{d-1-\frac{d-2}{2}p}|J_\nu(s)|^p\,ds,
\end{align*}
where the last relation follows from Lemma \ref{lem:averaging}.
Summing over $m$ and adding the first interval,
we obtain
\begin{align*}
 &\int_0^{j_{\nu,k}}s^{d-1-\frac{d-2}{2}p}|J_\nu(s)|^p\,ds\sim\nu^{\frac{3d-2}{3}-\frac{3d-4}{6}p}
 +\int_{j_{\nu,1}}^{j_{\nu,k}}
 s^{d-1-\frac{d-2}{2}p}(s^2-\nu^2)^{-\frac p4}\,ds,
\end{align*}
as claimed.
\end{proof}

\subsection{Radial norm}
For a fixed $2\leq p\leq\infty$, we write the radial norm as
\begin{equation}\label{eq:radial-definition}
 \begin{aligned}
 R_p(\nu,k):=\norm{r^{-\frac{d-2}{2}}J_\nu(\lambda_{n,k}r)}_{L^p([0,1],r^{d-1}\,dr)}.
 \end{aligned}
\end{equation}

\begin{proposition}
      \label{prop:radial}
Let $n\geq0$ and $\nu=n+\frac{d-2}{2}$. Then we have the following estimates. If $1\leq k\leq\nu$, then
\begin{equation}\label{eq:radial-low}
 R_p(\nu,k)\sim
 \begin{cases}
 \nu^{-\frac13-\frac{2}{3p}}k^{\frac{2}{3p}-\frac16},&2\leq p<4,\\[4pt]
 \nu^{-\frac12}\bigl(\log(2+k)\bigr)^{\frac14},&p=4,\\[4pt]
 \nu^{-\frac13-\frac{2}{3p}},&4<p\leq\infty.
 \end{cases}
\end{equation}
If $k\geq\nu$, then
\begin{equation}\label{eq:radial-high}
 R_p(\nu,k)\sim
 \begin{cases}
 k^{-\frac12},&2\leq p<\dfrac{2d}{d-1},\\[5pt]
 k^{-\frac12}\left(\log\left(2+\dfrac{k}{\nu}\right)\right)^{\frac{d-1}{2d}},
     &p=\dfrac{2d}{d-1},\\
 k^{\frac{d-2}{2}-\frac dp}\nu^{\frac dp-\frac{d-1}{2}},
     &\dfrac{2d}{d-1}<p<4,\\
 k^{\frac{d-4}{4}}\nu^{-\frac{d-2}{4}}\bigl(\log(2+\nu)\bigr)^{\frac14},&p=4,\\[4pt]
 k^{\frac{d-2}{2}-\frac dp}\nu^{\frac{3d-2}{3p}-\frac{3d-4}{6}},
     &4<p\leq\infty.
 \end{cases}
\end{equation}
\end{proposition}

\begin{proof}
Fix $n\geq0$ and $2\leq p<\infty$. Let $\lambda=\lambda_{n,k}$.
The change of variable $s=\lambda r$ in \eqref{eq:radial-definition} gives
\begin{equation}\label{eq:radial-rescaling}
 R_p(\nu,k)^p=\lambda^{\frac{d-2}{2}p-d}
       \int_0^{\lambda}s^{d-1-\frac{d-2}{2}p}|J_\nu(s)|^p\,ds .
\end{equation}
By Corollary~\ref{cor:master-integral}, we obtain
\begin{equation}\label{eq:radial-tail}
\begin{aligned}
 &\int_0^\lambda s^{d-1-\frac{d-2}{2}p}|J_\nu(s)|^p\,ds\sim\nu^{\frac{3d-2}{3}-\frac{3d-4}{6}p}
 +\int_{j_{\nu,1}}^\lambda s^{d-1-\frac{d-2}{2}p}
 (s^2-\nu^2)^{-\frac p4}\,ds .
\end{aligned}
\end{equation}

Set $b:=\frac{j_{\nu,1}-\nu}{\nu^{\frac13}}$. By Lemma~\ref{lem:classical-zeros}(c) there are absolute constants
$0<b_1\leq  b \le b_2<\infty$. Let $S$ be chosen later such that $j_{\nu,1}\leq S\lesssim\nu$. For $s\in [j_{\nu,1},S]$ one has
$s\sim\nu$, so that $s^2-\nu^2\sim\nu(s-\nu)$ and
$s^{d-1-\frac{d-2}{2}p}\sim\nu^{d-1-\frac{d-2}{2}p}$. Taking $t=\frac{s-\nu}{\nu^{\frac13}}$ and $T:=\frac{S-\nu}{\nu^{\frac13}}$, we get
\begin{equation}\label{eq:tail-substitution}
 \int_{j_{\nu,1}}^{S}s^{d-1-\frac{d-2}{2}p}(s^2-\nu^2)^{-\frac p4}\,ds
 \sim_p\nu^{\frac{3d-2}{3}-\frac{3d-4}{6}p}\int_b^{T}t^{-\frac p4}\,dt .
\end{equation}
Together with \eqref{eq:radial-tail}, this gives, for $S=\lambda\lesssim\nu$,
\begin{equation}
      \label{eq:radial-tail-1}
      \int_0^{\lambda}s^{d-1-\frac{d-2}{2}p}|J_\nu(s)|^p\,ds
       \sim_p\nu^{\frac{3d-2}{3}-\frac{3d-4}{6}p} \Psi_p(T),
\end{equation}
where $\Psi_p(T):=1+\int_b^{T}t^{-\frac p4}\,dt$. As $b$ runs over the fixed interval $[b_1,b_2]$, we have
\begin{equation}
      \label{eq:tail-bracket}
      \Psi_p(T)\sim
      \begin{cases}
      (1+T)^{1-\frac p4},&2\leq p<4,\\[3pt]
      \log(2+T),&p=4,\\[3pt]
      1,&4<p<\infty
      \end{cases},\,\,\, T\geq b.
\end{equation}

For the case $1\le k \le \nu$, by Lemma~\ref{lem:classical-zeros}(d), $\lambda\sim\nu$ and $T=\frac{\lambda-\nu}{\nu^{\frac13}}\sim k^{\frac23}$. Taking
$S=\lambda$ and combining \eqref{eq:radial-rescaling}, \eqref{eq:radial-tail-1} and
\eqref{eq:tail-bracket} give \eqref{eq:radial-low} for finite $p$.

For the case $k \ge \nu$, Lemma~\ref{lem:classical-zeros}(a) gives
\begin{equation}\label{eq:high-fixed-split}
 \lambda\geq\pi k\geq\pi\nu>3\nu.
\end{equation}
So the interval of integration in \eqref{eq:radial-tail} can be split at
$\sigma:=\max\{2\nu,j_{\nu,1}\}$. By Lemma~\ref{lem:classical-zeros} (c),
\[
 j_{\nu,1}\leq\sigma\leq\lambda,\,\,\,
 \sigma\sim\nu,\,\,\,
 T_\sigma:=\frac{\sigma-\nu}{\nu^{\frac13}}\sim\nu^{\frac23}.
\]
By \eqref{eq:tail-substitution} with $S=\sigma$ and \eqref{eq:tail-bracket}, we have
\begin{align}
 \nu^{\frac{3d-2}{3}-\frac{3d-4}{6}p}
 +\int_{j_{\nu,1}}^{\sigma}s^{d-1-\frac{d-2}{2}p}(s^2-\nu^2)^{-\frac p4}\,ds
 &\sim\nu^{\frac{3d-2}{3}-\frac{3d-4}{6}p}
 \Psi_p(T_\sigma)\notag\\
 &\sim
 \begin{cases}
 \nu^{d-\frac{d-1}{2}p},&2\leq p<4,\\
 \nu^{2-d}\log(2+\nu),&p=4,\\[2pt]
 \nu^{\frac{3d-2}{3}-\frac{3d-4}{6}p},&4<p<\infty .
 \end{cases}
 \label{eq:high-inner-integral}
\end{align}
On $[\sigma,\lambda]$ we have $s\geq2\nu$, hence
$\frac34s^2\leq s^2-\nu^2\leq s^2$ and
\begin{equation}\label{eq:far-integral-cases}
 \int_\sigma^\lambda s^{d-1-\frac{d-2}{2}p}(s^2-\nu^2)^{-\frac p4}\,ds
 \sim\int_\sigma^\lambda s^{d-1-\frac{d-1}{2}p}\,ds .
\end{equation}
For $2\leq p<4$, we notice that  when $\sigma=\lambda$ we have
\[
 \nu^{d-\frac{d-1}{2}p}\sim
 \int_{\frac{\sigma}{2}}^\sigma s^{d-1-\frac{d-1}{2}p}\,ds .
\]
Combining \eqref{eq:radial-tail}, \eqref{eq:high-inner-integral} and
\eqref{eq:far-integral-cases}, we obtain
\begin{align*}
 &\int_0^\lambda s^{d-1-\frac{d-2}{2}p}|J_\nu(s)|^p\,ds
 \sim\int_{\frac{\sigma}{2}}^\lambda s^{d-1-\frac{d-1}{2}p}\,ds\sim_p
 \begin{cases}
 \lambda^{d-\frac{d-1}{2}p},&2\leq p<\dfrac{2d}{d-1},\\[4pt]
 \log\left(2+\dfrac{\lambda}{\nu}\right),&p=\dfrac{2d}{d-1},\\[5pt]
 \nu^{d-\frac{d-1}{2}p},&\dfrac{2d}{d-1}<p<4,
 \end{cases}
\end{align*}
where the last relation follows from $\frac{\sigma}{2}\leq\frac{\lambda}{2}$ and $\sigma\sim\nu$.
For $4\leq p<\infty$, we have
\begin{align*}
 \int_\sigma^\lambda s^{d-1-\frac{d-1}{2}p}\,ds
 &\leq\int_{2\nu}^\infty s^{d-1-\frac{d-1}{2}p}\,ds
 \lesssim\nu^{d-\frac{d-1}{2}p}
 \lesssim \nu^{\frac{3d-2}{3}-\frac{3d-4}{6}p}.
\end{align*}
Combining the above estimates, and recalling $\lambda\sim k$ in
Lemma~\ref{lem:classical-zeros} (d), we obtain
\begin{equation}\label{eq:high-bessel-integral}
 \int_0^\lambda s^{d-1-\frac{d-2}{2}p}|J_\nu(s)|^p\,ds\sim_p
 \begin{cases}
 k^{d-\frac{d-1}{2}p},&2\leq p<\dfrac{2d}{d-1},\\[4pt]
 \log\left(2+\dfrac{k}{\nu}\right),&p=\dfrac{2d}{d-1},\\[5pt]
 \nu^{d-\frac{d-1}{2}p},&\dfrac{2d}{d-1}<p<4,\\[4pt]
 \nu^{2-d}\log(2+\nu),&p=4,\\[2pt]
 \nu^{\frac{3d-2}{3}-\frac{3d-4}{6}p},&4<p<\infty .
 \end{cases}
\end{equation}
This together with \eqref{eq:radial-rescaling} and
$\lambda^{\frac{d-2}{2}p-d}\sim_p k^{\frac{d-2}{2}p-d}$ shows \eqref{eq:radial-high} for finite $p$.
Next, it remains to prove the pointwise estimate. By \eqref{eq:full-bessel-sup},
\[
 R_\infty(\nu,k)=\lambda^{\frac{d-2}{2}}
 \norm{s^{-\frac{d-2}{2}}J_\nu(s)}_{L^\infty([0,\lambda])}
 \sim\lambda^{\frac{d-2}{2}}\nu^{-\frac{3d-4}{6}}.
\]
This proves \eqref{eq:radial-low} and \eqref{eq:radial-high} for $p=\infty$.
\end{proof}

\subsection{Proof of Theorem \ref{thm:frequency}}\label{subsec:Upper bound and sharpness}
\begin{proof}[Proof of the upper bound in Theorem~\ref{thm:frequency}]
By homogeneity we may assume $\sum_{m=n+1-N_n}^{n}|c_m|^2=1$, so that
$\norm{u}_{L^2(\Omega)}=\norm{H_n}_{L^2(\mathbb S^{d-1})}=1$.
Interpolation with the $L^2$ identity reduces the proof to the two endpoint bounds
\begin{equation}
\label{eq:frequency-endpoints}
\norm{u}_{L^{q_d}(\Omega)}\lesssim\lambda_{n,k}^{\frac{3d-2}{2(3d+2)}},\,\,\,
\norm{u}_{L^\infty(\Omega)}\lesssim\lambda_{n,k}^{\frac{d-1}{2}}.
\end{equation}
The separated form of $u$ gives
\begin{equation}
\label{eq:factorization}
\norm{u}_{L^p(\Omega)}=a_{n,k}R_p(\nu,k)\norm{H_n}_{L^p(\mathbb{S}^{d-1})}.
\end{equation}

For every $d\geq3$, the estimate \eqref{eq:sogge} with $p=q_d$ and $p=\infty$ gives
\begin{equation}\label{eq:angular-endpoints}
 \|H_n\|_{L^{q_d}(\mathbb S^{d-1})}\lesssim\nu^{\frac{3(d-2)}{2(3d+2)}},
 \quad
 \|H_n\|_{L^\infty(\mathbb S^{d-1})}\lesssim\nu^{\frac{d-2}{2}}.
\end{equation}
For $1\leq k\leq\nu$, Lemma \ref{lem:classical-zeros} (d) implies that $\lambda_{n,k}\sim\nu$.
By \eqref{eq:normalization-scales} and \eqref{eq:radial-low}, we have
\begin{align*}
 a_{n,k}R_{q_d}(\nu,k)
 &\sim\nu^{\frac23} k^{-\frac16}
 \nu^{-\frac13-\frac{2}{3q_d}}
 k^{\max\{\frac{2}{3q_d}-\frac16,\,0\}}\\
 &=\nu^{\frac2{3d+2}}k^{-\min\{\frac16,\,\frac2{3d+2}\}} .
\end{align*}
This together with \eqref{eq:factorization} and \eqref{eq:angular-endpoints} gives
\begin{align}
 \norm{u}_{L^{q_d}(\Omega)}
 &\lesssim\nu^{\frac2{3d+2}}\nu^{\frac{3(d-2)}{2(3d+2)}}
 k^{-\min\{\frac16,\,\frac2{3d+2}\}}\notag\\
 &\lesssim\lambda_{n,k}^{\frac{3d-2}{2(3d+2)}}
 k^{-\min\{\frac16,\,\frac2{3d+2}\}},
 \label{eq:endpoint-q-low}\\
 \norm{u}_{L^\infty(\Omega)}
 &\lesssim\nu^{\frac23}k^{-\frac16}\nu^{-\frac13}\nu^{\frac{d-2}{2}}
 \lesssim\lambda_{n,k}^{\frac{d-1}{2}}.
 \label{eq:endpoint-infty-low}
\end{align}
For $k\geq\nu$, Lemma \ref{lem:classical-zeros} (d) implies $\lambda_{n,k}\sim k$.
Then \eqref{eq:normalization-scales} and \eqref{eq:radial-high} give
\[
 a_{n,k}R_{q_d}(\nu,k)
 \sim k^{\frac{d-1}{2}-\frac d{q_d}}\,
 \nu^{\frac d{q_d}-\frac{d-1}{2}+\max\{\frac16-\frac{2}{3q_d},\,0\}} .
\]
Then, we obtain from \eqref{eq:factorization} and \eqref{eq:angular-endpoints}
\begin{align}
 \norm{u}_{L^{q_d}(\Omega)}
 &\lesssim k^{\frac{3d-2}{2(3d+2)}}
 \nu^{-\frac{2}{3d+2}+\max\{\frac2{3d+2}-\frac16,\,0\}}\notag\\
 &\lesssim\lambda_{n,k}^{\frac{3d-2}{2(3d+2)}}
 \nu^{-\min\{\frac16,\,\frac2{3d+2}\}},\label{eq:endpoint-q-high}\\
 \norm{u}_{L^\infty(\Omega)}
 &\lesssim k^{\frac12}k^{\frac{d-2}{2}}\nu^{-\frac{d-2}{2}-\frac13}
 \nu^{\frac{d-2}{2}}\lesssim\lambda_{n,k}^{\frac{d-1}{2}}.
 \label{eq:endpoint-infty-high}
\end{align}
Thus, we prove \eqref{eq:frequency-endpoints}.

\end{proof}
We next show that the bound in Theorem \ref{thm:frequency} is sharp.
\begin{proposition}
      \label{prop:sharpness}
The first range in \eqref{eq:frequency-exponent} is attained by the highest-weight modes
$e_{n,1}^{n}$ as $n\to\infty$. Their angular factor is chosen as
\begin{equation}\label{eq:highest-weight-definition}
 Q_n(\omega)=(\omega_1+i\omega_2)^n,\,\,\,
 Y_{n,n}=(-1)^n\frac{Q_n}{\norm{Q_n}_{L^2(\mathbb S^{d-1})}}.
\end{equation}
The second range is attained by the radial modes $e_{0,k}^{0}$ as $k\to\infty$.
\end{proposition}

\begin{proof}
For $k=1$ and $n\geq1$, \eqref{eq:normalization-scales} and \eqref{eq:radial-low} give, for every fixed $2\leq p\leq\infty$,
\[
 a_{n,1}\sim\nu^{\frac23},\,\,\,
 R_p(\nu,1)\sim_p\nu^{-\frac13-\frac{2}{3p}}.
\]
Since $(x_1+ix_2)^n$ is homogeneous and harmonic, we have $Q_n\in E_n$. Writing
$\omega=(\cos t\,\omega',\sin t\,\omega'')$ with $\omega'\in\mathbb S^1$, $\omega''\in\mathbb S^{d-3}$ and
$0<t<\frac\pi2$, and taking $z=\cos^2 t$, we find that for $p<\infty$, the spherical harmonic $Q_n$ satisfies
\begin{align}
 \|Q_n\|_{L^p(\mathbb S^{d-1})}^p
 &=|\mathbb S^1|\,|\mathbb S^{d-3}|
 \int_0^{\frac\pi2}(\cos t)^{np+1}(\sin t)^{d-3}\,dt\notag\\
  &=\frac{|\mathbb S^1|\,|\mathbb S^{d-3}|}{2}
 \frac{\Gamma(\frac{np}{2}+1)\Gamma(\frac{d-2}{2})}
      {\Gamma(\frac{np}{2}+\frac d2)}
 \sim_p\nu^{-\frac{d-2}{2}}.
 \label{eq:highest-weight-integral}
\end{align}
Noting that $\norm{Q_n}_{L^\infty(\mathbb S^{d-1})}=1$ and
$\norm{Q_n}_{L^2(\mathbb S^{d-1})}\sim\nu^{-\frac{d-2}{4}}$, we have
\begin{equation}\label{eq:highest-weight-size}
 \norm{Y_{n,n}}_{L^p(\mathbb S^{d-1})}
 \sim_p\nu^{\frac{d-2}{2}(\frac12-\frac1p)}.
\end{equation}
Using \eqref{eq:factorization}, \eqref{eq:highest-weight-size} and
$\lambda_{n,1}\sim\nu$, one obtains
\begin{align}
 \norm{e_{n,1}^{n}}_{L^p(\Omega)}
 &\sim_p\nu^{\frac23}\nu^{-\frac13-\frac{2}{3p}}
 \nu^{\frac{d-2}{2}(\frac12-\frac1p)}\sim_p\lambda_{n,1}^{(\frac23+\frac{d-2}{2})(\frac12-\frac1p)}.
 \label{eq:sharp-first-sequence}
\end{align}

For $n=0$, since $\lambda_{0,k}\sim k\to\infty$, the direct calculation yields
\begin{equation}\label{eq:sharp-second-sequence}
 \|e_{0,k}^{0}\|_{L^p(\Omega)}\sim_p\lambda_{0,k}^{\frac{d-1}{2}-\frac dp},
 \,\,\,\,\,\frac{2d}{d-1}<p\leq\infty.
\end{equation}
This completes the optimality assertion in Theorem~\ref{thm:frequency}.
\end{proof}
\section{WKB approximation  and decomposition}\label{sec:heuristics}
In this section, we heuristically discuss the proof strategy of Theorem \ref{thm:spectral-projection} and the  decomposition of the unit spectral projector. 
Throughout the paper, we set $q_d=\frac{6d+4}{3d-4}$. Interpolation with the $L^2$ and
$L^\infty$ estimates reduces the main problem to proving
\begin{equation}\label{eq:spectral-endpoint}
 \|\chi_\lambda f\|_{L^{q_d}(\Omega)}
 \lesssim\lambda^{\frac{3d-2}{2(3d+2)}}\|f\|_{L^2(\Omega)}.
\end{equation}
Let
\begin{equation}
	\label{eq:cluster-coefficients}
	\mathcal I_\lambda=\{(n,k)\in \mathbb{N}_0\times\mathbb{N}:\lambda\leq\lambda_{n,k}\leq\lambda+1\}.
\end{equation}
By Lemma~\ref{lem:classical-zeros}(a), for each degree $n$ at most
one $k$ occurs in $\mathcal I_\lambda$. Since $n<\lambda_{n,k}\leq\lambda+1$,
the number of pairs $(n,k)$ is $O(\lambda)$. For $f\in L^2(\Omega)$ and
$(n,k)\in\mathcal I_\lambda$, set
\[
 c_{n,k,m}=\langle f,e_{n,k}^m\rangle_{L^2(\Omega)},\quad
 A_{n,k}(\omega)=\sum_{m=n+1-N_n}^{n}c_{n,k,m}Y_{n,m}(\omega).
\]
By \eqref{equ:enkdef},
\[
 \chi_\lambda f(r\omega)=\sum_{(n,k)\in\mathcal I_\lambda}R_{n,k}(r)A_{n,k}(\omega).
\]
After summing in $m$, the triangle inequality,
\eqref{eq:single} and Cauchy--Schwarz give only
\begin{equation}\label{eq:naive}
\begin{aligned}
 \|\chi_\lambda f\|_{L^{q_d}(\Omega)}
 &\leq\sum_{(n,k)\in\mathcal I_\lambda}
 \Big\|\sum_{m=n+1-N_n}^{n}c_{n,k,m}e_{n,k}^{m}\Big\|_{L^{q_d}(\Omega)}\\
 &\lesssim\lambda^{\mu(d,q_d)}
 (\#\mathcal I_\lambda)^{\frac12}
 \Big(\sum_{(n,k)\in\mathcal I_\lambda}\sum_{m=n+1-N_n}^{n}
 |c_{n,k,m}|^2\Big)^{\frac12}\\
 &\lesssim\lambda^{\frac12+\frac{3d-2}{2(3d+2)}}\|f\|_{L^2(\Omega)}.
\end{aligned}
\end{equation}
To remove the factor $\lambda^{\frac12}$ we exploit oscillation in both
the radial and angular variables.

\subsection{WKB approximation}
In this subsection, we study the oscillatory behavior of the radial
factors $R_{n,k}$ by reducing the radial equation to a one-dimensional
Schr\"odinger equation. In the classically allowed region away from
the turning point $r_{n,k}$, we derive a WKB approximation of
$R_{n,k}$ and establish the corresponding amplitude and remainder
estimates. We also obtain pointwise estimates near the turning point
and exponential decay in the classically forbidden region.

First, we note that for a fixed angular degree $n$, $R_{n,k}$ satisfies the radial equation
\[
-R_{n,k}''(r)-\frac{d-1}{r}R_{n,k}'(r)
	+\frac{n(n+d-2)}{r^2}R_{n,k}(r)
	=\lambda_{n,k}^2R_{n,k}(r),
	\quad 0<r<1,
\]
where $\nu=n+\frac{d-2}{2}$. Replacing $R_{n,k}(r)$ by $r^{-\frac{d-1}{2}}h(r)$, we have
\begin{align*}
 &r^{\frac{d-1}{2}}\left(-R_{n,k}''-\frac{d-1}{r}R_{n,k}'
                  +\frac{n(n+d-2)}{r^2}R_{n,k}\right)\\
 &\qquad=-h''+\frac{n(n+d-2)+\frac{(d-1)(d-3)}4}{r^2}h
 =-h''+\frac{\nu^2-\frac14}{r^2}h .
\end{align*}
Therefore, $-\Delta_{\Omega}$ can be reduced to a one-dimensional Schr\"{o}dinger operator
\begin{equation}\label{eq:Hn}
	\mathsf{H}_n=-\partial_r^2+V_n,\,\,\,
	V_n(r):=\frac{\nu^2-\frac14}{r^2},
\end{equation}
where we define the effective potential $V_n(r)$ for real $n\geq0$ and $r>0$.
The function $h(r)=r^{\frac{d-1}{2}}R_{n,k}(r)$ satisfies
\begin{equation}
	\label{eq:WKB1}
	-\frac{\partial^2 h}{\partial r^2}(r)+V_n(r)h(r)=\lambda^2_{n,k}h(r),\quad h(0)=h(1)=0.
\end{equation}

 For $x\geq0$ and $E>0$, let $r_x(E):=\sqrt{V_x(1)/E}$ be the turning point. For $r>r_x(E)$, define the radial momentum by
\begin{align}\label{eq:momentum-factorization}
	p_x(r,E):=\sqrt{E-V_x(r)}
	=\sqrt E\,\frac{\sqrt{(r-r_x(E))(r+r_x(E))}}{r}.
\end{align}
For $\nu>\frac12$ and $E:=\lambda_{n,k}^2$, the \emph{WKB turning radius} is determined by $V_n(r_{n,k})=\lambda_{n,k}^2$. For $\nu=\frac12$ the potential vanishes
and we set $r_{0,k}=0$. In either case we write
\begin{equation}\label{eq:caustic}
	r_{n,k}:=r_n(\lambda_{n,k}^2)=\frac{\sqrt{\nu^2-\frac14}}{\lambda_{n,k}}.
\end{equation}
Now, we decompose the physical space into the classical allowed region $\{r>r_{n,k}\}$ and forbidden region $\{r<r_{n,k}\}$.
For $r>r_{n,k}$, we set
\begin{equation}\label{eq:p}
	p_{n,k}(r):=p_n(r,\lambda_{n,k}^2),
	\,\,\,
	\Theta_{n,k}(r)=\int_r^1p_{n,k}(v)\,dv.
\end{equation}
Then the WKB approximation suggests the leading oscillation term of $R_{n,k}$ is of the form
$$-\frac{C\sin\Theta_{n,k}(r)}
{r^{\frac{d-1}{2}}\sqrt{p_{n,k}(r)}}.$$
Now, we give the pointwise estimate of this oscillation term  by using  the explicit representation of $R_{n,k}$.
\begin{proposition}[Pointwise estimates in the allowed regions]
	\label{sp:prop:radial-factor}
	Let $n\geq0$, $k\geq1$ and suppose that $r_{n,k}\geq\tfrac34$.
	Set $\rho=r-r_{n,k}$. For $0<\rho\leq\tfrac14$, we have $p_{n,k}(r)\sim\lambda_{n,k}\rho^{1/2}$ and
	\begin{align}\label{eq:amplitutde}
	\left|\partial_r^h
	\left(\frac{R_{n,k}'(1)}{r^{\frac{d-1}{2}}\sqrt{p_{n,k}(1)p_{n,k}(r)}}\right)\right|
	\lesssim_h k^{-1/6} \lambda_{n,k}^{1/6}\rho^{-1/4-h},
	\qquad 0\leq h\leq2.
	\end{align}
	If in addition $r\leq1$ and $\rho\geq\tfrac12L_0\lambda_{n,k}^{-2/3}$ with $L_0\geq1$, then
	\begin{align}\label{eq:WKB2}
		R_{n,k}(r)
		=-\frac{R_{n,k}'(1)\sin\Theta_{n,k}(r)}
		{r^{\frac{d-1}{2}}\sqrt{p_{n,k}(1)p_{n,k}(r)}}
		+O\left(k^{-1/6}\lambda_{n,k}^{-5/6}
		\rho^{-7/4}\right).
	\end{align}
\end{proposition}

\begin{proof}
	Since $J_\nu(\lambda_{n,k})=0$, \eqref{eq:radial-normalization} and
	\eqref{eq:normalization-exact} give
	\[
	|R_{n,k}'(1)|=a_{n,k}\lambda_{n,k}|J_\nu'(\lambda_{n,k})|
	=\sqrt2\,\lambda_{n,k}.
	\]
	By \eqref{eq:momentum-factorization} and direct differentiation, we obtain
	\begin{align}\label{derivative}
	p_{n,k}(r)\sim\lambda_{n,k}\sqrt{\rho},\quad
	|\partial_r^h p_{n,k}(r)^{-1/2}|
	\lesssim_h\lambda_{n,k}^{-1/2}\rho^{-1/4-h}.
	\end{align}
	In particular, taking $r=1$, we have
	\[
	\frac{|R_{n,k}'(1)|}{\sqrt{p_{n,k}(1)}}
	\sim\lambda_{n,k}^{1/2}(1-r_{n,k})^{-1/4}.
	\]
	For all $n\geq0$ and $k\geq1$, both cases of \eqref{eq:zeros-two-ranges} give
	$\lambda_{n,k}-\nu\sim\lambda_{n,k}^{1/3}k^{2/3}$. Since
	\[
	0<\nu-\sqrt{\nu^2-\frac14}
	=\frac{1}{4\bigl(\nu+\sqrt{\nu^2-\frac14}\bigr)}
	\leq\frac{1}{4\nu},
	\]
	it follows that
	\begin{equation}\label{eq:turning-depth}
		1-r_{n,k}
		=\frac{\lambda_{n,k}-\sqrt{\nu^2-\frac14}}{\lambda_{n,k}}
		\sim1-\frac{\nu}{\lambda_{n,k}}\sim\left(\frac{k}{\lambda_{n,k}}\right)^{2/3}.
	\end{equation}
	It follows from \eqref{eq:turning-depth} that
	\[
	\frac{|R_{n,k}'(1)|}{\sqrt{p_{n,k}(1)}}
	\sim\lambda_{n,k}^{2/3}k^{-1/6}.
	\]
By the chain rule and  \eqref{derivative}, we have the required bound \eqref{eq:amplitutde}.

	For the expansion on $r\leq1$, write $p=p_{n,k}$, set $s=\Theta_{n,k}(r)$ and
	\[
	 w(s)=r^{\frac{d-1}{2}}\sqrt{p(r)}\,R_{n,k}(r).
	\]
	Substituting $r^{\frac{d-1}{2}}R_{n,k}(r)=p(r)^{-1/2}w(s)$ into \eqref{eq:WKB1} and using
	$ds/dr=-p(r)$ gives
	\[
	w''(s)+(1+V(s))w(s)=0,\,\,\,
	V(\Theta_{n,k}(t))=p(t)^{-3/2}\frac{d^2}{dt^2}\bigl(p(t)^{-1/2}\bigr).
	\]
	Since $R_{n,k}(1)=0$, we have $w(0)=0$ and
	$w'(0)=-R_{n,k}'(1)/\sqrt{p(1)}$. The derivative estimate above gives
	\begin{align*}
		\int_0^s|V(\tau)|\,d\tau
		&\lesssim\lambda_{n,k}^{-1}\int_\rho^{1-r_{n,k}}x^{-5/2}\,dx
		\lesssim\lambda_{n,k}^{-1}\rho^{-3/2}\lesssim1.
	\end{align*}
	Duhamel's formula gives
	\begin{align}\label{eq:Duhamel}
		w(s)=w'(0)\sin s-\int_0^s\sin(s-\tau)V(\tau)w(\tau)\,d\tau.
	\end{align}
	Gronwall's inequality gives
	\[
	\sup_{0\leq t\leq s}|w(t)|
	\leq |w'(0)|\exp\left(\int_0^s |V(\tau)|\,d\tau\right)
	\lesssim |w'(0)|.
	\]
	Substituting this bound into \eqref{eq:Duhamel} yields
	\begin{align*}
		|w(s)-w'(0)\sin s|
		\lesssim |w'(0)|(\lambda_{n,k}^{2/3}\rho)^{-3/2}.
	\end{align*}
	Dividing by $r^{\frac{d-1}{2}}\sqrt{p_{n,k}(r)}$, substituting the value of $w'(0)$,
	and applying the amplitude estimate \eqref{eq:amplitutde} with $h=0$ gives \eqref{eq:WKB2}.
\end{proof}

\begin{proposition}[Pointwise estimates in the forbidden regions]
	\label{sp:prop:radial-pointwise}
	Let $n\geq0$, $k\geq1$ and suppose that $r_{n,k}\geq\tfrac34$.
	There exists an absolute constant $c>0$ such that for each fixed $C\geq0$ and
	\[
	\tfrac12\leq r\leq\min\left\{1,r_{n,k}+C\lambda_{n,k}^{-2/3}\right\},
	\]
	we have
	\[
	|R_{n,k}(r)|\lesssim \lambda_{n,k}^{1/3}k^{-1/6}
	\exp\left[-c\lambda_{n,k}(r_{n,k}-r)_+^{3/2}\right].
	\]
	Moreover, $|R_{n,k}(r)|\lesssim e^{-c\lambda_{n,k}}$ for $0<r\leq\tfrac12$.
\end{proposition}

\begin{proof}
	Since $r_{n,k}\geq\tfrac34$, we have
	$\tfrac34\lambda_{n,k}\leq\sqrt{\nu^2-\frac14}<\nu<\lambda_{n,k}$.
	Since $\pi k\leq\lambda_{n,k}$ by Lemma~\ref{lem:classical-zeros}(a),
	we have $k<\nu$ and $\nu\sim\lambda_{n,k}$. Thus Lemma~\ref{lem:normalization}
	gives $a_{n,k}\sim\lambda_{n,k}^{2/3}k^{-1/6}$.
	Set $t=\lambda_{n,k}r$. If $\tfrac12\leq r\leq
	\min\{1,r_{n,k}+C\lambda_{n,k}^{-2/3}\}$, then $t\geq\nu/2$.
	Applying Lemma~\ref{lem:modulus} for $t\geq\nu$ and
	\eqref{eq:forbidden-uniform} from Lemma~\ref{lem:bessel-forbidden}
	for $\nu/2\leq t\leq\nu$, we obtain
	\[
	|J_\nu(t)|\lesssim\nu^{-1/3}
	\exp\left[-c\frac{(\nu-t)_+^{3/2}}{\nu^{1/2}}\right].
	\]
	Recall that $\nu\geq\lambda_{n,k}r_{n,k}$, then there holds
	\[
	\frac{(\nu-t)_+^{3/2}}{\nu^{1/2}}
	\geq\frac{\lambda_{n,k}^{3/2}}{\nu^{1/2}}(r_{n,k}-r)_+^{3/2}
	\gtrsim\lambda_{n,k}(r_{n,k}-r)_+^{3/2}.
	\]
	Thus, applying \eqref{eq:radial-normalization} implies the asserted bound
	for $r\geq\tfrac12$.

	In the end, we treat the case that $0<r\leq\tfrac12$ where
	$\nu-t\geq\lambda_{n,k}(r_{n,k}-r)\geq\lambda_{n,k}/4$ here.
	For $\nu/2\leq t\leq\nu$, we have $r\sim1$, so \eqref{eq:forbidden-uniform} gives
	\[
	|R_{n,k}(r)|\lesssim a_{n,k}\nu^{-1/3}e^{-c\lambda_{n,k}}
	\lesssim e^{-c'\lambda_{n,k}}.
	\]
	For $t\leq\frac{\nu}{2}$, we use $\nu=n+\frac{d-2}{2}$ to obtain
	\[
	 r^{-\frac{d-2}{2}}\left(\frac{2t}{\nu}\right)^\nu
	 =\left(\frac{2\lambda_{n,k}}{\nu}\right)^{\frac{d-2}{2}}
	 \left(\frac{2t}{\nu}\right)^n\lesssim_d1 .
	\]
	This together with \eqref{eq:origin-uniform} gives $|R_{n,k}(r)|\lesssim a_{n,k}\nu^{-1/2}e^{-c\nu}
	\lesssim e^{-c'\lambda_{n,k}}$.
\end{proof}

\subsection{Decomposition of the unit spectral window}
\label{sec:geometry}
In this subsection, we introduce the decomposition used in the proof of Theorem \ref{thm:spectral-projection}.
We recall from \eqref{equ:enkdef} that
\[e_{n,k}^{m}(r\omega)=R_{n,k}(r)Y_{n,m}(\omega).\]
For $r_{n,k}\geq3/4$, Propositions~\ref{sp:prop:radial-factor}
and~\ref{sp:prop:radial-pointwise} describe the oscillations in the
classically allowed region and the decay in the forbidden region.
For $(n,k)\in\mathcal I_\lambda$, \eqref{eq:turning-depth}
gives $1-r_{n,k}\sim(k/\lambda)^{2/3}$. In particular,
\smallskip

\begin{itemize}
	\item \emph{the radial quantum number $k$ measures how far the turning point lies from the boundary $\partial\Omega$.}
\end{itemize}

\smallskip
We illustrate this dependence on $k$ for $d=3$ and $n=3$.
\begin{figure}[H]
	\centering
	\begin{tikzpicture}
		\begin{axis}[
			width=10.6cm, height=6.4cm,
			xmin=0, xmax=1, ymin=-4, ymax=7,
			title={$n=3$},
			tick label style={font=\small, fill=white, fill opacity=0.9, inner sep=1.2pt},
			label style={font=\small},
			title style={font=\small},
			axis lines=center,
			clip=false,
			xtick={0,0.2,0.4,0.6,0.8,1},
			ytick={-4,-2,0,2,4,6},
			legend pos=north east,
			legend style={font=\scriptsize, draw=gray!30, fill=white, fill opacity=0.85, text opacity=1},
			]
			\addplot[blue!70!black, thick] coordinates {
				(0.000000,0.000000)
				(0.004167,0.000035)
				(0.008333,0.000279)
				(0.012500,0.000940)
				(0.016667,0.002225)
				(0.020833,0.004339)
				(0.025000,0.007483)
				(0.029167,0.011854)
				(0.033333,0.017647)
				(0.037500,0.025049)
				(0.041667,0.034242)
				(0.045833,0.045403)
				(0.050000,0.058699)
				(0.054167,0.074292)
				(0.058333,0.092334)
				(0.062500,0.112969)
				(0.066667,0.136329)
				(0.070833,0.162539)
				(0.075000,0.191712)
				(0.079167,0.223950)
				(0.083333,0.259344)
				(0.087500,0.297972)
				(0.091667,0.339902)
				(0.095833,0.385187)
				(0.100000,0.433868)
				(0.104167,0.485975)
				(0.108333,0.541523)
				(0.112500,0.600513)
				(0.116667,0.662933)
				(0.120833,0.728759)
				(0.125000,0.797953)
				(0.129167,0.870461)
				(0.133333,0.946218)
				(0.137500,1.025145)
				(0.141667,1.107151)
				(0.145833,1.192129)
				(0.150000,1.279962)
				(0.154167,1.370520)
				(0.158333,1.463659)
				(0.162500,1.559226)
				(0.166667,1.657053)
				(0.170833,1.756965)
				(0.175000,1.858773)
				(0.179167,1.962279)
				(0.183333,2.067278)
				(0.187500,2.173551)
				(0.191667,2.280876)
				(0.195833,2.389019)
				(0.200000,2.497741)
				(0.204167,2.606797)
				(0.208333,2.715934)
				(0.212500,2.824896)
				(0.216667,2.933423)
				(0.220833,3.041249)
				(0.225000,3.148108)
				(0.229167,3.253730)
				(0.233333,3.357845)
				(0.237500,3.460183)
				(0.241667,3.560472)
				(0.245833,3.658444)
				(0.250000,3.753832)
				(0.254167,3.846370)
				(0.258333,3.935800)
				(0.262500,4.021863)
				(0.266667,4.104309)
				(0.270833,4.182892)
				(0.275000,4.257374)
				(0.279167,4.327524)
				(0.283333,4.393119)
				(0.287500,4.453945)
				(0.291667,4.509796)
				(0.295833,4.560479)
				(0.300000,4.605810)
				(0.304167,4.645616)
				(0.308333,4.679738)
				(0.312500,4.708027)
				(0.316667,4.730349)
				(0.320833,4.746583)
				(0.325000,4.756621)
				(0.329167,4.760369)
				(0.333333,4.757751)
				(0.337500,4.748701)
				(0.341667,4.733172)
				(0.345833,4.711131)
				(0.350000,4.682560)
				(0.354167,4.647458)
				(0.358333,4.605840)
				(0.362500,4.557736)
				(0.366667,4.503192)
				(0.370833,4.442271)
				(0.375000,4.375050)
				(0.379167,4.301622)
				(0.383333,4.222098)
				(0.387500,4.136602)
				(0.391667,4.045272)
				(0.395833,3.948264)
				(0.400000,3.845746)
				(0.404167,3.737901)
				(0.408333,3.624925)
				(0.412500,3.507028)
				(0.416667,3.384431)
				(0.420833,3.257368)
				(0.425000,3.126086)
				(0.429167,2.990841)
				(0.433333,2.851900)
				(0.437500,2.709539)
				(0.441667,2.564044)
				(0.445833,2.415708)
				(0.450000,2.264833)
				(0.454167,2.111726)
				(0.458333,1.956701)
				(0.462500,1.800077)
				(0.466667,1.642177)
				(0.470833,1.483328)
				(0.475000,1.323859)
				(0.479167,1.164101)
				(0.483333,1.004386)
				(0.487500,0.845047)
				(0.491667,0.686414)
				(0.495833,0.528817)
				(0.500000,0.372583)
				(0.504167,0.218037)
				(0.508333,0.065497)
				(0.512500,-0.084721)
				(0.516667,-0.232309)
				(0.520833,-0.376964)
				(0.525000,-0.518393)
				(0.529167,-0.656307)
				(0.533333,-0.790430)
				(0.537500,-0.920493)
				(0.541667,-1.046238)
				(0.545833,-1.167419)
				(0.550000,-1.283801)
				(0.554167,-1.395160)
				(0.558333,-1.501285)
				(0.562500,-1.601981)
				(0.566667,-1.697064)
				(0.570833,-1.786364)
				(0.575000,-1.869728)
				(0.579167,-1.947016)
				(0.583333,-2.018104)
				(0.587500,-2.082885)
				(0.591667,-2.141265)
				(0.595833,-2.193169)
				(0.600000,-2.238536)
				(0.604167,-2.277324)
				(0.608333,-2.309504)
				(0.612500,-2.335068)
				(0.616667,-2.354019)
				(0.620833,-2.366383)
				(0.625000,-2.372196)
				(0.629167,-2.371513)
				(0.633333,-2.364407)
				(0.637500,-2.350963)
				(0.641667,-2.331284)
				(0.645833,-2.305487)
				(0.650000,-2.273704)
				(0.654167,-2.236082)
				(0.658333,-2.192782)
				(0.662500,-2.143976)
				(0.666667,-2.089853)
				(0.670833,-2.030612)
				(0.675000,-1.966464)
				(0.679167,-1.897631)
				(0.683333,-1.824347)
				(0.687500,-1.746854)
				(0.691667,-1.665406)
				(0.695833,-1.580262)
				(0.700000,-1.491692)
				(0.704167,-1.399971)
				(0.708333,-1.305381)
				(0.712500,-1.208210)
				(0.716667,-1.108749)
				(0.720833,-1.007296)
				(0.725000,-0.904148)
				(0.729167,-0.799608)
				(0.733333,-0.693978)
				(0.737500,-0.587561)
				(0.741667,-0.480661)
				(0.745833,-0.373580)
				(0.750000,-0.266618)
				(0.754167,-0.160073)
				(0.758333,-0.054238)
				(0.762500,0.050596)
				(0.766667,0.154145)
				(0.770833,0.256129)
				(0.775000,0.356276)
				(0.779167,0.454321)
				(0.783333,0.550006)
				(0.787500,0.643082)
				(0.791667,0.733310)
				(0.795833,0.820460)
				(0.800000,0.904312)
				(0.804167,0.984659)
				(0.808333,1.061302)
				(0.812500,1.134056)
				(0.816667,1.202750)
				(0.820833,1.267223)
				(0.825000,1.327328)
				(0.829167,1.382933)
				(0.833333,1.433916)
				(0.837500,1.480174)
				(0.841667,1.521614)
				(0.845833,1.558160)
				(0.850000,1.589749)
				(0.854167,1.616334)
				(0.858333,1.637882)
				(0.862500,1.654373)
				(0.866667,1.665806)
				(0.870833,1.672189)
				(0.875000,1.673549)
				(0.879167,1.669924)
				(0.883333,1.661369)
				(0.887500,1.647950)
				(0.891667,1.629748)
				(0.895833,1.606857)
				(0.900000,1.579385)
				(0.904167,1.547450)
				(0.908333,1.511185)
				(0.912500,1.470731)
				(0.916667,1.426242)
				(0.920833,1.377885)
				(0.925000,1.325833)
				(0.929167,1.270271)
				(0.933333,1.211391)
				(0.937500,1.149395)
				(0.941667,1.084493)
				(0.945833,1.016900)
				(0.950000,0.946838)
				(0.954167,0.874535)
				(0.958333,0.800224)
				(0.962500,0.724143)
				(0.966667,0.646532)
				(0.970833,0.567634)
				(0.975000,0.487694)
				(0.979167,0.406960)
				(0.983333,0.325678)
				(0.987500,0.244095)
				(0.991667,0.162459)
				(0.995833,0.081013)
				(1.000000,-0.000000)
			};
			\addlegendentry{$k=3$}
			\addplot[red!70!black, thick] coordinates {
				(0.000000,0.000000)
				(0.004167,0.000161)
				(0.008333,0.001285)
				(0.012500,0.004330)
				(0.016667,0.010235)
				(0.020833,0.019920)
				(0.025000,0.034273)
				(0.029167,0.054148)
				(0.033333,0.080353)
				(0.037500,0.113649)
				(0.041667,0.154737)
				(0.045833,0.204259)
				(0.050000,0.262790)
				(0.054167,0.330832)
				(0.058333,0.408810)
				(0.062500,0.497070)
				(0.066667,0.595872)
				(0.070833,0.705393)
				(0.075000,0.825718)
				(0.079167,0.956843)
				(0.083333,1.098673)
				(0.087500,1.251019)
				(0.091667,1.413604)
				(0.095833,1.586057)
				(0.100000,1.767920)
				(0.104167,1.958648)
				(0.108333,2.157611)
				(0.112500,2.364098)
				(0.116667,2.577321)
				(0.120833,2.796420)
				(0.125000,3.020466)
				(0.129167,3.248469)
				(0.133333,3.479382)
				(0.137500,3.712107)
				(0.141667,3.945504)
				(0.145833,4.178395)
				(0.150000,4.409573)
				(0.154167,4.637810)
				(0.158333,4.861864)
				(0.162500,5.080486)
				(0.166667,5.292428)
				(0.170833,5.496454)
				(0.175000,5.691343)
				(0.179167,5.875901)
				(0.183333,6.048969)
				(0.187500,6.209425)
				(0.191667,6.356200)
				(0.195833,6.488278)
				(0.200000,6.604706)
				(0.204167,6.704601)
				(0.208333,6.787155)
				(0.212500,6.851640)
				(0.216667,6.897415)
				(0.220833,6.923931)
				(0.225000,6.930732)
				(0.229167,6.917463)
				(0.233333,6.883870)
				(0.237500,6.829803)
				(0.241667,6.755219)
				(0.245833,6.660182)
				(0.250000,6.544864)
				(0.254167,6.409545)
				(0.258333,6.254610)
				(0.262500,6.080554)
				(0.266667,5.887971)
				(0.270833,5.677558)
				(0.275000,5.450111)
				(0.279167,5.206516)
				(0.283333,4.947751)
				(0.287500,4.674877)
				(0.291667,4.389035)
				(0.295833,4.091435)
				(0.300000,3.783357)
				(0.304167,3.466138)
				(0.308333,3.141166)
				(0.312500,2.809876)
				(0.316667,2.473737)
				(0.320833,2.134247)
				(0.325000,1.792923)
				(0.329167,1.451296)
				(0.333333,1.110896)
				(0.337500,0.773252)
				(0.341667,0.439874)
				(0.345833,0.112255)
				(0.350000,-0.208149)
				(0.354167,-0.519916)
				(0.358333,-0.821672)
				(0.362500,-1.112101)
				(0.366667,-1.389945)
				(0.370833,-1.654016)
				(0.375000,-1.903202)
				(0.379167,-2.136472)
				(0.383333,-2.352884)
				(0.387500,-2.551585)
				(0.391667,-2.731822)
				(0.395833,-2.892941)
				(0.400000,-3.034394)
				(0.404167,-3.155738)
				(0.408333,-3.256642)
				(0.412500,-3.336883)
				(0.416667,-3.396352)
				(0.420833,-3.435050)
				(0.425000,-3.453091)
				(0.429167,-3.450699)
				(0.433333,-3.428206)
				(0.437500,-3.386050)
				(0.441667,-3.324773)
				(0.445833,-3.245017)
				(0.450000,-3.147519)
				(0.454167,-3.033105)
				(0.458333,-2.902691)
				(0.462500,-2.757268)
				(0.466667,-2.597904)
				(0.470833,-2.425732)
				(0.475000,-2.241947)
				(0.479167,-2.047795)
				(0.483333,-1.844570)
				(0.487500,-1.633600)
				(0.491667,-1.416246)
				(0.495833,-1.193889)
				(0.500000,-0.967922)
				(0.504167,-0.739747)
				(0.508333,-0.510760)
				(0.512500,-0.282345)
				(0.516667,-0.055869)
				(0.520833,0.167329)
				(0.525000,0.385945)
				(0.529167,0.598716)
				(0.533333,0.804431)
				(0.537500,1.001933)
				(0.541667,1.190127)
				(0.545833,1.367989)
				(0.550000,1.534566)
				(0.554167,1.688986)
				(0.558333,1.830461)
				(0.562500,1.958287)
				(0.566667,2.071857)
				(0.570833,2.170652)
				(0.575000,2.254253)
				(0.579167,2.322336)
				(0.583333,2.374680)
				(0.587500,2.411158)
				(0.591667,2.431747)
				(0.595833,2.436519)
				(0.600000,2.425645)
				(0.604167,2.399391)
				(0.608333,2.358114)
				(0.612500,2.302262)
				(0.616667,2.232369)
				(0.620833,2.149051)
				(0.625000,2.052999)
				(0.629167,1.944978)
				(0.633333,1.825821)
				(0.637500,1.696420)
				(0.641667,1.557723)
				(0.645833,1.410724)
				(0.650000,1.256463)
				(0.654167,1.096011)
				(0.658333,0.930469)
				(0.662500,0.760958)
				(0.666667,0.588612)
				(0.670833,0.414572)
				(0.675000,0.239977)
				(0.679167,0.065957)
				(0.683333,-0.106371)
				(0.687500,-0.275915)
				(0.691667,-0.441610)
				(0.695833,-0.602427)
				(0.700000,-0.757380)
				(0.704167,-0.905530)
				(0.708333,-1.045991)
				(0.712500,-1.177934)
				(0.716667,-1.300597)
				(0.720833,-1.413280)
				(0.725000,-1.515360)
				(0.729167,-1.606285)
				(0.733333,-1.685582)
				(0.737500,-1.752856)
				(0.741667,-1.807796)
				(0.745833,-1.850173)
				(0.750000,-1.879843)
				(0.754167,-1.896742)
				(0.758333,-1.900895)
				(0.762500,-1.892404)
				(0.766667,-1.871458)
				(0.770833,-1.838321)
				(0.775000,-1.793336)
				(0.779167,-1.736918)
				(0.783333,-1.669556)
				(0.787500,-1.591803)
				(0.791667,-1.504276)
				(0.795833,-1.407649)
				(0.800000,-1.302653)
				(0.804167,-1.190061)
				(0.808333,-1.070694)
				(0.812500,-0.945408)
				(0.816667,-0.815088)
				(0.820833,-0.680648)
				(0.825000,-0.543017)
				(0.829167,-0.403140)
				(0.833333,-0.261964)
				(0.837500,-0.120441)
				(0.841667,0.020488)
				(0.845833,0.159891)
				(0.850000,0.296856)
				(0.854167,0.430494)
				(0.858333,0.559948)
				(0.862500,0.684393)
				(0.866667,0.803047)
				(0.870833,0.915173)
				(0.875000,1.020081)
				(0.879167,1.117140)
				(0.883333,1.205770)
				(0.887500,1.285458)
				(0.891667,1.355750)
				(0.895833,1.416262)
				(0.900000,1.466676)
				(0.904167,1.506743)
				(0.908333,1.536289)
				(0.912500,1.555206)
				(0.916667,1.563463)
				(0.920833,1.561097)
				(0.925000,1.548215)
				(0.929167,1.524997)
				(0.933333,1.491686)
				(0.937500,1.448593)
				(0.941667,1.396091)
				(0.945833,1.334614)
				(0.950000,1.264650)
				(0.954167,1.186742)
				(0.958333,1.101481)
				(0.962500,1.009502)
				(0.966667,0.911480)
				(0.970833,0.808126)
				(0.975000,0.700180)
				(0.979167,0.588408)
				(0.983333,0.473593)
				(0.987500,0.356537)
				(0.991667,0.238045)
				(0.995833,0.118930)
				(1.000000,-0.000000)
			};
			\addlegendentry{$k=5$}
			\draw[blue!70!black, dashed, thin] (axis cs:0.252891,-4) -- (axis cs:0.252891,7);
			\draw[red!70!black, dashed, thin] (axis cs:0.172157,-4) -- (axis cs:0.172157,7);
			\node[red!70!black, font=\scriptsize, anchor=east] at (axis cs:0.168,-3.2) {$r_{3,5}$};
			\node[blue!70!black, font=\scriptsize, anchor=west] at (axis cs:0.262,-3.2) {$r_{3,3}$};
			\node[anchor=north, font=\small] at (axis description cs:0.5,-0.10) {};
			\node[anchor=south, rotate=90, font=\small] at (axis description cs:-0.12,0.5) {$R_{3,k}(r)$};
		\end{axis}
	\end{tikzpicture}
	\caption{Radial profiles $R_{3,3}$ and $R_{3,5}$ on $0\le r\le1$ for $d=3$. The dashed lines mark the corresponding turning radii.}\label{figure1}
\end{figure}
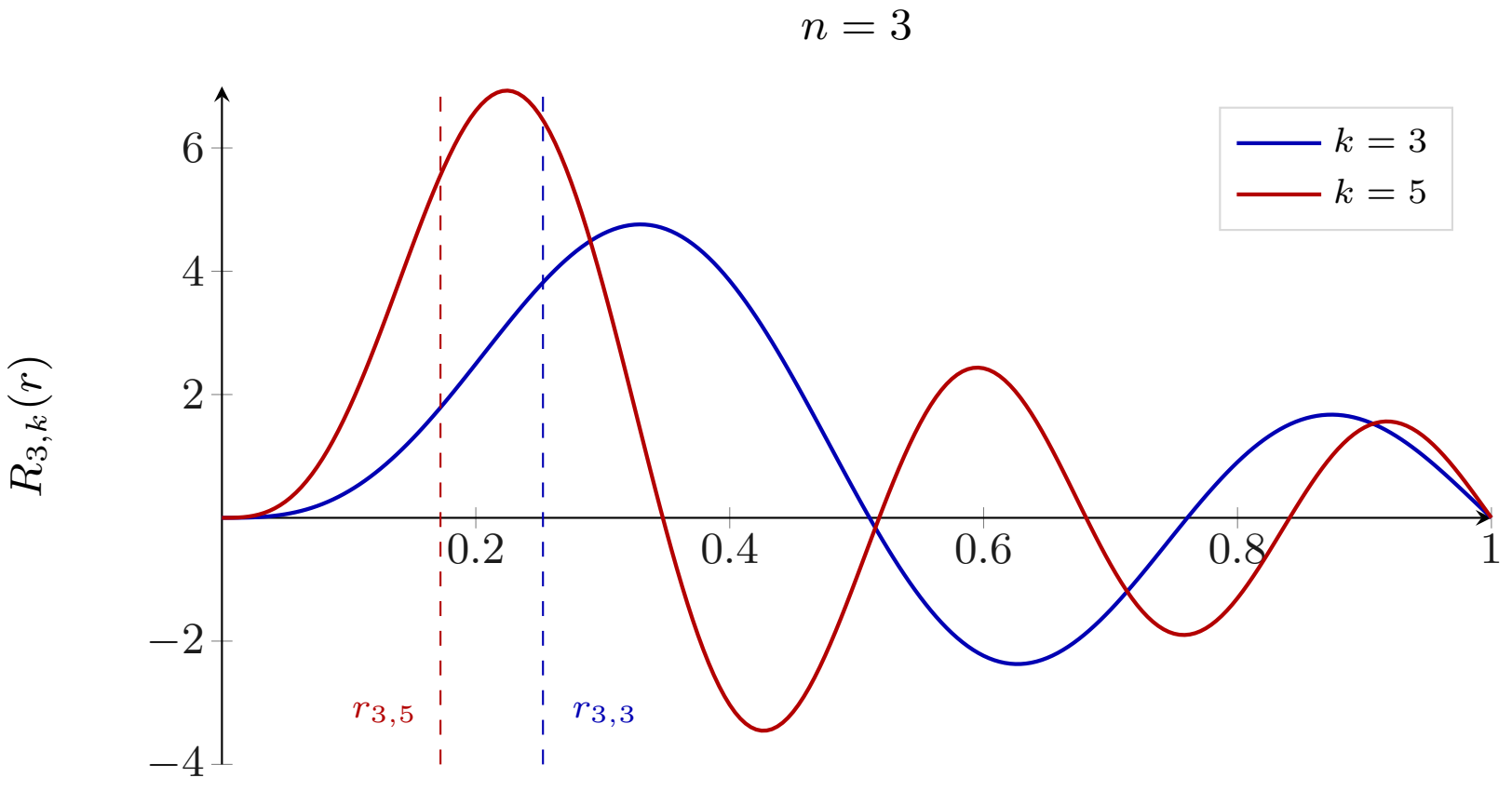

Roughly speaking, a mode with larger $k$ penetrates deeper into the ball, see Figure \ref{figure1}.
According to this principle, we decompose   $\mathcal{I}_\lambda$ with respect to $k$. Specifically, we
fix a sufficiently small $c_0>0$ and a sufficiently large dyadic
integer $M_0$. For each integer $j\geq0$ with $2^{j+1}M_0\leq c_0\lambda$, set
\begin{equation}\label{eq:scales-intro}
	\mathcal I_{j,\lambda}=\{(n,k)\in\mathcal I_\lambda:2^jM_0\leq k<2^{j+1}M_0\}
\end{equation}
and
\begin{gather}\label{def:low-high}
	\mathcal I_{\mathrm{low},\lambda}=\{(n,k)\in\mathcal I_\lambda:k<M_0\},\,\,
	\mathcal I_{\mathrm{high},\lambda}=\mathcal I_\lambda\setminus
	\Big(\mathcal I_{\mathrm{low},\lambda}\cup\bigcup_j\mathcal I_{j,\lambda}\Big).
\end{gather}

\begin{remark}
	\label{rem:distribution of quantum numbers}
	For $\lambda$ large enough such that $2M_0\leq c_0\lambda$, the largest
	admissible index $j_{\max}$ satisfies $2^{j_{\max}+1}M_0\leq c_0\lambda<2^{j_{\max}+2}M_0$. Hence
	$\mathcal I_{\mathrm{high},\lambda}\subset\{(n,k)\in\mathcal I_\lambda:
	k\geq c_0\lambda/2\}$. We also note that the following properties of $\mathcal{I}_{\lambda}$:
	\begin{itemize}
		\item[(a)] By Lemma~\ref{lem:classical-zeros}(a), $\lambda_{n,k+1}-\lambda_{n,k}\geq\pi$. This means that
		each degree $n$ occurs  at most once in $\mathcal I_\lambda$.
		\item[(b)] Fix an admissible  $j$ and $(n,k)\in\mathcal I_{j,\lambda}$. If $k\geq\nu$, then Lemma~\ref{lem:classical-zeros}(d) gives
		$\lambda\leq\lambda_{n,k}\lesssim k$. This is impossible with
		$k\leq c_0\lambda$ when $c_0$ is sufficiently small. Hence, we only consider $k\leq \nu$.
		Lemma~\ref{lem:classical-zeros}(d) then gives
		\begin{align*}
			\lambda_{n,k}\sim\nu,\,\,
			\lambda_{n,k}-\nu\sim\nu^{\frac13}k^{\frac23}.
		\end{align*}
		Since $\lambda\leq\lambda_{n,k}\leq\lambda+1$, we have $\lambda_{n,k}\sim\lambda$.
		By \eqref{eq:normalization-scales} and \eqref{eq:turning-depth}, we obtain
		\begin{equation}\label{eq:depth}
		\begin{aligned}
			n\sim\nu\sim\lambda,\qquad
			\lambda_{n,k}-\nu&\sim\lambda^{\frac13}2^{\frac{2j}{3}},&
			a_{n,k}&\sim\lambda^{\frac23}2^{-\frac j6},\\
			1-r_{n,k}&\sim\left(\frac{2^j}{\lambda}\right)^{\frac23},&
			|n-\lambda|&\lesssim\lambda^{\frac13}2^{\frac{2j}{3}}.
		\end{aligned}
		\end{equation}
	\end{itemize}
\end{remark}

Let $f_j$ be the contribution of the $j$-th block,
\begin{align*}
	f_j(r\omega)=\sum_{(n,k)\in\mathcal I_{j,\lambda}}R_{n,k}(r)A_{n,k}(\omega).
\end{align*}
Then we decompose
\begin{align}\label{decomposition-1}
	\chi_\lambda f=f_{\mathrm{low}}+\sum_j f_j+f_{\mathrm{high}}.
\end{align}
 $f_{\mathrm{low}}$ and $f_{\mathrm{high}}$ are the corresponding sums over
$\mathcal I_{\mathrm{low},\lambda}$ and $\mathcal I_{\mathrm{high},\lambda}$.
Here and below, sums over the blocks run over $j\geq0$ with $2^{j+1}M_0\leq c_0\lambda$.
The two extreme ranges admit separate estimates.
\begin{enumerate}[(i)]
	\item \emph{Low radial indices} $k<M_0$, with $M_0$ a fixed large
	constant. There are only $O(M_0)$ pairs $(n,k)$, and
	Theorem~\ref{thm:frequency} gives the required bound
	(see Proposition~\ref{sp:prop:low}).

    \item \emph{High radial indices} $k\gtrsim c_0\lambda$.
    In this range $a_{n,k}\lesssim_{c_0}\lambda^{1/2}$, and we can use
    the plane-wave expansion and the Stein--Tomas estimate
    (see Proposition~\ref{sp:prop:high}).
\end{enumerate}

On the intermediate blocks, by \eqref{eq:turning-depth},
$1-r_{n,k}\sim(2^j/\lambda)^{2/3}$.
For the rest of the proof, $M_0$ is fixed. Thus $k\sim 2^j$ on
$\mathcal I_{j,\lambda}$. We decompose the classically allowed region
$r_{n,k}<r\leq1$ according to the local momentum $p_{n,k}$.
By \eqref{eq:momentum-factorization},
\begin{equation}\label{eq:psize}
	p_{n,k}(r)^2
	=\lambda_{n,k}^2\frac{(r-r_{n,k})(r+r_{n,k})}{r^2}
	\sim\lambda^2(r-r_{n,k}).
\end{equation}
We therefore decompose the distance from $r_{n,k}$ into dyadic scales by setting
\begin{equation}\label{eq:delta}
	\begin{split}
		\delta_{j,l}&=C_0\Bigl(\frac{2^jM_0}{\lambda}\Bigr)^{2/3}2^{-l},\\
		0\le l\le
		l_*(j)&=\Bigl\lfloor\log_2\Bigl(\frac{C_0}{L_0}(2^jM_0)^{2/3}\Bigr)\Bigr\rfloor.
	\end{split}
\end{equation}
Here $C_0$ is sufficiently large, $L_0\geq1$ is fixed and
$C_0 M_0^{2/3}\geq L_0$. We choose $c_0$ small enough that
$C_0(c_0/2)^{2/3}\leq 1/8$.
For $C_0$ sufficiently large, $1-r_{n,k}\leq\delta_{j,0}$ for each $(n,k)\in\mathcal I_{j,\lambda}$.
Since $\delta_{j,l+1}=\delta_{j,l}/2$, the following shells cover $[r_{n,k},1]$.
\begin{equation}\label{eq:shell}
	\begin{aligned}
		\mathcal S_{n,k}^{j,l}&:=\Bigl[r_{n,k}+\frac{\delta_{j,l}}2,
		r_{n,k}+2\delta_{j,l}\Bigr],\,\, 0\leq l\leq l_*(j),\\
		\mathcal S_{n,k}^{j,*}&:=\Bigl[r_{n,k},r_{n,k}+\delta_{j,l_*(j)}\Bigr].
	\end{aligned}
\end{equation}
On the shell $\mathcal{S}_{n,k}^{j,l}$, $r-r_{n,k}\sim\delta_{j,l}$, so \eqref{eq:psize} gives
\begin{equation}\label{eq:psqrt}
	p_{n,k}(r)\sim\lambda\sqrt{\delta_{j,l}}.
\end{equation}
On an intersection $\mathcal S_{n,k}^{j,l}\cap\mathcal S_{m,k'}^{j,l}$,
the identity
\[
 p_{n,k}-p_{m,k'}
 =\frac{\lambda_{n,k}^2-\lambda_{m,k'}^2-(n-m)(n+m+d-2)r^{-2}}
 {p_{n,k}+p_{m,k'}}
\]
shows that $|p_{n,k}-p_{m,k'}|\sim|n-m|/\sqrt{\delta_{j,l}}$ whenever
$|n-m|$ is sufficiently large. Indeed, the squared frequencies differ
by at most $2\lambda+1$, while $n,m\sim\lambda$ and $r\sim1$.

We split the sine in \eqref{eq:WKB2} into two travelling waves,
\begin{equation}\label{eq:split}
	\sin\Theta_{n,k}=\frac1{2i}
	\bigl(e^{i\Theta_{n,k}}-e^{-i\Theta_{n,k}}\bigr).
\end{equation}
Let $\zeta\in C^\infty(\mathbb R)$ be nonincreasing, with $\zeta(t)=1$ for $t\leq1$ and $\zeta(t)=0$ for $t\geq2$, and set
$
\psi(t)=\zeta(t)-\zeta(2t).
$
Then $\psi\geq0$ and $\operatorname{supp}\psi\subset[1/2,2]$.
For $\rho=r-r_{n,k}$ and $0<r\leq1$, we have $\rho\leq\delta_{j,0}$.
The cutoff sum therefore telescopes to
\[\zeta\!\left(\frac{2\rho}{\delta_{j,l_*(j)}}\right)+
\sum_{l=0}^{l_*(j)}\psi\!\left(\frac{\rho}{\delta_{j,l}}\right)
=\zeta\!\left(\frac{\rho}{\delta_{j,0}}\right)=1.
\]
For these $l$ and $\sigma\in\{-1,1\}$, define
\begin{align*}
	b_{n,k}^{\sigma,l}(r)=-\frac{\sigma R_{n,k}'(1)}
	{2ir^{\frac{d-1}{2}}\sqrt{p_{n,k}(1)p_{n,k}(r)}}
	\,\psi\left(\frac{r-r_{n,k}}{\delta_{j,l}}\right).
\end{align*}
We extend the oscillatory summands by zero for $r\leq r_{n,k}$.
For $r>1$ we use the same formula as for $r_{n,k}<r\leq1$, so that
radial integrations by parts have no boundary terms at $r=1$.
For $0\leq l\leq l_*(j)$ set
\begin{equation}\label{eq:fMl}
	f_{j,l}^{\sigma}(r\omega)
	=\sum_{(n,k)\in\mathcal I_{j,\lambda}}
	b_{n,k}^{\sigma,l}(r)\,e^{i\sigma\Theta_{n,k}(r)}A_{n,k}(\omega),\,\,\sigma=\pm1.
\end{equation}
The signs $\sigma=\pm1$ describe the two directions of radial propagation.
Set $f_{j,l}^{\sigma}=0$ for $l>l_*(j)$. The resulting decomposition is
\begin{equation}\label{eq:decomp}
	\chi_\lambda f
	=f_{\mathrm{low}}+f_{\mathrm{high}}
	+\sum_{j}\Bigl(f_j-\sum_{\sigma=\pm1}\sum_{l=0}^{l_*(j)}f_{j,l}^{\sigma}\Bigr)
	+\sum_{\sigma=\pm1}\sum_{l\ge0}\sum_{j}f_{j,l}^{\sigma}.
\end{equation}

The last task is to estimate $f_{j,l}^\sigma$ in \eqref{eq:decomp}. To achieve this,  we will exploit radial and
angular oscillations simultaneously, see Proposition \ref{sp:prop:shell}.

\section{Proof of Theorem \ref{thm:spectral-projection}}
\label{sec:spectral-projection}
In this section, we  aim to prove Theorem~\ref{thm:spectral-projection}
by using the decomposition \eqref{eq:decomp}.
We first estimate $f_{\mathrm{low}}$ and $f_{\mathrm{high}}$
by using Theorem~\ref{thm:frequency} and the Stein--Tomas
restriction theorem respectively.
For the intermediate radial indices, we estimate the remainder
in the WKB approximation and show how to sum the $L^{q_d}$
estimates for $f_{j,l}^{\sigma}$ over $j$ and $l$.
The proof of Proposition~\ref{sp:prop:shell} will be given in
Section~\ref{sec:shell}.

We begin with the contribution of $\mathcal{I}_{low,\lambda}$.
\begin{proposition}\label{sp:prop:low}
	For $f\in L^2(\Omega)$, the contribution from
	$\mathcal I_{\mathrm{low},\lambda}$ satisfies
	\begin{equation}\label{eq:low-range}
		\|f_{\mathrm{low}}\|_{L^{q_d}(\Omega)}
		\lesssim \lambda^{\mu(d,q_d)}\|f\|_{L^2(\Omega)}.
	\end{equation}
\end{proposition}

\begin{proof}
Since only finitely many modes occur for bounded $\lambda$,	we may assume that $\lambda$ is sufficiently large compared with $M_0$.
	Fix $(n,k)\in\mathcal I_{\mathrm{low},\lambda}$.
	First, assume that $k\geq\nu$. Then, Lemma~\ref{lem:classical-zeros}(d) gives
	$\lambda\leq\lambda_{n,k}\lesssim k<M_0$ which contradicts with the assumption that $\lambda$
    is sufficiently large.
	Thus $k<\nu$. 
	Applying Lemma~\ref{lem:classical-zeros}(d) again we get $n\sim\lambda_{n,k}\sim \lambda$. 
    By definition, we have $\#\mathcal I_{\mathrm{low},\lambda}\lesssim M_0$.
	Therefore, we apply Theorem~\ref{thm:frequency} for each fixed $(n,k)\in\mathcal I_{\mathrm{low},\lambda}$ 
    to obtain
	\begin{align*}
		\|R_{n,k}A_{n,k}\|_{L^{q_d}(\Omega)}
		\lesssim \lambda_{n,k}^{\mu(d,q_d)}\|A_{n,k}\|_{L^2(\mathbb S^{d-1})}
		\lesssim \lambda^{\mu(d,q_d)}\|A_{n,k}\|_{L^2(\mathbb S^{d-1})}.
	\end{align*}
	Since $M_0$ is fixed, the triangle inequality, Cauchy--Schwarz and orthogonality give
	\begin{align*}
		\|f_{\mathrm{low}}\|_{L^{q_d}(\Omega)}
		&\lesssim \lambda^{\mu(d,q_d)}
		(\#\mathcal I_{\mathrm{low},\lambda})^{1/2}
		\Big(\sum_{(n,k)\in\mathcal I_{\mathrm{low},\lambda}}
		\|A_{n,k}\|_{L^2(\mathbb S^{d-1})}^2\Big)^{1/2}\lesssim \lambda^{\mu(d,q_d)}\|f\|_{L^2(\Omega)}.
	\end{align*}
\end{proof}

\begin{proposition}\label{sp:prop:high}
	For $f\in L^2(\Omega)$, the contribution from
	$\mathcal I_{\mathrm{high},\lambda}$ satisfies
	\begin{equation}\label{eq:high-range}
		\|f_{\mathrm{high}}\|_{L^{q_d}(\Omega)}
		\lesssim \lambda^{\mu(d,q_d)}\|f\|_{L^2(\Omega)}.
	\end{equation}
\end{proposition}

\begin{proof}
	Fix $(n,k)\in\mathcal I_{\mathrm{high},\lambda}$.
	If $2M_0\leq c_0\lambda$, then $k>c_0\lambda/2$ by the choice of
	$j_{\max}$ in Remark~\ref{rem:distribution of quantum numbers}.
	Otherwise, $k\geq M_0>c_0\lambda/2$. Hence Lemma~\ref{lem:classical-zeros}(a) gives
	\begin{equation}\label{eq:large-k-range}
		\frac{c_0\lambda}{2}<k
		\leq\frac{\lambda_{n,k}}{\pi}
		\leq\frac{\lambda+1}{\pi}.
	\end{equation}

	For $\nu>\tfrac12$ and $k\leq\nu$, Lemma~\ref{lem:classical-zeros}(d)
	gives $\nu\sim\lambda_{n,k}\sim\lambda$. Using the lower bound for
	$k$ in \eqref{eq:large-k-range} together with
	\eqref{eq:normalization-scales}, we obtain
	\begin{align*}
		a_{n,k}\sim\nu^{2/3}k^{-1/6}
		\lesssim\lambda^{1/2}.
	\end{align*}
	For $\nu>\tfrac12$ and $k>\nu$,
	the upper bound for $k$ in
	\eqref{eq:large-k-range} and \eqref{eq:normalization-scales}
	give
	$a_{n,k}\sim k^{1/2}\lesssim\lambda^{1/2}$.
	Combining this with
	$\lambda_{n,k}\leq\lambda+1$ gives
	\begin{equation}\label{eq:large-k-normalization}
		a_{n,k}\lambda_{n,k}^{\frac{d-2}{2}}\lesssim_{c_0}\lambda^{\frac{d-1}{2}}
		\,\,\,\text{for all }(n,k)\in\mathcal I_{\mathrm{high},\lambda}.
	\end{equation}

	Let $t>0$, write
	\begin{align*}
		\mathcal E_tF(x)=\int_{\mathbb S^{d-1}}e^{itx\cdot\theta}F(\theta)\,d\theta.
	\end{align*}
	For $r>0$, applying the Funk--Hecke formula \eqref{eq:funk-hecke}
    to $A_{n,k}\in E_n$ with $K(u)=e^{irtu}$ and setting $z=rt$, we obtain
    \begin{align*}
        \mathcal E_t A_{n,k}(r\omega)
        =|\mathbb S^{d-2}|\, A_{n,k}(\omega)\int_{-1}^1
        e^{izu}P_n(u)(1-u^2)^{\frac{d-3}{2}}\,du .
    \end{align*}
To treat the integral, we use Rodrigues' formula
\[
 (1-u^2)^{\frac{d-3}{2}}P_n(u)=
 \frac{(-1)^n\Gamma(\frac{d-1}{2})}{2^n\Gamma(n+\frac{d-1}{2})}
 \frac{d^n}{du^n}(1-u^2)^{n+\frac{d-3}{2}} .
\]
Indeed, by Leibniz's rule, after dividing the right hand side by
$(1-u^2)^{\frac{d-3}{2}}$, we obtain a linear combination of
$(1-u)^{n-j}(1+u)^j$, $0\leq j\leq n$, whose value at $u=1$ is one.
Since the derivatives of $(1-u^2)^{n+\frac{d-3}{2}}$ of order less
than $n$ vanish at $u=\pm1$, integrating by parts $n$ times shows
that the resulting polynomial is orthogonal to all polynomials of
degree less than $n$ with respect to the weight $(1-u^2)^{\frac{d-3}{2}}$.
This characterizes $P_n$.
Thus, using $n+\frac{d-3}{2}=\nu-\frac12$ and integrating by parts
$n$ times, we obtain
\begin{align*}
 &\int_{-1}^1e^{izu}P_n(u)(1-u^2)^{\frac{d-3}{2}}\,du=\frac{(iz)^n\Gamma(\frac{d-1}{2})}{2^n\Gamma(\nu+\frac12)}
 \int_{-1}^1 e^{izu}(1-u^2)^{\nu-\frac12}\,du .
\end{align*}
No boundary terms arise since the derivatives of order less than $n$ of
$(1-u^2)^{n+\frac{d-3}{2}}$ vanish at $\pm1$. By the beta integral and
$\Gamma(h+\frac12)=\frac{(2h)!\sqrt\pi}{4^h h!}$, we obtain
\begin{align*}
 \int_{-1}^1 e^{izu}(1-u^2)^{\nu-\frac12}\,du
 &=\sum_{h=0}^\infty\frac{(-1)^h z^{2h}}{(2h)!}
 \frac{\Gamma(h+\frac12)\Gamma(\nu+\frac12)}{\Gamma(h+\nu+1)}\\
 &=\sqrt\pi\,\Gamma\left(\nu+\frac12\right)
 \left(\frac2z\right)^\nu J_\nu(z),
\end{align*}
where the last equality follows from \eqref{eq:series}. Substituting
$|\mathbb S^{d-2}|=\frac{2\pi^{\frac{d-1}{2}}}{\Gamma(\frac{d-1}{2})}$, we conclude that
\[
 \mathcal E_t A_{n,k}(r\omega)
 =(2\pi)^{\frac d2}i^n(rt)^{-\frac{d-2}{2}}
 J_\nu(rt)A_{n,k}(\omega).
\]

	Consequently,
	\begin{align}\label{eq:spherical}
		R_{n,k}A_{n,k}=\mathcal E_{\lambda_{n,k}}(d_{n,k}A_{n,k}),
		\,\,
		d_{n,k}=i^{-n}\frac{a_{n,k}\lambda_{n,k}^{\frac{d-2}{2}}}{(2\pi)^{\frac d2}}.
	\end{align}
	By \eqref{eq:large-k-normalization}, we also get
	$|d_{n,k}|\lesssim\lambda^{\frac{d-1}{2}}$.

	For $|x|\leq1$ and $\theta\in\mathbb S^{d-1}$, the Taylor expansion gives
	\begin{align*}
		e^{i(\lambda_{n,k}-\lambda)x\cdot\theta}
		=\prod_{b=1}^d
		\sum_{h=0}^{\infty}
		\frac{[i(\lambda_{n,k}-\lambda)x_b\theta_b]^h}{h!}
		=\sum_{\alpha\in\mathbb N_0^d}
		\frac{i^{|\alpha|}x^\alpha\theta^\alpha}{\alpha!}
		(\lambda_{n,k}-\lambda)^{|\alpha|}.
	\end{align*}
	Since $0\leq\lambda_{n,k}-\lambda\leq1$, the series converges
	absolutely and uniformly. The definition together with \eqref{eq:spherical} yields
	\begin{align*}
		f_{\mathrm{high}}(x)&
		=\sum_{(n,k)\in \mathcal{I}_{\mathrm{high},\lambda}}\mathcal{E}_{\lambda_{n,k}}(d_{n,k}A_{n,k})(x)\\
		&=\sum_{(n,k)\in \mathcal{I}_{\mathrm{high},\lambda}}\int_{\mathbb S^{d-1}}e^{i(\lambda_{n,k}-\lambda)x\cdot\theta}e^{i\lambda x\cdot\theta}(d_{n,k}A_{n,k})(\theta)\,d\theta\\
		&
		=\sum_{\alpha\in\mathbb N_0^d}
		\frac{i^{|\alpha|}x^\alpha}{\alpha!}
		\mathcal E_\lambda\Big(
		\theta^\alpha\sum_{(n,k)\in\mathcal I_{\mathrm{high},\lambda}}
		d_{n,k}(\lambda_{n,k}-\lambda)^{|\alpha|}A_{n,k}\Big)(x),
	\end{align*}
	where in the last equality we use  the above Taylor expansion.
	 Using $|\theta^\alpha|\leq1$ and then applying
	orthogonality, we obtain
	\begin{align*}
		&\Big\|\theta^\alpha
		\sum_{(n,k)\in\mathcal I_{\mathrm{high},\lambda}}d_{n,k}
		(\lambda_{n,k}-\lambda)^{|\alpha|}A_{n,k}\Big\|_{L^2(\mathbb S^{d-1})}^2\\
		&\quad\leq
		\sum_{(n,k)\in\mathcal I_{\mathrm{high},\lambda}}|d_{n,k}|^2
		(\lambda_{n,k}-\lambda)^{2|\alpha|}\|A_{n,k}\|_{L^2(\mathbb S^{d-1})}^2
		\lesssim\lambda^{d-1}\|f_{\mathrm{high}}\|_{L^2(\Omega)}^2 .
	\end{align*}
	By the Stein--Tomas estimate~\cite{Stein} and Cauchy-Schwarz's inequality, we have
\begin{align*}
 \|\mathcal E_\lambda F\|_{L^{q_d}(\R^d)}
 &\leq \lambda^{-\frac d{q_d}}
 \|\mathcal E_1 F\|_{L^{\frac{2(d+1)}{d-1}}(\R^d)}^{\frac{2(d+1)}{(d-1)q_d}}
 \|\mathcal E_1 F\|_{L^\infty(\R^d)}^{1-\frac{2(d+1)}{(d-1)q_d}}\lesssim\lambda^{-\frac d{q_d}}\|F\|_{L^2(\mathbb S^{d-1})} .
\end{align*}
Using $|x|\leq1$ on $\Omega$ and $\frac{d-1}{2}-\frac{d}{q_d}=\mu(d,q_d)$, we obtain
	\begin{align*}
		\|f_{\mathrm{high}}\|_{L^{q_d}(\Omega)}
		\lesssim\sum_{\alpha\in\mathbb N_0^d}
		\frac{\lambda^{\frac{d-1}{2}-\frac{d}{q_d}}}{\alpha!}\|f_{\mathrm{high}}\|_{L^2(\Omega)}
		\lesssim_{c_0}\lambda^{\mu(d,q_d)}\|f\|_{L^2(\Omega)}.
	\end{align*}
\end{proof}
We turn to the intermediate blocks in \eqref{eq:scales-intro}. In the following,
we  control the last two sums in \eqref{eq:decomp}.

\begin{proposition}\label{sp:prop:radial-remainder}
For each block $j$ in \eqref{eq:scales-intro} we have
\begin{equation}\label{eq-interior-bound}
 \Big\|f_j-\sum_{l=0}^{l_*(j)}\sum_{\sigma=\pm1}f_{j,l}^{\sigma}
 \Big\|_{L^{q_d}(\Omega)}
 \lesssim\lambda^{\mu(d,q_d)}2^{-\frac{j}{3(3d+2)}}\|f_j\|_{L^2(\Omega)}.
\end{equation}
For $(n,k)\in\mathcal I_{j,\lambda}$, $0\leq l\leq l_*(j)$ and $\sigma=\pm1$,
we have $\operatorname{supp}b_{n,k}^{\sigma,l}\subseteq\mathcal S_{n,k}^{j,l}$ and
\begin{equation}\label{eq:symbol}
 \|\partial_r^a b_{n,k}^{\sigma,l}\|_{L^\infty(0,\infty)}
 \lesssim(\lambda/2^j)^{1/6}\delta_{j,l}^{-1/4-a},
 \qquad a=0,1,2.
\end{equation}
Moreover,
\begin{equation}\label{eq:radial-global}
 \sup_{0<r\leq1}\sum_{(n,k)\in\mathcal I_{j,\lambda}}|R_{n,k}(r)|^2
 \lesssim\lambda^{2/3}2^{j/3}.
\end{equation}
\end{proposition}

\begin{proposition}\label{sp:prop:shell}
Let $j$ be a block index in \eqref{eq:scales-intro},
$0\leq l\leq l_*(j)$ and $\sigma=\pm1$. Then
\begin{equation}\label{eq:shell-estimate}
 \|f_{j,l}^{\sigma}\|_{L^{q_d}(\Omega)}
 \lesssim\lambda^{\mu(d,q_d)}
 \left[2^{-\frac{j+l}{4(3d+2)}}+2^{-\frac{l}{2(3d+2)}}
 \left(\frac{2^j}{\lambda}\right)^{\frac{1}{3(3d+2)}}\right]\|f_j\|_{L^2(\Omega)} .
\end{equation}
\end{proposition}
The proof of this proposition will be postponed in next section.
\begin{proof}[Proof of Theorem~\ref{thm:spectral-projection} under Proposition \ref{sp:prop:radial-remainder} and \ref{sp:prop:shell}]
Applying Propositions~\ref{sp:prop:low} and~\ref{sp:prop:high} to
$\chi_\lambda f$, we find
\[
 \|f_{\mathrm{low}}\|_{L^{q_d}(\Omega)}+\|f_{\mathrm{high}}\|_{L^{q_d}(\Omega)}
 \lesssim\lambda^{\mu(d,q_d)}\|\chi_\lambda f\|_{L^2(\Omega)}.
\]
By \eqref{eq-interior-bound}, Cauchy--Schwarz, we obtain
\begin{equation}\label{eq:total-radial-remainder}
 \sum_j\left\|f_j-\sum_{\sigma=\pm1}\sum_{l\geq0}f_{j,l}^{\sigma}
 \right\|_{L^{q_d}(\Omega)}
 \lesssim\lambda^{\mu(d,q_d)}\Big(\sum_{j\geq0}2^{-\frac{2j}{3(3d+2)}}\Big)^{1/2}
 \|\chi_\lambda f\|_{L^2(\Omega)}.
\end{equation}
For fixed $l\geq0$ and $\sigma=\pm1$, Proposition~\ref{sp:prop:shell} gives
\[
 \Big\|\sum_j f_{j,l}^\sigma\Big\|_{L^{q_d}(\Omega)}
 \lesssim \lambda^{\mu(d,q_d)}2^{-\frac{l}{4(3d+2)}}
 \sum_j\left[2^{-\frac{j}{4(3d+2)}}+\left(\frac{2^j}{\lambda}\right)^{\frac{1}{3(3d+2)}}\right]
 \|f_j\|_{L^2(\Omega)} .
\]
Since $2^{j_{\max}}\leq\lambda$, the weights satisfy
\[
 \sum_{j=0}^{j_{\max}}\left[2^{-\frac{j}{4(3d+2)}}
       +\left(\frac{2^j}{\lambda}\right)^{\frac{1}{3(3d+2)}}\right]^2
 \lesssim\sum_{j\geq0}2^{-\frac{j}{2(3d+2)}}
 +\sum_{j=0}^{j_{\max}}2^{-\frac{2(j_{\max}-j)}{3(3d+2)}}\lesssim1.
\]
Applying Cauchy--Schwarz's inequality again  yields
\begin{equation}\label{eq:endpoint-sum}
 \Big\|\sum_j f_{j,l}^\sigma\Big\|_{L^{q_d}(\Omega)}
 \lesssim\lambda^{\mu(d,q_d)}2^{-\frac{l}{4(3d+2)}}\|\chi_\lambda f\|_{L^2(\Omega)}.
\end{equation}
Summing over $l$ and $\sigma$ and combining the estimates in
\eqref{eq:decomp} proves \eqref{eq:spectral-endpoint}.
\end{proof}
\subsection{The remainder estimate}

We start with the spectral gap estimate.
\begin{lemma}\label{sp:lem:degree-packing}
	For $m>n\geq0$ and $k\geq1$, we have the following spectral gap estimates
	\begin{equation}\label{eq:degree-comparison}
		(m-n)(m+n+d-2)\leq\lambda_{m,k}^2-\lambda_{n,k}^2,
		\,\,
		\lambda_{m,k}\leq\frac{2m+d-2}{2n+d-2}\lambda_{n,k}.
	\end{equation}
	For each fixed $k$, $\# \{n:(n,k)\in \mathcal{I}_{\lambda},n\sim \lambda\}=O(1)$. Moreover, for an interval $J\subset \R$, it holds
	\begin{equation}\label{eq:packing}
		\#\{(n,k)\in\mathcal I_{j,\lambda}:n\in J\}
		\lesssim1+(2^j/\lambda)^{1/3}|J|.
	\end{equation}
\end{lemma}
\begin{proof}
	The quadratic form adapted to the Schr\"odinger operator $\mathsf{H}_n$ defined in \eqref{eq:Hn} is
\[
 q_n[g]=\int_0^1\left(|g'(r)|^2+\frac{V_n(1)}{r^2}|g(r)|^2\right)\,dr,\,\,\,\,
 V_n(1)=\left(n+\frac{d-2}{2}\right)^2-\frac14.
\]
For $d\geq3$ we have $V_n(1)\geq0$. By Hardy's inequality,
for $g\in H_0^1(0,1)$ we have
\[
 \|g'\|_{L^2(0,1)}^2
 \leq q_n[g]\leq\bigl(1+4V_n(1)\bigr)\|g'\|_{L^2(0,1)}^2,
\]
which implies that the form domain is $H_0^1(0,1)$.

Let $m>n\geq0$. We have
\begin{align*}
 q_m[g]-q_n[g]
 &=(m-n)(m+n+d-2)\int_0^1\frac{|g(r)|^2}{r^2}\,dr\\
 &\geq(m-n)(m+n+d-2)\|g\|_{L^2(0,1)}^2 .
\end{align*}
For the upper bound, observe that by Hardy's inequality,
\begin{align*}
 &\left(\frac{2m+d-2}{2n+d-2}\right)^2q_n[g]-q_m[g]=\left[\left(\frac{2m+d-2}{2n+d-2}\right)^2-1\right]
 \left(\|g'\|_{L^2(0,1)}^2-\frac14\int_0^1\frac{|g(r)|^2}{r^2}\,dr\right)\geq0.
\end{align*}
	Using the min--max formula
	\begin{align*}
		\lambda_{n,k}^2
		=\inf_{\substack{V\subset H_0^1(0,1)\\ \dim V=k}}
		\ \sup_{0\neq g\in V}\frac{q_n[g]}{\|g\|_{L^2(0,1)}^2},
	\end{align*}
	we obtain
	\begin{align}\label{lower-bound}
		\lambda_{n,k}^2+(m-n)(m+n+d-2)
		\leq\lambda_{m,k}^2
		\leq\Big(\frac{2m+d-2}{2n+d-2}\Big)^2\lambda_{n,k}^2.
	\end{align}

	We first count the degrees for a fixed radial index $k$.  Fix $k\geq1$ and  Let $n,m$  be the smallest and largest integers, such that
\[
(n,k),(m,k)\in\mathcal I_\lambda,\quad n,m\sim\lambda.
\]
Since \(m+n+d-2\sim\lambda\), it follows that
\[
\#\{n\sim\lambda:(n,k)\in\mathcal I_\lambda\}
\leq m-n+1\lesssim1.
\]
To prove \eqref{eq:packing}, fix two distinct pairs $(n,k),(m,k')$
in $\mathcal I_{j,\lambda}$ with $n,m\in J$. By
Remark~\ref{rem:distribution of quantum numbers} we may take $n<m$
and have $n,m\sim\lambda$. Every integer $\ell$ between $k$ and $k'$
satisfies $\ell\sim2^j$, so Lemma~\ref{lem:classical-zeros}(e) gives
	\begin{align*}
		\lambda_{n,\ell+1}-\lambda_{n,\ell}
		\sim 1+\left(\frac{\nu}{\ell}\right)^{1/3}
		\sim\left(\frac{\lambda}{2^j}\right)^{1/3}.
	\end{align*}
	Hence,
		\begin{align*}
		|\lambda_{n,k}-\lambda_{n,k'}|
		=\sum_{\ell=\min\{k,k'\}}^{\max\{k,k'\}-1}
		(\lambda_{n,\ell+1}-\lambda_{n,\ell})
		\gtrsim \left(\frac{\lambda}{2^j}\right)^{1/3}|k-k'|.
	\end{align*}

	Next, for fixed $k'$, we also get
	\begin{align*}
		0\leq\lambda_{m,k'}-\lambda_{n,k'}
		\leq\left(\frac{2m+d-2}{2n+d-2}-1\right)\lambda_{n,k'}.
	\end{align*}
	Since $n,m\sim\lambda$, basic computation yields
	\begin{align*}
        \frac{2m+d-2}{2n+d-2}-1=\frac{2(m-n)}{2n+d-2}
		\lesssim\frac{m-n}{\lambda}.
	\end{align*}
Since $\lambda_{n,k'}\leq\lambda_{m,k'}\leq\lambda+1$, we obtain
\[
 \left(\frac{\lambda}{2^j}\right)^{1/3}|k-k'|
 \lesssim |\lambda_{n,k}-\lambda_{n,k'}|
 \leq 1+\lambda_{m,k'}-\lambda_{n,k'}
 \lesssim m-n\leq |J|.
\]
The possible radial indices lie in an interval of length
$O((2^j/\lambda)^{1/3}|J|)$. For each of these indices there are
only $O(1)$ degrees by the first part of this lemma. This proves
\eqref{eq:packing}.
\end{proof}
\begin{proof}[Proof of Proposition~\ref{sp:prop:radial-remainder}]
Let $0\leq l\leq l_*(j)$, $\sigma\in\{-1,1\}$ and fix $j$.
By the support condition $\operatorname{supp}\psi\subset[1/2,2]$, the definition of $b_{n,k}^{\sigma,l}$
and \eqref{eq:shell}, we obtain
$
 \operatorname{supp}b_{n,k}^{\sigma,l}\subseteq\mathcal S_{n,k}^{j,l}.
$
On this shell, $r\sim1$ and
\[
 0<\frac{\delta_{j,l}}2\leq r-r_{n,k}\leq2\delta_{j,l}
 \leq2C_0(c_0/2)^{2/3}\leq\tfrac14.
\]
Thus the amplitude estimate in Proposition~\ref{sp:prop:radial-factor} applies
on the entire shell. Since
\[
 \left|\partial_r^a\psi\left(\frac{r-r_{n,k}}{\delta_{j,l}}\right)\right|
 \lesssim_a\delta_{j,l}^{-a},\qquad 0\leq a\leq2,
\]
the product rule gives \eqref{eq:symbol}. 

To prove \eqref{eq-interior-bound}, we set
$\Omega_{\mathrm{out}}=\{x\in\Omega:\ |x|\geq\tfrac12\}$ and decompose $\Omega:=\Omega_{\mathrm{out}} \cup (\Omega\setminus \Omega_{\mathrm{out}})$. Fix $(n,k)\in\mathcal I_{j,\lambda}$
and set $\rho=r-r_{n,k}$. For $\rho>0$, write
$$W_{n,k}(r)=-\dfrac{R'_{n,k}(1)\sin\Theta_{n,k}(r)}
         {r^{\frac{d-1}{2}}\sqrt{p_{n,k}(1)p_{n,k}(r)}}.$$
For $\rho\leq0$, we have
\begin{align*}
 \zeta\left(2\lambda^{2/3}(-\rho)\right)
 +\sum_{h\geq0}\psi\left(\frac{-\rho}{2^h\lambda^{-2/3}}\right)=1.
\end{align*}
Using this identity for $\rho\leq0$ and the partition of unity in
Section~\ref{sec:geometry} together with \eqref{eq:split} for $\rho>0$,
we obtain the following identity for $0<r\leq1$
\begin{align*}
&R_{n,k}(r)-\sum_{l=0}^{l_*(j)}\sum_{\sigma=\pm1}
b_{n,k}^{\sigma,l}(r)e^{i\sigma\Theta_{n,k}(r)}\\
&\quad=
\begin{cases}
\displaystyle
\zeta\left(2\lambda^{2/3}(-\rho)\right)R_{n,k}(r)
+\sum_{h\geq0}
 \psi\left(\frac{-\rho}{2^h\lambda^{-2/3}}\right)R_{n,k}(r),
& \rho\leq0,\\
\displaystyle
\zeta\left(\frac{2\rho}{\delta_{j,l_*(j)}}\right)R_{n,k}(r)
+\sum_{l=0}^{l_*(j)}
 \psi\left(\frac{\rho}{\delta_{j,l}}\right)(R_{n,k}(r)-W_{n,k}(r)),
& \rho>0.
\end{cases}
\end{align*}
For fixed $(n,k)\in\mathcal I_{j,\lambda}$,
we define
\begin{align*}
 b^{T}_{n,k}(r)=
 \begin{cases}
 \zeta\left(2\lambda^{2/3}(-\rho)\right)R_{n,k}(r), & \rho\leq0,\\
 \zeta\left(2\rho/\delta_{j,l_*(j)}\right)R_{n,k}(r), & \rho>0,
 \end{cases}
\end{align*}
and
\begin{align*}
 b^{A}_{n,k,l}(r)&=\psi(\rho/\delta_{j,l})(R_{n,k}(r)-W_{n,k}(r)),
       \,\,\rho>0,\quad 0\leq l\leq l_*(j),\\
 b^{F}_{n,k,h}(r)&=\psi\left(-\rho/(2^h\lambda^{-2/3})\right)R_{n,k}(r),
       \,\,h\geq0.
\end{align*}
With $b^{A}_{n,k,l}$ extended by zero to $\rho\leq0$, the radial
remainder on $\Omega_{\mathrm{out}}$ can be written as
\begin{align*}
 f_j-\sum_{l=0}^{l_*(j)}\sum_{\sigma=\pm1}f_{j,l}^{\sigma}
  &= \sum_{\mathcal I_{j,\lambda}}b^{T}_{n,k}A_{n,k}+\sum_{l=0}^{l_*(j)}\sum_{\mathcal I_{j,\lambda}}b^{A}_{n,k,l}A_{n,k}+\sum_{h\geq0}\sum_{\mathcal I_{j,\lambda}}b^{F}_{n,k,h}A_{n,k}.
\end{align*}

\textbf{An angular estimate on a radial strip.}
Let $\beta_{n,k}(r)$ denote an arbitrary family of measurable
functions supported in
\begin{align*}
	\left\{r\in[1/2,1]:\left|r-r_{n,k}\right|\leq C\delta_{j,l}\right\},
\end{align*}
with the bound
\begin{align*}
	|\beta_{n,k}(r)|\leq B\bigl(\tfrac{\lambda}{2^j}\bigr)^{1/6}\delta_{j,l}^{-1/4}.
\end{align*}
Here $B$ is independent of $n,k$.

At a fixed $r$, write
$\mathcal J(r)=\{(n,k)\in\mathcal I_{j,\lambda}:\beta_{n,k}(r)\neq0\}$.
For $(n,k)\in\mathcal J(r)$, or more generally for
$(n,k)\in\mathcal I_{j,\lambda}$, $0<r\leq2$ and $|r-r_{n,k}|\leq C\delta_{j,l}$,
using $0\leq\sqrt{\nu^2-\frac14}-n\leq\frac{d-2}{2}$, we   obtain
\[
|n-\lambda r|
\leq\frac{d-2}{2}+\lambda_{n,k}|r_{n,k}-r|+|\lambda_{n,k}-\lambda|r
\lesssim 1+\lambda\delta_{j,l}.
\]
Applying \eqref{eq:packing} we find that
\begin{equation}\label{eq:strip-count}
 \#\{(n,k)\in\mathcal I_{j,\lambda}:|r-r_{n,k}|\leq C\delta_{j,l}\}
 \lesssim 1+(2^j/\lambda)^{1/3}(\lambda\delta_{j,l}+1)
 \lesssim \lambda^{2/3}2^{j/3}\delta_{j,l}.
\end{equation}
In particular,
\begin{equation}\label{overlap}
 \#\{(n,k)\in\mathcal I_{j,\lambda}:r\in\operatorname{supp}b_{n,k}^{\sigma,l}\}
 \lesssim \lambda^{2/3}2^{j/3}\delta_{j,l}\lesssim 2^{j-l}.
\end{equation}

Since the angular degrees in $\mathcal J(r)$ are distinct, we have the orthogonality
\begin{align*}
	\Big\|\sum_{\mathcal J(r)}\beta_{n,k}(r)A_{n,k}\Big\|_{L^2(\mathbb S^{d-1})}^2
	=\sum_{\mathcal J(r)} |\beta_{n,k}(r)|^2\|A_{n,k}\|_{L^2(\mathbb S^{d-1})}^2.
\end{align*}

Utilizing \eqref{eq:sogge}, 
we arrive at
\begin{align*}
	\Big\|\sum_{\mathcal J(r)}\beta_{n,k}(r)A_{n,k}\Big\|_{L^{\frac{2d}{d-2}}(\mathbb S^{d-1})}
	&\lesssim B\bigl(\tfrac{\lambda}{2^j}\bigr)^{1/6}\delta_{j,l}^{-1/4}
	\lambda^{\frac{d-2}{2d}}(\#\mathcal J(r))^{1/2}
	\Big(\sum_{\mathcal J(r)}\|A_{n,k}\|_{L^2(\mathbb S^{d-1})}^2\Big)^{1/2}\\
	&\lesssim B\lambda^{\frac{d-1}{d}}\delta_{j,l}^{1/4}
	\Big(\sum_{\mathcal J(r)}\|A_{n,k}\|_{L^2(\mathbb S^{d-1})}^2\Big)^{1/2},
\end{align*}
where in the last inequality we used \eqref{eq:strip-count}.
By interpolation, we obtain
\begin{equation}\label{eq:angular-Lp-S2}
\begin{aligned}
 \Big\|\sum_{\mathcal J(r)}\beta_{n,k}(r)A_{n,k}\Big\|_{L^{q_d}(\mathbb S^{d-1})}
	&\lesssim B\lambda^{\frac{9d-8}{3(3d+2)}}2^{-\frac{j}{3(3d+2)}}\delta_{j,l}^{\frac{3d-2}{4(3d+2)}}
	\Big(\sum_{\mathcal J(r)}\|A_{n,k}\|_{L^2(\mathbb S^{d-1})}^2\Big)^{1/2}.
\end{aligned}
\end{equation}

\textbf{An envelope estimate.}
Let $\beta_{n,k}(r)$ satisfy the strip hypotheses of \eqref{eq:angular-Lp-S2}, we have
\begin{align*}
 \Big\|\sum_{(n,k)\in\mathcal I_{j,\lambda}}
 \beta_{n,k}(r)A_{n,k}\Big\|_{L^{q_d}(\Omega)}^{q_d}
 \lesssim
 \left(B\lambda^{\frac{9d-8}{3(3d+2)}}2^{-\frac{j}{3(3d+2)}}\delta_{j,l}^{\frac{3d-2}{4(3d+2)}}\right)^{q_d}
 \int_{1/2}^1 S(r)^{q_d/2}r^{d-1}\,dr,
\end{align*}
where $S(r)=\sum_{(n,k)\in\mathcal J(r)}\|A_{n,k}\|_{L^2(\mathbb S^{d-1})}^2$. Since
$|\operatorname{supp}\beta_{n,k}|\leq2C\delta_{j,l}$ and $r\sim1$,
\begin{align*}
 \int_{1/2}^1 S(r)^{q_d/2}r^{d-1}\,dr
 &\leq \|f_j\|_{L^2(\Omega)}^{q_d-2}
 \sum_{(n,k)\in\mathcal I_{j,\lambda}}
 \|A_{n,k}\|_{L^2(\mathbb S^{d-1})}^2
 \int_{1/2}^1\mathbf{1}_{\{\beta_{n,k}(r)\neq0\}}\,dr\\
 &\lesssim\delta_{j,l}\|f_j\|_{L^2(\Omega)}^{q_d} .
\end{align*}
We then obtain the envelope estimate
\begin{equation}\label{eq:envelope}
 \Big\|\sum_{\mathcal I_{j,\lambda}}\beta_{n,k}(r)A_{n,k}\Big\|_{L^{q_d}(\Omega)}
 \lesssim B\lambda^{\mu(d,q_d)}2^{-\frac{j}{3(3d+2)}}
          (\lambda^{2/3}\delta_{j,l})^{\frac{9d-10}{4(3d+2)}}\|f_j\|_{L^2(\Omega)}.
\end{equation}

\smallskip
\textbf{Turning terms.}
On the support of $b^{T}_{n,k}$, we have
$|\rho|\leq2L_0\lambda^{-2/3}\leq4L_0\lambda_{n,k}^{-2/3}$.
Taking $C=4L_0$ in Proposition~\ref{sp:prop:radial-pointwise}, we obtain
\begin{align*}
 |b^{T}_{n,k}(r)|\lesssim_{L_0}\lambda_{n,k}^{1/3}k^{-1/6}
 \lesssim\Bigl(\frac{\lambda}{2^j}\Bigr)^{1/6}(\lambda^{-2/3})^{-1/4}.
\end{align*}
Applying \eqref{eq:envelope} at scale $\lambda^{-2/3}$ gives
\begin{align*}
 \Big\|\sum_{\mathcal I_{j,\lambda}}b^{ T}_{n,k}A_{n,k}
 \Big\|_{L^{q_d}(\Omega_{\mathrm{out}})}
 \lesssim_{L_0}\lambda^{\mu(d,q_d)}2^{-\frac{j}{3(3d+2)}}\|f_j\|_{L^2(\Omega)}.
\end{align*}

\smallskip
\textbf{Allowed shells.}
Fix $0\leq l\leq l_*(j)$.
On the support of $b^{A}_{n,k,l}$, we have
$\tfrac12 L_0\lambda_{n,k}^{-2/3}\leq\delta_{j,l}/2\leq\rho\leq2\delta_{j,l}\leq1/4$.
Hence Proposition~\ref{sp:prop:radial-factor} gives
\begin{align*}
|b^{A}_{n,k,l}| \lesssim B\bigl(\tfrac{\lambda}{2^j}\bigr)^{1/6}\delta_{j,l}^{-1/4},
\end{align*}
with $B\lesssim(\lambda^{2/3}\delta_{j,l})^{-3/2}$.
Hence, \eqref{eq:envelope} yields
\begin{align*}
 \Big\|\sum_{\mathcal I_{j,\lambda}}b^{ A}_{n,k,l}A_{n,k}
 \Big\|_{L^{q_d}(\Omega_{\mathrm{out}})}
 \lesssim \lambda^{\mu(d,q_d)}2^{-\frac{j}{3(3d+2)}}
 (\lambda^{2/3}\delta_{j,l})^{-\frac{9d+22}{4(3d+2)}}\|f_j\|_{L^2(\Omega)}.
\end{align*}
Since
\begin{align*}
\delta_{j,l} = 2^{l_*(j)-l}\delta_{j,l_*(j)} \ge \lambda^{-\frac23}L_02^{l_*(j)-l},
\end{align*}
Then, we get
\begin{align*}
 \sum_{l=0}^{l_*(j)}\Big\|\sum_{\mathcal I_{j,\lambda}}
 b^{A}_{n,k,l}A_{n,k}\Big\|_{L^{q_d}(\Omega_{\mathrm{out}})}
 \lesssim \lambda^{\mu(d,q_d)}2^{-\frac{j}{3(3d+2)}}\|f_j\|_{L^2(\Omega)}.
\end{align*}

\smallskip
\textbf{Forbidden shells.}
Fix $h\geq0$. On the support of $b^{F}_{n,k,h}$, we have
$2^{h-1}\lambda^{-2/3}\leq-\rho\leq2^{h+1}\lambda^{-2/3}$.
Proposition~\ref{sp:prop:radial-pointwise} gives
\begin{align*}
 |b^{F}_{n,k,h}(r)|
 \lesssim\bigl(\tfrac{\lambda}{2^j}\bigr)^{1/6}
 (2^h\lambda^{-2/3})^{-1/4}2^{h/4}e^{-c2^{3h/2}}.
\end{align*}
Applying \eqref{eq:envelope} at scale $2^h\lambda^{-2/3}$, we obtain
\begin{align*}
 \Big\|\sum_{\mathcal I_{j,\lambda}}b^{F}_{n,k,h}A_{n,k}
 \Big\|_{L^{q_d}(\Omega_{\mathrm{out}})}
 \lesssim \lambda^{\mu(d,q_d)}2^{-\frac{j}{3(3d+2)}}
 2^{\frac{(3d-2)h}{3d+2}}e^{-c2^{3h/2}}\|f_j\|_{L^2(\Omega)}.
\end{align*}
Taking the summation over $h$, we have
\begin{align*}
 \sum_{h\geq0}\Big\|\sum_{\mathcal I_{j,\lambda}}
 b^{F}_{n,k,h}A_{n,k}\Big\|_{L^{q_d}(\Omega_{\mathrm{out}})}
 \lesssim \lambda^{\mu(d,q_d)}2^{-\frac{j}{3(3d+2)}}\|f_j\|_{L^2(\Omega)}.
\end{align*}

Consequently, the $L^{q_d}$ contribution for the remainder on region $\Omega_{\mathrm{out}}$
reads as
\begin{align}\label{eq:out-estimate}
\Big\|f_j-\sum_{l=0}^{l_*(j)}\sum_{\sigma=\pm1}f_{j,l}^{\sigma}
\Big\|_{L^{q_d}(\Omega_{\mathrm{out}})}
\lesssim \lambda^{\mu(d,q_d)}2^{-\frac{j}{3(3d+2)}}\|f_j\|_{L^2(\Omega)}.
\end{align}

On the region $\Omega\setminus\Omega_{\mathrm{out}}$, all the amplitudes
$b_{n,k}^{\sigma,l}(r)$ vanish since $r_{n,k}\geq\frac78$. Hence, the oscillatory
terms vanish and the remainder equals $f_j$. In the following, we claim that 
\begin{equation}\label{eq-01-fM}
 \|f_j\|_{L^{q_d}(\Omega\backslash\Omega_{\operatorname{out}})}
 \lesssim\lambda^{\mu(d,q_d)}2^{-\frac{j}{3(3d+2)}}\|f_j\|_{L^2(\Omega)} .
\end{equation}
Proposition~\ref{sp:prop:radial-pointwise} gives
$|R_{n,k}(r)|\lesssim e^{-c\lambda}$. By the additional formula \eqref{eq:addition},
\begin{align*}
 |A_{n,k}(\omega)|
 &\leq\left(\sum_{m=n+1-N_n}^{n}|Y_{n,m}(\omega)|^2\right)^{\frac12}
       \|A_{n,k}\|_{L^2(\mathbb S^{d-1})}\\
 &=\left(\frac{N_n}{|\mathbb S^{d-1}|}\right)^{\frac12}
 \|A_{n,k}\|_{L^2(\mathbb S^{d-1})}
 \lesssim\lambda^{\frac{d-2}{2}}\|A_{n,k}\|_{L^2(\mathbb S^{d-1})}.
\end{align*}
Since $n\sim\lambda$ and each degree occurs at most once in
$\mathcal I_{j,\lambda}$, Cauchy--Schwarz  gives
\begin{align}
 \sup_{\substack{0<r\leq\frac12\\\omega\in\mathbb S^{d-1}}}|f_j(r\omega)|
 &\lesssim\lambda^{\frac{d-2}{2}}e^{-c\lambda}
 (\#\mathcal I_{j,\lambda})^{\frac12}\|f_j\|_{L^2(\Omega)}\notag\\
 &\lesssim\lambda^{\frac{d-1}{2}}e^{-c\lambda}\|f_j\|_{L^2(\Omega)}
 \lesssim e^{-c'\lambda}\|f_j\|_{L^2(\Omega)}.\label{eq:origin-sum}
\end{align}
Since $2^j\lesssim\lambda$, we have
\[
 e^{-c'\lambda}\lesssim\lambda^{\frac{9d-8}{6(3d+2)}}
 \lesssim\lambda^{\mu(d,q_d)}2^{-\frac{j}{3(3d+2)}}
\]
uniformly in $j$. This proves \eqref{eq-01-fM}.
This together with \eqref{eq:out-estimate} proves
\eqref{eq-interior-bound}.

It remains to prove \eqref{eq:radial-global}. Fix
$r\in[\frac12,1]$. Recall that by \eqref{eq:strip-count},
for any $\varepsilon\geq\lambda^{-\frac23}$, we have
\[
 \#\big\{(n,k)\in\mathcal I_{j,\lambda}:
 |r-r_{n,k}|\leq C\varepsilon\big\}
 \lesssim_C\lambda^{\frac23}2^{\frac j3}\varepsilon.
\]
For $|r-r_{n,k}|\leq 2L_0\lambda^{-\frac23}$, it follows
from Proposition~\ref{sp:prop:radial-pointwise} that
\begin{align*}
 &\sum_{\substack{(n,k)\in\mathcal I_{j,\lambda}\\
 |r-r_{n,k}|\leq 2L_0\lambda^{-\frac23}}}
 |R_{n,k}(r)|^2\lesssim\lambda^{\frac23}2^{-\frac j3}
 \lambda^{\frac23}2^{\frac j3}\lambda^{-\frac23}
 =\lambda^{\frac23}.
\end{align*}

For $r_{n,k}-r\sim 2^h\lambda^{-\frac23}$, $h\geq0$,
using Proposition~\ref{sp:prop:radial-pointwise} again, we have
\[
 |R_{n,k}(r)|
 \lesssim\lambda^{\frac13}2^{-\frac j6}
 e^{-c\lambda(r_{n,k}-r)^{\frac32}}
 \lesssim\lambda^{\frac13}2^{-\frac j6}e^{-c2^{\frac{3h}{2}}}.
\]
Hence, by \eqref{eq:strip-count}, we obtain
\begin{align*}
 &\sum_{\substack{(n,k)\in\mathcal I_{j,\lambda}\\
 r_{n,k}-r>2L_0\lambda^{-\frac23}}}|R_{n,k}(r)|^2\lesssim\lambda^{\frac23}\sum_{h\geq0}
 2^he^{-c2^{\frac{3h}{2}}}
 \lesssim\lambda^{\frac23}.
\end{align*}

We next consider the case $r-r_{n,k}>2L_0\lambda^{-\frac23}$.
For $r\in\mathcal S_{n,k}^{j,l}$, we have
$r-r_{n,k}\sim\delta_{j,l}$. Since
$\lambda\delta_{j,l}^{\frac32}\geq1$, it follows from
Proposition~\ref{sp:prop:radial-factor} that
\begin{align*}
 |R_{n,k}(r)|
 \lesssim k^{-\frac16}\lambda^{\frac16}\delta_{j,l}^{-\frac14}
 +k^{-\frac16}\lambda^{-\frac56}\delta_{j,l}^{-\frac74}\lesssim\Big(\frac{\lambda}{2^j}\Big)^{\frac16}
 \delta_{j,l}^{-\frac14}.
\end{align*}
This together with \eqref{eq:strip-count} gives
\begin{align}\label{eq:intermediate}
 \sum_{\substack{(n,k)\in\mathcal I_{j,\lambda}}}|R_{n,k}(r)|^2
 \lesssim\lambda^{\frac23}2^{\frac j3},
\end{align}
where in the last inequality we used \eqref{eq:delta}.

Finally, for $0<r\leq\frac12$, by
Proposition~\ref{sp:prop:radial-pointwise} and
$\#\mathcal I_{j,\lambda}\lesssim\lambda$, we have
\[
 \sum_{(n,k)\in\mathcal I_{j,\lambda}}|R_{n,k}(r)|^2
 \lesssim e^{-2c\lambda}\#\mathcal I_{j,\lambda}
 \lesssim\lambda e^{-2c\lambda}.
\]
Combining it with \eqref{eq:intermediate} gives \eqref{eq:radial-global}.
\end{proof}

\section{Proof of Proposition \ref{sp:prop:shell}}\label{sec:shell}
In this section, we aim to prove Proposition \ref{sp:prop:shell}. For the radial part, we use the C\'ordoba $L^4$ orthogonality argument \cite{Cordoba}, see Proposition \ref{prop:moment}. For the angular part, by adapting the strategy of \cite{BGT}, we reduce the estimate to  the bilinear oscillatory integral estimate on $\mathbb S^{d-1}$.

\subsection{The angular Whitney decomposition}
\label{sec:angular-decomposition}

The key observation is that we can represent a spherical harmonic by an oscillatory integral, which is inspired by Kwon-Lee \cite{KL}.

\begin{lemma}\label{zonal}
	Let $\chi\in C_c^\infty((-1,1))$ be nonnegative and nonzero, with
	support in a sufficiently small neighborhood of $0$. For all sufficiently
	large $n$, there is a constant $\kappa_n\in\mathbb C$ with
	$|\kappa_n|\sim1$ such that for every $A\in E_n$ we have
	\begin{equation}\label{local-sphere}
		\kappa_n A(\omega)=\nu^{\frac{d-2}{2}}\int_{\mathbb S^{d-1}}
		e^{i\nu\arcsin(\omega\cdot w)}\chi(\omega\cdot w)A(w)\,dw,
		\qquad \nu=n+\tfrac{d-2}{2}.
	\end{equation}
\end{lemma}

\begin{proof}
Let $P_n$ denote the Gegenbauer polynomial normalized by
$P_n(1)=1$ as in \eqref{eq:addition-formula}.
For $K\in C([-1,1])$ and $A\in E_n$, the Funk--Hecke formula gives
\begin{equation}\label{eq:funk-hecke}
 \int_{\mathbb S^{d-1}} K(\omega\cdot w)A(w)\,dw
 =|\mathbb S^{d-2}|A(\omega)\int_{-1}^{1} K(u)P_n(u)(1-u^2)^{\frac{d-3}{2}}\,du.
\end{equation}
Taking $K(u)=e^{i\nu\arcsin u}\chi(u)$ in this identity,
we obtain \eqref{local-sphere} with
\begin{align}\label{eq:kappa-n}
 \kappa_n=|\mathbb S^{d-2}|\nu^{\frac{d-2}{2}}\int_{-1}^1
 e^{i\nu\arcsin u}\chi(u)P_n(u)(1-u^2)^{\frac{d-3}{2}}\,du.
\end{align}
For the Jacobi polynomials with $\alpha=\beta=\frac{d-3}{2}$, we have
\[
 P_n(u)=\frac{P_n^{(\alpha,\beta)}(u)}{P_n^{(\alpha,\beta)}(1)},
 \mbox{ and }
 P_n^{(\alpha,\beta)}(1)
 =\frac{\Gamma(n+\alpha+1)}{\Gamma(\alpha+1)\Gamma(n+1)}
 =\frac{\nu^\alpha}{\Gamma(\alpha+1)}\big(1+O(\nu^{-1})\big).
\]
Darboux's formula~\cite{DLMF}
gives, uniformly for $u\in\operatorname{supp}\chi$,
\[
 P_n(u)=\frac{2(2\pi)^{\frac{d-2}{2}}}{|\mathbb S^{d-2}|\nu^{\frac{d-2}{2}}}
 (1-u^2)^{-\frac{d-2}{4}}
 \cos\Big(\nu\arcsin u-\frac{n\pi}{2}\Big)+O(\nu^{-\frac d2}).
\]
	Note that 
\begin{align*}
 e^{i\nu\arcsin u}
 \cos\Big(\nu\arcsin u-\frac{n\pi}{2}\Big)
 &=\frac12 e^{i\nu\arcsin u}
 \Big(e^{i\nu\arcsin u-i\frac{n\pi}{2}}
 +e^{-i\nu\arcsin u+i\frac{n\pi}{2}}\Big)\\
 &=\frac12\Big((-i)^ne^{2i\nu\arcsin u}+i^n\Big),
\end{align*}
and substituting this into \eqref{eq:kappa-n}, we obtain
\begin{align*}
 \kappa_n
 &=(2\pi)^{\frac{d-2}{2}}\,i^n\int_{-1}^1
 \chi(u)(1-u^2)^{\frac{d-4}{4}}\,du\\
 &\quad+(2\pi)^{\frac{d-2}{2}}\,(-i)^n\int_{-1}^1
 e^{2i\nu\arcsin u}\chi(u)(1-u^2)^{\frac{d-4}{4}}\,du
 +O(\nu^{-1}).
\end{align*}
	For the second term, integration by parts yields
\begin{align*}
 &\int_{-1}^1 e^{2i\nu\arcsin u}
 \chi(u)(1-u^2)^{\frac{d-4}{4}}\,du\\
 &\quad=-\frac{1}{2i\nu}\int_{-1}^1
 e^{2i\nu\arcsin u}
 \Big(\chi'(u)(1-u^2)^{\frac{d-2}{4}}
 -\frac{d-2}{2}u\chi(u)(1-u^2)^{\frac{d-6}{4}}\Big)\,du=O(\nu^{-1}),
\end{align*}
which gives
	\[
	\kappa_n=(2\pi)^{\frac{d-2}{2}}\,i^n\int_{-1}^1
	\chi(u)(1-u^2)^{\frac{d-4}{4}}\,du+O(\nu^{-1}).
	\]
	The integral is strictly positive, which proves $|\kappa_n|\sim1$.
\end{proof}
Now, we turn to the Whitney decomposition in the angular variable.
Fix a block $\mathcal{I}_{j,\lambda}$, $0\leq l\leq l_*(j)$ and
$\sigma=\pm1$.
Since $\nu\sim\lambda$ on this block, for sufficiently large $\lambda$ we may
apply Lemma~\ref{zonal} to each $A_{n,k}$ in \eqref{eq:fMl}.
 Fix a sufficiently small $\varepsilon>0$ such that
$\operatorname{supp}\chi\subset[-\varepsilon,\varepsilon]$. Let
$\{U_a\}_{a=1}^M$ be a finite covering of $\mathbb S^{d-1}$ by spherical
caps of radius $\varepsilon$ and let $\{\rho_a\}_{a=1}^M$ be a smooth
partition of unity subordinate to this covering, i.e.,
$ \rho_a\in C_c^\infty(U_a)$ with 
$ 0\leq\rho_a\leq1$ and $
 \sum_{a=1}^M\rho_a(\omega)=1$.
Then for every $(\omega,w)\in\mathbb S^{d-1}\times\mathbb S^{d-1}$, we have
\[
 \sum_{a,b=1}^M\rho_a(\omega)\rho_b(w)=1.
\]
Since $\chi(\omega\cdot w)$ is supported in
\[
 \mathcal U=\{(\omega,w)\in\mathbb S^{d-1}\times\mathbb S^{d-1}:
 |\omega\cdot w|\leq\varepsilon\},
\]
we only need to consider those pairs $(a,b)$ satisfying
$(U_a\times U_b)\cap\mathcal U\neq\emptyset$.
We denote these pairs by $\gamma=(a,b)$, $1\leq\gamma\leq N$,
and set
\[
 \eta_\gamma^{\mathrm{out}}(\omega):=\rho_a(\omega),\qquad
 \eta_\gamma^{\mathrm{in}}(w):=\rho_b(w),\qquad
 \eta_\gamma(\omega,w):=
 \eta_\gamma^{\mathrm{out}}(\omega)\eta_\gamma^{\mathrm{in}}(w).
\]
It follows that
\[
 \sum_{\gamma=1}^N\eta_\gamma(\omega,w)=1,
 \qquad (\omega,w)\in\mathcal U.
\]
Thus, by \eqref{local-sphere}, we obtain
\begin{align*}
 A_{n,k}(\omega)
 &=\kappa_n^{-1}\nu^{\frac{d-2}{2}}\sum_{\gamma=1}^N
 \eta_\gamma^{\mathrm{out}}(\omega)
 \int_{\mathbb S^{d-1}}e^{i\nu\arcsin(\omega\cdot w)}
 \chi(\omega\cdot w)
 \eta_\gamma^{\mathrm{in}}(w)A_{n,k}(w)\,dw.
\end{align*}
For each $1\leq\gamma\leq N$, define
\begin{align*}
 f_{j,l}^{\sigma,\gamma}(r\omega)
 &:=\eta_\gamma^{\mathrm{out}}(\omega)
 \sum_{(n,k)\in\mathcal I_{j,\lambda}}
 \kappa_n^{-1}\nu^{\frac{d-2}{2}}b_{n,k}^{\sigma,l}(r)
 e^{i\sigma\Theta_{n,k}(r)}\\
 &\qquad\times\int_{\mathbb S^{d-1}}
 e^{i\nu\arcsin(\omega\cdot w)}\chi(\omega\cdot w)
 \eta_\gamma^{\mathrm{in}}(w)A_{n,k}(w)\,dw.
\end{align*}
It follows from \eqref{eq:fMl} and \eqref{local-sphere} that
\[
 f_{j,l}^{\sigma}=\sum_{\gamma=1}^N f_{j,l}^{\sigma,\gamma}.
\]
Since $N$ is independent of $\lambda$, $j$ and $l$, by the triangle
inequality we have
\[
 \|f_{j,l}^{\sigma}\|_{L^{q_d}(\Omega)}
 \leq N\max_{1\leq\gamma\leq N}
 \|f_{j,l}^{\sigma,\gamma}\|_{L^{q_d}(\Omega)}.
\]
Thus it suffices to estimate $f_{j,l}^{\sigma,\gamma}$
uniformly in $\gamma$.

 Fix $\gamma$. Since $(U_a\times U_b)\cap\mathcal U\ne\varnothing$,
 after a rotation we may assume that $\omega$ and $w$
lie near $(1,0,0)$ and $(0,1,0)$ respectively, with the last coordinate in $\R^{d-2}$. Write
\[
 w=w(t,\xi)=\big(\sin t\sqrt{1-|\xi|^2},\cos t\sqrt{1-|\xi|^2},\xi\big),
 \qquad dw=dt\,d\xi.
\]
Let $R_t$ be the rotation in the first two coordinates that sends
$w(t,\xi)$ to $w(0,\xi)$. Rotating $\omega$ by $R_t$ as well, we obtain
\begin{equation}\label{ang-sum}
 \begin{aligned}
 f_{j,l}^{\sigma,\gamma}(r\omega)
 &=\int F(r,R_t\omega;t)\,dt,\\
 F(r,\omega;t)
 &=\sum_{n,k}b_{n,k}^{\sigma,l}(r)e^{i\sigma\Theta_{n,k}(r)}
 T_n^{\lambda,t}\bigl(g_{n,k}(t,\cdot)\bigr)(\omega).
 \end{aligned}
\end{equation}
Here the sum is taken over $(n,k)\in\mathcal I_{j,\lambda}$,
$$g_{n,k}(t,\xi):=
 \kappa_n^{-1}\Big(\frac{\nu}{\lambda}\Big)^{\frac{d-2}{2}}
 \eta_\gamma^{\mathrm{in}}(w(t,\xi))
 A_{n,k}(w(t,\xi))$$
 and the operator $T_n^{\lambda,t}$ has the form
\begin{equation}\label{Tn}
 \begin{aligned}
 T_n^{\lambda,t} g(\omega)
 &=\lambda^{\frac{d-2}{2}}\int_{\R^{d-2}}e^{i\nu\varphi(\omega,\xi)}
 a_n(\omega,t,\xi)g(\xi)\,d\xi,\,\,
 \varphi(\omega,\xi)=\arcsin\big(\omega\cdot w(0,\xi)\big),
 \end{aligned}
\end{equation}
and
\begin{align*}
a_n(\omega,t,\xi)&:=
 \eta_\gamma^{\mathrm{out}}(R_t^{-1}\omega)
 \chi(\omega\cdot w(0,\xi)).
\end{align*}
By Minkowski's inequality and rotation invariance,
\[
 \|f_{j,l}^{\sigma,\gamma}\|_{L^{q_d}(\Omega)}
 \leq \int\|F(r,\omega;t)\|_{L^{q_d}(\Omega)}\,dt.
\]
Then it suffices to give a uniform estimate of $\|F(r,\omega;t)\|_{L^{q_d}(\Omega)}$, which will follow the bilinear argument as in \cite{TVV}.

Fix $t$. Following \cite[Section~2]{TVV}, we decompose
$F(r,\omega;t)^2$ according to the separation of the two frequencies.
By \eqref{ang-sum} and \eqref{Tn},
\begin{align*}
 F(r,\omega;t)^2
 &=\lambda^{d-2}
 \sum_{\substack{(n,k),(m,k')\in\mathcal I_{j,\lambda}}}
 b_{n,k}^{\sigma,l}(r)b_{m,k'}^{\sigma,l}(r)
 e^{i\sigma(\Theta_{n,k}(r)+\Theta_{m,k'}(r))}\\
 &\quad\times\int_{\mathbb R^{d-2}}\int_{\mathbb R^{d-2}}
 e^{i\nu\varphi(\omega,\xi)+i\mu\varphi(\omega,\eta)}
 a_n(\omega,t,\xi)a_m(\omega,t,\eta)
 g_{n,k}(t,\xi)g_{m,k'}(t,\eta)\,d\xi\,d\eta,
\end{align*}
where $\nu=n+\frac{d-2}{2}$ and $\mu=m+\frac{d-2}{2}$.
In the coordinates
$\omega=\big(\cos s\sqrt{1-|x|^2},\sin s,\cos s\,x\big)$,
$x\in\R^{d-2}$, we have
$d\omega=\frac{(\cos s)^{d-2}}{\sqrt{1-|x|^2}}\,dx\,ds\sim dx\,ds$.
By \eqref{Tn} and Taylor's formula,
\begin{equation}\label{sphere-phase}
 \begin{aligned}
 \varphi(x,s,\xi)
 &=\arcsin\big(\sin s\sqrt{1-|\xi|^2}+\cos s\,x\cdot\xi\big)\\
 &=s+x\cdot\xi-\frac{\tan s}{2}\big(|\xi|^2-(x\cdot\xi)^2\big)+O(|\xi|^3).
 \end{aligned}
\end{equation}
In particular, Taylor's formula for $D_\xi^2\partial_s\varphi$ at
$\xi=0$ gives
\[
 -D_\xi^2\partial_s\varphi(x,s,\xi)
 =\sec^2s\,(I-xx^{\mathsf T})+O(|\xi|).
\]
Hence, on a sufficiently small coordinate patch,
\[
 \frac12|v|^2
 \leq -D_\xi^2\partial_s\varphi(x,s,\xi)[v,v]
 \leq 2|v|^2,\qquad v\in\R^{d-2}.
\]
Set
\[
 \Phi(x,s,\xi,\eta)=\nu\varphi(x,s,\xi)+\mu\varphi(x,s,\eta),
 \qquad \zeta=\frac{\nu\xi+\mu\eta}{\nu+\mu}.
\]
For $\theta\in\{\xi,\eta\}$, Taylor's formula at $\zeta$ yields
\[
 \partial_s\varphi(x,s,\zeta)
 +\nabla_\xi\partial_s\varphi(x,s,\zeta)\cdot(\theta-\zeta)
 -\partial_s\varphi(x,s,\theta)
 \sim|\theta-\zeta|^2.
\]
Since $\nu(\xi-\zeta)+\mu(\eta-\zeta)=0$ and
$\nu\sim\mu\sim\lambda$, we obtain
\begin{align*}
 &-\partial_s\Big(\Phi(x,s,\xi,\eta)-(\nu+\mu)\varphi(x,s,\zeta)\Big)\\
 &\qquad\sim\nu|\xi-\zeta|^2+\mu|\eta-\zeta|^2
 =\frac{\nu\mu}{\nu+\mu}|\xi-\eta|^2
 \sim\lambda|\xi-\eta|^2.
\end{align*}
Thus, for $|\xi-\eta|\lesssim\lambda^{-1/2}$, the variation of
$\Phi-(\nu+\mu)\varphi(x,s,\zeta)$ in $s$ is $O(1)$.
This leads us to decompose the input dyadically according to
$|\xi-\eta|$ down to the scale $\lambda^{-1/2}$.

\begin{figure}[h]
  \centering
  \begin{tikzpicture}[x=9.8cm,y=9.8cm,draw=black,text=black,
    line cap=butt,line join=miter,font=\normalsize]
  \def\WhitneyA{2}
  \def\WhitneyJ{5}
  \pgfmathtruncatemacro{\lastsplit}{\WhitneyJ-1}
  \pgfmathtruncatemacro{\N}{2^\WhitneyJ}
  \foreach \k in {0,...,\lastsplit}{
    \pgfmathtruncatemacro{\n}{2^\k}
    \pgfmathtruncatemacro{\imax}{\n-1}
    \pgfmathsetmacro{\widthline}{.55-.28*\k/max(1,\lastsplit)}
    \foreach \i in {0,...,\imax}{
      \pgfmathtruncatemacro{\jmin}{max(0,\i-\WhitneyA)}
      \pgfmathtruncatemacro{\jmax}{min(\imax,\i+\WhitneyA)}
      \foreach \j in {\jmin,...,\jmax}{
        \draw[line width=\widthline pt]
          ({(\i+.5)/\n},{\j/\n}) -- ({(\i+.5)/\n},{(\j+1)/\n})
          ({\i/\n},{(\j+.5)/\n}) -- ({(\i+1)/\n},{(\j+.5)/\n});
      }
    }
  }
  \draw[line width=.68pt] (0,1) -- (1,1) -- (1,0);
  \pgfmathtruncatemacro{\M}{\N-1}
  \foreach \i in {0,...,\M}{
    \draw[line width=.68pt]
      ({(\i+.18)/\N},{(\i+.18)/\N}) -- ({(\i+.82)/\N},{(\i+.82)/\N});
  }
  \draw[dash pattern=on 3pt off 2pt,line width=.62pt]
    (1,1) -- (1.05,1.05) node[above,inner sep=2pt] {$\xi=\eta$};
  \draw[->,line width=.68pt] (0,0) -- (1.072,0) node[right] {$\xi$};
  \draw[->,line width=.68pt] (0,0) -- (0,1.072) node[above] {$\eta$};
  \node[below left,inner sep=2pt] at (0,0) {$0$};
  \foreach \x/\lab in {.5/{\frac{1}{2}},1/{1}}{
    \draw[line width=.52pt] (\x,0) -- ++(0,-.011) node[below,inner sep=2.5pt] {$\lab$};
    \draw[line width=.52pt] (0,\x) -- ++(-.011,0) node[left,inner sep=2.5pt] {$\lab$};
  }
  \pgfmathsetmacro{\a}{1-min(\N,2*\WhitneyA+1)/\N}
  \pgfmathsetmacro{\b}{\a+1/\N}
  \draw[line width=.46pt] (\a,1.009) -- (\a,1.039)
    (\b,1.009) -- (\b,1.039)
    (\a,1.027) -- (\b,1.027) node[midway,above=2pt] {$h=\lambda^{-\frac12}$};
\end{tikzpicture}
              \caption{Whitney decomposition}\label{Fig:Whitney}
\end{figure}
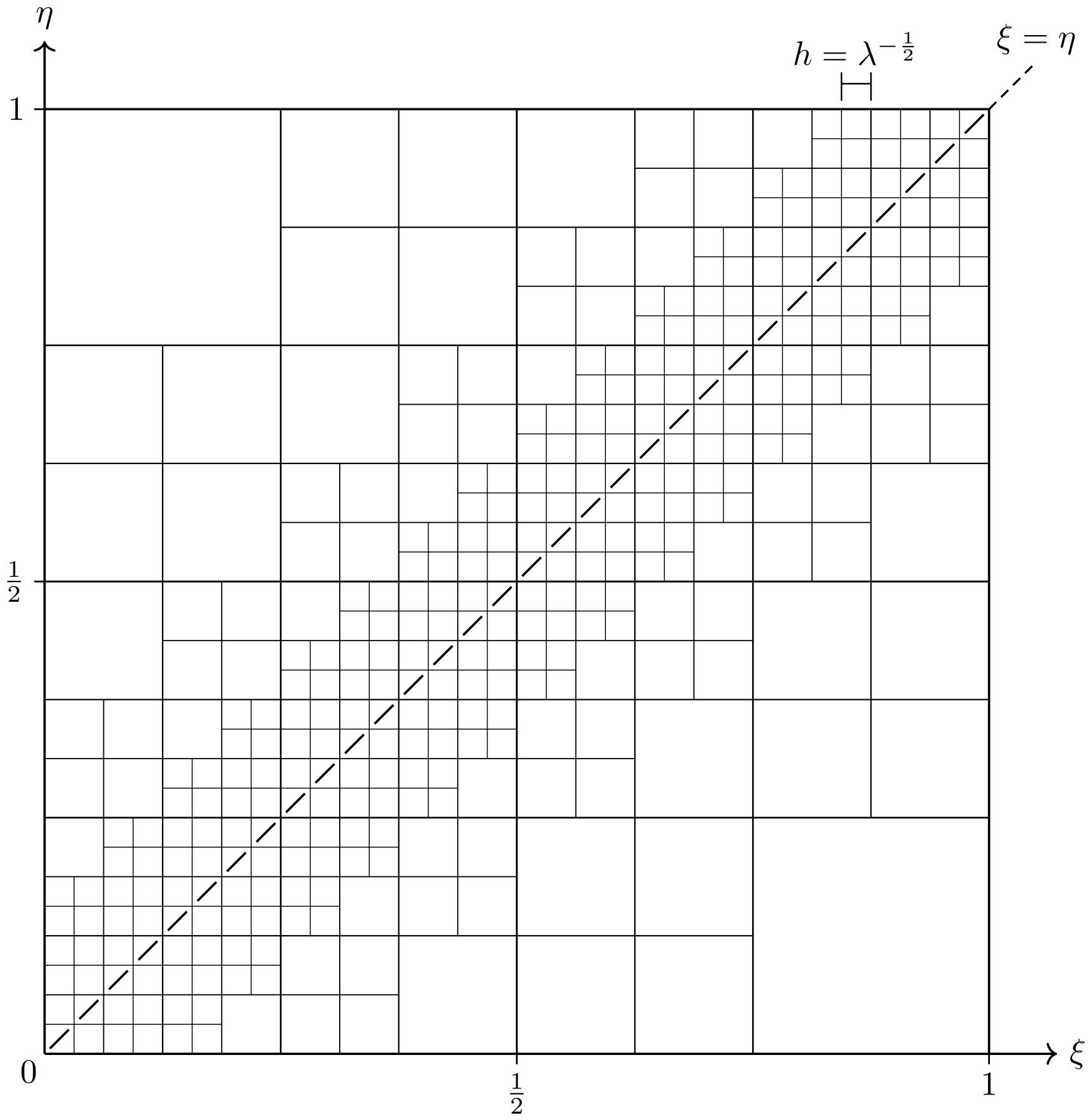
Let $Q_0=[0,1]^{d-2}$ and we decompose $Q_0$ via the dyadic Whitney decomposition stopped at the scale $\lambda^{-\frac12}$, see Figure \ref{Fig:Whitney} for example. Suppose that  $Q_1,Q_2$ are two dyadic subcubes of $Q_0$ of the same
generation and write $h=\ell(Q_1)=\ell(Q_2)$ for their common
side length. We say that $Q_1$ and $Q_2$ are adjacent if
$|c_{Q_1}-c_{Q_2}|\leq Ah$, where $c_{Q_i}$ denotes the center
of $Q_i$ and $A$ is a large constant to be fixed in
Section~\ref{sec:angular}.
Write $Q_1\sim Q_2$ if the cubes are nonadjacent and their parents
are adjacent.
Each point of
$Q_0\times Q_0$ belongs, up to boundaries, to exactly one such dyadic cube
$Q_1\times Q_2$.  Indeed, we take the first generation at which the
cubes cease to be adjacent, or the last generation if they remain
adjacent. 
That is, \[
Q_0\times Q_0
=\bigsqcup_{Q_1\sim Q_2}Q_1\times Q_2.
\]
Thus
\begin{equation}\label{Whitney-square}
 \begin{aligned}
 F(r,\omega;t)^2
 &=\sum_{Q_1\sim Q_2}F_{Q_1}(r,x,s;t)F_{Q_2}(r,x,s;t),\\
 F_Q(r,x,s;t)
 &=\sum_{n,k}b_{n,k}^{\sigma,l}(r)e^{i\sigma\Theta_{n,k}(r)}
 T_n^{\lambda,t}(\mathbf1_Q g_{n,k}(t,\cdot))(x,s).
 \end{aligned}
\end{equation}

For each $Q_1\sim Q_2$ we define the angular separation scale by
\[
 \varrho(Q_1,Q_2)=
 \begin{cases}
 \sqrt{1-\big(w(0,c_{Q_1})\cdot w(0,c_{Q_2})\big)^2},
 &\text{if $Q_1,Q_2$ are nonadjacent},\\[3pt]
 \lambda^{-1/2},
 &\text{if $Q_1,Q_2$ are adjacent at the last generation}.
 \end{cases}
\]
In the first case, note that  the parent cubes are adjacent,
\[
 Ah<|c_{Q_1}-c_{Q_2}|\leq(2A+\sqrt{d-2})h.
\]
Hence, 
\[
 \varrho(Q_1,Q_2)\sim |c_{Q_1}-c_{Q_2}|
 \sim\operatorname{dist}(Q_1,Q_2)\sim Ah.
\]

Fix $Q_1\sim Q_2$. By the invariance of $d\omega$ and the phase in
\eqref{Tn} under simultaneous orthogonal transformations of the last
$d-1$ coordinates of $\omega$ and $w$, we may assume without loss of
generality that
\[
 w(0,c_{Q_1})=(0,1,0).
\]
If $Q_1,Q_2$ are nonadjacent, we may further assume that
\[
 w(0,c_{Q_2})=\Big(0,\sqrt{1-\varrho^2(Q_1,Q_2)},
 \varrho(Q_1,Q_2)e_1\Big),
 \qquad e_1=(1,0,\ldots,0)\in\R^{d-2}.
\]

Since $\operatorname{diam}(Q_i)\leq C_d h$, we may translate and
dilate a fixed smooth cutoff to obtain $\chi_i\in C_c^\infty(\R^{d-2})$
such that
\[
 Q_i\subset B(c_{Q_i},C_dh),\qquad
 \chi_i=1\ \text{on }B(c_{Q_i},C_dh),\qquad
 \operatorname{supp}\chi_i\subset B(c_{Q_i},2C_dh).
\]
Since $\varrho(Q_1,Q_2)\sim Ah$ for nonadjacent pairs and
$\frac12\varrho(Q_1,Q_2)<h\leq\varrho(Q_1,Q_2)$ for adjacent pairs
at the last generation, we have
\[
 \operatorname{supp}\chi_1\cup\operatorname{supp}\chi_2
 \subset B\big(0,C'_d A\varrho(Q_1,Q_2)\big),\qquad
 |\partial_\xi^\beta\chi_i(\xi)|
 \lesssim_{\beta,d} h^{-|\beta|}
 \lesssim_{\beta,d,A}\varrho^{-|\beta|}(Q_1,Q_2).
\]
For $i=1,2$, define
\begin{equation}\label{eq:Ti-n}
 T_{i,n}^{\lambda,t} g(x,s)
 =\lambda^{\frac{d-2}{2}}\int_{\R^{d-2}}
 e^{i\nu\varphi(x,s,\xi)}
 a_{i,n}(x,s,t,\xi)g(\xi)\,d\xi,
\end{equation}
where the amplitude function is given by
$$a_{i,n}(x,s,t,\xi)
 =a_n(x,s,t,\xi)\chi_i(\xi).$$
Thus
\begin{equation}\label{eq:rotated-F}
 F_{Q_i}(r,x,s;t)
 =\sum_{n,k}b_{n,k}^{\sigma,l}(r)e^{i\sigma\Theta_{n,k}(r)}
 T_{i,n}^{\lambda,t}
 \big(\mathbf1_{Q_i}g_{n,k}(t,\cdot)\big)(x,s).
\end{equation}

In order to localize the frequencies of $F_{Q_1}F_{Q_2}$, we introduce an additional phase factor $e^{i\nu\frac{\tau}{L}}$ according to the  size of $\varrho(Q_1,Q_2)$. Specifically, 
we shall first  estimate  the radial factors of the form 
\begin{align}\label{eq:trace}
 u(r,\tau)=\sum_{(n,k)\in\mathcal I_{j,\lambda}}
 c_{n,k}b_{n,k}^{\sigma,l}(r)
 e^{i\sigma\Theta_{n,k}(r)}e^{i\nu\frac{\tau}{L}}
\end{align}
 and then return to $F_{Q_1}F_{Q_2}$ by using the following trace inequality.

\begin{lemma}\label{lem:sogge}
Let $1<p<\infty$ and $\frac1p+\frac1{p'}=1$. For $F\in C^1(\mathbb R)$,
we have
\[
 \sup_{t\in\mathbb R}|F(t)|^p
 \leq |F(0)|^p
 +p\Big(\int_{\mathbb R}|F(t)|^p\,dt\Big)^{\frac1{p'}}
 \Big(\int_{\mathbb R}|F'(t)|^p\,dt\Big)^{\frac1p}.
\]
In particular, for $L>0$, let
$
 X=\partial_\tau-\frac{1}{L}\partial_s.
$
For every smooth $G$ on
$(0,\infty)\times\mathbb R^{d-2}\times\mathbb R\times(-1,1)$
with compact support in $(r,x,s)$, we have
\begin{equation}\label{eq:product-trace}
 \|G(\cdot,0)\|_{L^p(dr\,dx\,ds)}
 \lesssim\|G\|_{L^p(dr\,dx\,ds\,d\tau)}
 +\|XG\|_{L^p(dr\,dx\,ds\,d\tau)}
\end{equation}
uniformly in $L$.
\end{lemma}

\begin{proof}
By the fundamental theorem of calculus and H\"older's inequality,
\begin{align*}
 |F(t)|^p-|F(0)|^p
 &\leq p\int_{\mathbb R}|F(u)|^{p-1}|F'(u)|\,du\\
 &\leq p\Big(\int_{\mathbb R}|F(u)|^p\,du\Big)^{\frac1{p'}}
 \Big(\int_{\mathbb R}|F'(u)|^p\,du\Big)^{\frac1p}.
\end{align*}
Taking the supremum over $t$ proves the first assertion.

To prove \eqref{eq:product-trace}, fix $\chi\in C_c^\infty(-1,1)$
with $\chi(0)=1$. For fixed $(r,x,s)$, set
\[
 h(\tau)=\chi(\tau)G\Big(r,x,s-\frac{\tau}{L},\tau\Big)
\]
and extend $h$ by zero outside $(-1,1)$. Then
\begin{align*}
 h'(\tau)
 &=\chi'(\tau)G\Big(r,x,s-\frac{\tau}{L},\tau\Big)
 +\chi(\tau)(XG)\Big(r,x,s-\frac{\tau}{L},\tau\Big).
\end{align*}
Applying the first assertion to $F(t)=h(t-1)$ and using $h(-1)=0$,
we obtain
\[
 |G(r,x,s,0)|^p=|h(0)|^p
 \leq p\Big(\int_{\mathbb R}|h(\tau)|^p\,d\tau\Big)^{\frac1{p'}}
 \Big(\int_{\mathbb R}|h'(\tau)|^p\,d\tau\Big)^{\frac1p}.
\]
Integrating in $(r,x,s)$ and using H\"older's inequality and translation
invariance in $s$, we obtain
\begin{align*}
 \|G(\cdot,0)\|_{L^p(dr\,dx\,ds)}^p
 &\leq p\|h\|_{L^p(dr\,dx\,ds\,d\tau)}^{p-1}
 \|h'\|_{L^p(dr\,dx\,ds\,d\tau)}\\
 &\lesssim\|G\|_{L^p(dr\,dx\,ds\,d\tau)}^{p-1}
 \Big(\|G\|_{L^p(dr\,dx\,ds\,d\tau)}+\|XG\|_{L^p(dr\,dx\,ds\,d\tau)}\Big),
\end{align*}
which proves \eqref{eq:product-trace}.
\end{proof}

\subsection{The \texorpdfstring{$L^{q_d}$}{endpoint} estimate}\label{sp:sec:endpoint}
To prove Proposition~\ref{sp:prop:shell}, we shall need the following
two propositions. 
\begin{proposition}\label{prop:moment}
Let $j$ be a block index in \eqref{eq:scales-intro}, $0\leq l\leq l_*(j)$ and
$\sigma=\pm1$. For $L\geq1$ and $c_{n,k}\in\mathbb C$,
$(n,k)\in\mathcal I_{j,\lambda}$, let $u(r,\tau)$ be given by
\eqref{eq:trace}.
Write $\|c\|_{\ell^2}^2=\sum_{(n,k)\in\mathcal I_{j,\lambda}}|c_{n,k}|^2$.
On $(0,\infty)\times(-1,1)$, with measure $dr\,d\tau$, we have
the following estimates uniformly in $L$.
\begin{equation}\label{rad4}
 \|u\|_{L^4(dr\,d\tau)}^4
 \lesssim\Big(\frac{\lambda}{2^j}\Big)^{2/3}
 \min\Big\{2^{j-l/2},
 \Big[2^j\Big(1+L\Big(\frac{2^j}{\lambda}\Big)^{1/3}\Big)\Big]^{1/2}\Big\}
 \|c\|_{\ell^2}^4 .
\end{equation}
Consequently,
\begin{equation}\label{radq}
 \|u\|_{L^{q_d}(dr\,d\tau)}
 \lesssim\Big(\frac{\lambda}{2^j}\Big)^{\frac2{3d+2}}
 \min\Big\{2^{3j-3l/2},
 2^{(7j-l)/4}\Big(1+L\Big(\frac{2^j}{\lambda}\Big)^{1/3}\Big)^{5/4}
 \Big\}^{\frac1{3d+2}}\|c\|_{\ell^2}.
\end{equation}
\end{proposition}

The following estimate uses the separation of the two angular cubes
in each pair of the Whitney decomposition \eqref{Whitney-square}.
\begin{proposition}\label{lem:caps}
Let $d\geq3$. Fix $t$ and a Whitney pair $Q_1\sim Q_2$, and write
$\varrho=\varrho(Q_1,Q_2)$. Let $T_{i,n}^{\lambda,t}$ be as in
\eqref{eq:Ti-n} with phase \eqref{sphere-phase}.
Suppose that the amplitudes $a_{i,n}(x,s,t,\xi)$ are compactly supported
in the coordinate patches of Section~\ref{sec:angular-decomposition}
and that the derivatives of $a_{i,n}(x,s,t,\varrho\eta)$ in $(x,s,\eta)$
are uniformly bounded. Then, uniformly in $t$,
\begin{equation}\label{bilinear}
\begin{aligned}
 &\Big\|\prod_{i=1}^2
 \Big(\sum_{n,k}\big|T_{i,n}^{\lambda,t}
 \big(\mathbf1_{Q_i}g_{n,k}(t,\cdot)\big)(x,s)\big|^2\Big)^{1/2}
 \Big\|_{L^{\frac{q_d}{2}}(dx\,ds)}\\
 &\quad\lesssim \lambda^{\frac{3(d-2)}{3d+2}}
 \big(\lambda\varrho^2\big)^{-\frac2{3d+2}}
 \prod_{i=1}^2\Big(\sum_{n,k}\|\mathbf1_{Q_i}g_{n,k}(t,\cdot)\|_{L^2(\mathbb R^{d-2})}^2\Big)^{1/2}.
\end{aligned}
\end{equation}
\end{proposition}

We shall prove Proposition \ref{prop:moment} and Proposition~\ref{lem:caps}
in Sections~\ref{sp:sec:four} and~\ref{sec:angular}, respectively.

\begin{proof}[Proof of Proposition~\ref{sp:prop:shell}]
Fix $\gamma$ and $t$ in \eqref{ang-sum}. By \eqref{Whitney-square}
and $d\omega\sim dx\,ds$,
\begin{align*}
 \|F(r,\omega;t)\|_{L^{q_d}(dr\,d\omega)}^2
 &=\|F(r,\omega;t)^2\|_{L^{\frac{q_d}{2}}(dr\,d\omega)}\\
 &\lesssim\sum_{Q_1\sim Q_2}
 \|F_{Q_1}(r,x,s;t)F_{Q_2}(r,x,s;t)\|_{L^{\frac{q_d}{2}}(dr\,dx\,ds)}.
\end{align*}
Fix $Q_1\sim Q_2$ and write $\varrho=\varrho(Q_1,Q_2)$.
We estimate $F_{Q_1}(r,x,s;t)F_{Q_2}(r,x,s;t)$.

\medskip
\noindent\textbf{Introduction of the  translation}
For a nonadjacent pair $Q_1\sim Q_2$, we have $\varrho\sim Ah$,
where $h$ is the common side length of $Q_1$ and $Q_2$.
For an adjacent pair at the last generation, we have
$\varrho=\lambda^{-1/2}\sim h$.
Thus, by the support conditions on $\chi_i$, we have
$|\xi|\lesssim\varrho$ on the support of $a_{i,n}$ for $i=1,2$.
Differentiating \eqref{sphere-phase} with respect to $s$, we obtain
\[
 \partial_s\varphi(x,s,\xi)
 =1-\frac12\sec^2s\,\big(|\xi|^2-(x\cdot\xi)^2\big)+O(|\xi|^3).
\]
Since $1-\partial_s\varphi(x,s,\xi)$ vanishes to second order
at $\xi=0$, setting $\xi=\varrho\eta$ and using Taylor's formula,
we obtain
\[
 \big|\partial_{x,s,\eta}^{\beta}(1-\partial_s\varphi(x,s,\varrho\eta))\big|
 \lesssim_\beta\varrho^2
\]
for every multi-index $\beta$ and
$(x,s,t,\varrho\eta)\in\operatorname{supp}a_{i,n}$. Under the translation
$s\mapsto s-\frac{\tau}{\lambda\varrho^2}$, the leading
term $\nu s$ in the phase of the $n$-th summand becomes
\[
 \nu\Big(s-\frac{\tau}{\lambda\varrho^2}\Big)
 =\nu s-\frac{\nu\tau}{\lambda\varrho^2}.
\]
To compensate for this change in both factors, we use the modulation
in \eqref{eq:trace} with $L=\lambda\varrho^2\geq1$. For $|\tau|<1$ set
\begin{equation}\label{eq:modulated-factors}
 U_{Q_i}(r,x,s,\tau;t)
 =\sum_{n,k}b_{n,k}^{\sigma,l}(r)e^{i\sigma\Theta_{n,k}(r)}
 e^{i\nu\frac{\tau}{\lambda\varrho^2}}T_{i,n}^{\lambda,t}
 \big(\mathbf1_{Q_i}g_{n,k}(t,\cdot)\big)(x,s).
\end{equation}
In particular, $U_{Q_i}(r,x,s,0;t)=F_{Q_i}(r,x,s;t)$.

In order to apply Proposition~\ref{prop:moment}, we shall use
Lemma~\ref{lem:sogge} to reduce the estimate at $\tau=0$ to an
integral estimate in $\tau$. However, differentiating the modulation
$e^{i\nu\frac{\tau}{\lambda\varrho^2}}$ with respect to $\tau$ gives rise to a factor
$\frac{\nu}{\lambda\varrho^2}\sim\varrho^{-2}$. To avoid this loss, we observe that
\begin{align*}
 \partial_\tau\Big(\nu\varphi(x,s,\xi)+\frac{\nu\tau}{\lambda\varrho^2}\Big)
 &=\frac{\nu}{\lambda\varrho^2},\\
 \frac{1}{\lambda\varrho^2}\partial_s\Big(\nu\varphi(x,s,\xi)+\frac{\nu\tau}{\lambda\varrho^2}\Big)
 &=\frac{\nu}{\lambda\varrho^2}\partial_s\varphi(x,s,\xi)
 =\frac{\nu}{\lambda\varrho^2}+O(1),
\end{align*}
where we have used $\partial_s\varphi=1+O(\varrho^2)$. Thus the vector field
$X=\partial_\tau-\frac{1}{\lambda\varrho^2}\partial_s$
in Lemma~\ref{lem:sogge} satisfies
\[
 X\Big(\nu\varphi(x,s,\xi)+\frac{\nu\tau}{\lambda\varrho^2}\Big)
 =\frac{\nu}{\lambda\varrho^2}(1-\partial_s\varphi(x,s,\xi))=O(1).
\]
We apply \eqref{eq:product-trace} in Lemma~\ref{lem:sogge} with
exponent $\frac{q_d}{2}$ and $L=\lambda\varrho^2$ to
\[
 G(r,x,s,\tau)=U_{Q_1}(r,x,s,\tau;t)U_{Q_2}(r,x,s,\tau;t).
\]
 Notice that \[
X\Big(b_{n,k}^{\sigma,l}(r)e^{\mathrm i\sigma\Theta_{n,k}(r)}\Big)=0,
\mbox{ and } Xg_{n,k}(t,\xi)=0.
\]
By the direct calculation, one has
\begin{align*}
X\Big(e^{\mathrm i\nu(\varphi(x,s,\xi)+\frac{\tau}{\lambda\varrho^2})}\Big)=\frac{\mathrm i\nu}{\lambda\varrho^2}
\big(1-\partial_s\varphi(x,s,\xi)\big)
e^{\mathrm i\nu(\varphi(x,s,\xi)+\frac{\tau}{\lambda\varrho^2})}
\end{align*}
and
\[
Xa_{i,n}(x,s,t,\xi)
=-\frac1{\lambda\varrho^2}\partial_sa_{i,n}(x,s,t,\xi).
\]
By the chain rule, we obtain
\begin{align*}
&X\Big(
e^{\mathrm i\nu(\varphi(x,s,\xi)+\frac{\tau}{\lambda\varrho^2})}
a_{i,n}(x,s,t,\xi)\Big)=e^{\mathrm i\nu(\varphi(x,s,\xi)+\frac{\tau}{\lambda\varrho^2})}
\Big[
\frac{\mathrm i\nu}{\lambda\varrho^2}
(1-\partial_s\varphi)a_{i,n}
-\frac1{\lambda\varrho^2}\partial_sa_{i,n}
\Big].
\end{align*}
For convenience, we denote the modified amplitude function by
\begin{equation}\label{eq:trace-amplitude}
 \begin{aligned}
 \widetilde a_{i,n}(x,s,t,\xi)
 &=\frac{\mathrm i\nu}{\lambda\varrho^2}
 \big(1-\partial_s\varphi(x,s,\xi)\big)a_{i,n}(x,s,t,\xi)-\frac{1}{\lambda\varrho^2}\partial_s a_{i,n}(x,s,t,\xi).
 \end{aligned}
\end{equation}
By the Leibniz chain rule and the bounds on $1-\partial_s\varphi$,
\[
 \big|\partial_{x,s,\eta}^\beta\big[\widetilde a_{i,n}(x,s,t,\varrho\eta)\big]\big|
 \lesssim_\beta\frac{\nu}{\lambda}+\frac{1}{\lambda\varrho^2}
 \lesssim_\beta 1,
\]
since $\nu\sim\lambda$ and $\lambda\varrho^2\geq1$. Moreover,
$\operatorname{supp}\widetilde a_{i,n}\subseteq\operatorname{supp}a_{i,n}$.

\medskip
\noindent\textbf{The estimate for a Whitney pair.}
For fixed $i,x,s,t$, the sum $U_{Q_i}(r,x,s,\tau;t)$ in
\eqref{eq:modulated-factors} is precisely $u(r,\tau)$ in
\eqref{eq:trace} with $L=\lambda\varrho^2$ and 
\[
 c_{n,k}=T_{i,n}^{\lambda,t}\big(\mathbf1_{Q_i}g_{n,k}(t,\cdot)\big)(x,s).
\]
To record the dependence on the angular separation, for $v\geq1$  we  define
\[
 D_{j,l}(v)=\min\Big\{
 \frac{2^{j-3l/2}}{v},\quad
 \frac{2^{-(j+l)/4}}{v}
 \Big(1+v\Big(\frac{2^j}{\lambda}\Big)^{1/3}\Big)^{5/4}
 \Big\}.
\]
The $(3d+2)$-th power of the factor multiplying $\|c\|_{\ell^2}$ in
\eqref{radq} reads as
\begin{align*}
 \Big(\frac{\lambda}{2^j}\Big)^2
 \min\Big\{2^{3j-3l/2},\,
 2^{(7j-l)/4}\Big(1+\lambda\varrho^2
 \Big(\frac{2^j}{\lambda}\Big)^{1/3}\Big)^{5/4}\Big\}=\lambda^2\big(\lambda\varrho^2\big)
 D_{j,l}\big(\lambda\varrho^2\big).
\end{align*}
By Proposition~\ref{prop:moment},
\begin{align*}
 \|U_{Q_i}(r,x,s,\tau;t)\|_{L^{q_d}(dr\,d\tau)}\lesssim\lambda^{\frac2{3d+2}}
 \Big[\lambda\varrho^2D_{j,l}\big(\lambda\varrho^2\big)\Big]^{\frac1{3d+2}}
 \Big(\sum_{n,k}\big|T_{i,n}^{\lambda,t}
 \big(\mathbf1_{Q_i}g_{n,k}(t,\cdot)\big)(x,s)\big|^2\Big)^{\frac12}.
\end{align*}
H\"older's inequality in $(r,\tau)$ followed by \eqref{bilinear}
in $(x,s)$ gives
\begin{align}
 &\Big\|\prod_{i=1}^2 U_{Q_i}(r,x,s,\tau;t)\Big\|_{L^{\frac{q_d}{2}}(dr\,dx\,ds\,d\tau)}\\
 &\quad\leq
 \Big\|\prod_{i=1}^2\|U_{Q_i}(r,x,s,\tau;t)\|_{L^{q_d}(dr\,d\tau)}\Big\|_{L^{\frac{q_d}{2}}(dx\,ds)}\notag\\
 &\quad\lesssim \lambda^{\frac4{3d+2}}
 \Big[\lambda\varrho^2D_{j,l}\big(\lambda\varrho^2\big)\Big]^{\frac2{3d+2}}
 \Big\|\prod_{i=1}^2\Big(\sum_{n,k}
 \big|T_{i,n}^{\lambda,t}\big(\mathbf1_{Q_i}g_{n,k}(t,\cdot)\big)(x,s)\big|^2\Big)^{1/2}
 \Big\|_{L^{\frac{q_d}{2}}(dx\,ds)}\notag\\
 &\quad\lesssim
 \lambda^{\frac4{3d+2}}\lambda^{\frac{3(d-2)}{3d+2}}
 D_{j,l}\big(\lambda\varrho^2\big)^{\frac2{3d+2}}
 \prod_{i=1}^2\Big(\sum_{n,k}
 \|\mathbf1_{Q_i}g_{n,k}(t,\cdot)\|_{L^2(\R^{d-2})}^2\Big)^{1/2}.\label{eq:preceding}
\end{align}
Replacing $a_{1,n}$ or $a_{2,n}$ by the corresponding amplitude in
\eqref{eq:trace-amplitude} gives the same bound for $(XU_{Q_1})U_{Q_2}$
and $U_{Q_1}(XU_{Q_2})$, respectively.
By \eqref{eq:product-trace} and the product rule,
\begin{align*}
 &\|F_{Q_1}(r,x,s;t)F_{Q_2}(r,x,s;t)\|_{L^{\frac{q_d}{2}}(dr\,dx\,ds)}\\
 &\quad\lesssim
 \Big\|\prod_{i=1}^2 U_{Q_i}(r,x,s,\tau;t)\Big\|_{L^{\frac{q_d}{2}}(dr\,dx\,ds\,d\tau)}\\
 &\qquad\quad+\sum_{i=1}^2
 \big\|(XU_{Q_i})(r,x,s,\tau;t)U_{Q_{3-i}}(r,x,s,\tau;t)\big\|_{L^{\frac{q_d}{2}}(dr\,dx\,ds\,d\tau)}.
\end{align*}
Applying \eqref{eq:preceding}  to each of these three terms in the above, 
we obtain
\begin{equation}\label{pair-final}
 \begin{aligned}
 &\|F_{Q_1}(r,x,s;t)F_{Q_2}(r,x,s;t)\|_{L^{\frac{q_d}{2}}(dr\,dx\,ds)}\\
 &\quad\lesssim\lambda^{2\mu(d,q_d)}
 D_{j,l}\big(\lambda\varrho^2\big)^{\frac2{3d+2}}
 \prod_{i=1}^2\Big(\sum_{n,k}
 \|\mathbf1_{Q_i}g_{n,k}(t,\cdot)\|_{L^2(\R^{d-2})}^2\Big)^{1/2}.
 \end{aligned}
\end{equation}

\medskip
\noindent\textbf{Summation over the Whitney pairs.}
The spherical measure is invariant under the rotations in
Section~\ref{sec:angular-decomposition}. We return to the original
input coordinates before summing \eqref{pair-final}, since the input
$L^2$ norms remain uniformly comparable. Fix a generation with
$h=\ell(Q_1)=\ell(Q_2)$. For each $Q_1$, the parent
of $Q_2$ must be adjacent to the parent of $Q_1$. By symmetry, for each fixed $Q_2$, 
there are $O_d(A^{d-2})$ choices of $Q_1$ such that $Q_1\sim Q_2$. 
By Cauchy--Schwarz,
\begin{align*}
 &\sum_{\substack{Q_1\sim Q_2\\ \ell(Q_1)=\ell(Q_2)=h}}
 \prod_{i=1}^2\Big(\sum_{n,k}
 \|\mathbf1_{Q_i}g_{n,k}(t,\cdot)\|_{L^2(\R^{d-2})}^2\Big)^{1/2}\\
 &\quad\leq
 \prod_{i=1}^2\Big(
 \sum_{\substack{Q_1\sim Q_2\\ \ell(Q_1)=\ell(Q_2)=h}}
 \sum_{n,k}\|\mathbf1_{Q_i}g_{n,k}(t,\cdot)\|_{L^2(\R^{d-2})}^2
 \Big)^{1/2}\\
 &\quad\lesssim\sum_{\ell(Q)=h}\sum_{n,k}
 \|\mathbf1_Q g_{n,k}(t,\cdot)\|_{L^2(\R^{d-2})}^2
 =\sum_{n,k}\|g_{n,k}(t,\cdot)\|_{L^2(\R^{d-2})}^2.
\end{align*}

The last equality uses the disjointness of the cubes at this
generation. We group the Whitney pairs according to
\[
 2^m\leq\lambda\varrho^2(Q_1,Q_2)<2^{m+1},\qquad m\in\mathbb N_0.
\]
For a nonadjacent pair in this group,
$h\sim A^{-1}(2^m/\lambda)^{1/2}$, so only a bounded number of
generations occur. Since
\[
 D_{j,l}\big(\lambda\varrho^2(Q_1,Q_2)\big)\sim D_{j,l}(2^m)
\]
within each group, \eqref{Whitney-square} and \eqref{pair-final} give
\begin{align*}
 &\|F(r,\omega;t)\|_{L^{q_d}(dr\,d\omega)}^2\\
 &\quad\lesssim\sum_{m\geq0}
 \sum_{\substack{Q_1\sim Q_2\\ 2^m\leq\lambda\varrho^2(Q_1,Q_2)<2^{m+1}}}
 \|F_{Q_1}(r,x,s;t)F_{Q_2}(r,x,s;t)\|_{L^{\frac{q_d}{2}}(dr\,dx\,ds)}\\
 &\quad\lesssim\lambda^{2\mu(d,q_d)}
 \Big(\sum_{m\geq0}D_{j,l}(2^m)^{\frac2{3d+2}}\Big)
 \sum_{n,k}\|g_{n,k}(t,\cdot)\|_{L^2(\R^{d-2})}^2.
\end{align*}

It remains to take the integral over $t$.  The definition of $g_{n,k}$ in Section~\ref{sec:angular-decomposition}
yields
\begin{align*}
 \int_{\mathbb R}\sum_{n,k}
 \|g_{n,k}(t,\cdot)\|_{L^2(\R^{d-2})}^2\,dt
 &=\sum_{n,k}\frac{1}{|\kappa_n|^2}\Big(\frac{\nu}{\lambda}\Big)^{d-2}
 \int_{\mathbb S^{d-1}}|\eta_\gamma^{\mathrm{in}}(w)A_{n,k}(w)|^2\,dw\\
 &\lesssim\sum_{n,k}\|A_{n,k}\|_{L^2(\mathbb S^{d-1})}^2
 =\|f_j\|_{L^2(\Omega)}^2.
\end{align*}
Here we have used $\nu\sim\lambda$ and $|\kappa_n|\sim1$. 
Since the spherical measure is invariant under rotations and
$F(r,\omega;t)$ is supported in a fixed bounded interval in $t$.
Thus, apply Minkowski's inequality to \eqref{ang-sum} and then
Cauchy--Schwarz in $t$, we arrive at
\begin{align*}
 \|f_{j,l}^{\sigma,\gamma}\|_{L^{q_d}(\Omega)}
 &\leq\int\|F(r,R_t\omega;t)\|_{L^{q_d}(\Omega)}\,dt
 \lesssim\Big(\int\|F(r,\omega;t)\|_{L^{q_d}(dr\,d\omega)}^2\,dt\Big)^{1/2}\\
 &\lesssim\lambda^{\mu(d,q_d)}
 \Big(\sum_{m\geq0}D_{j,l}(2^m)^{\frac2{3d+2}}\Big)^{1/2}
 \|f_j\|_{L^2(\Omega)}.
\end{align*}
Summing over the finitely many patches, we conclude that
\begin{equation}\label{angular-sum}
 \|f_{j,l}^\sigma\|_{L^{q_d}(\Omega)}
 \lesssim\lambda^{\mu(d,q_d)}\|f_j\|_{L^2(\Omega)}
 \sum_{m\geq0}D_{j,l}(2^m)^{\frac1{3d+2}}.
\end{equation}

\medskip
\noindent\textbf{Summation over the angular scales.}
If $2^m(2^j/\lambda)^{1/3}\leq1$, the second term in the definition
of $D_{j,l}(2^m)$ gives
\[
 \sum_{\substack{m\geq0\\2^m(2^j/\lambda)^{1/3}\leq1}}
 D_{j,l}(2^m)^{\frac1{3d+2}}
 \lesssim 2^{-\frac{j+l}{4(3d+2)}}\sum_{m\geq0}2^{-\frac{m}{3d+2}}
 \lesssim 2^{-\frac{j+l}{4(3d+2)}}.
\]
If $2^m(2^j/\lambda)^{1/3}>1$, then
\begin{align}\label{eq:bound-Djl}
 D_{j,l}(2^m)\lesssim
 \min\Big\{2^{j-3l/2-m},\,
 2^{(m-j-l)/4}\Big(\frac{2^j}{\lambda}\Big)^{5/12}\Big\}.
\end{align}
The two terms are equal at the real number $m_*$ determined by
\[
 2^{m_*}=2^{j-l}\Big(\frac{\lambda}{2^j}\Big)^{1/3}.
\]
Equivalently, we can rewrite \eqref{eq:bound-Djl} into
\[
 D_{j,l}(2^m)\lesssim
 2^{-l/2}\Big(\frac{2^j}{\lambda}\Big)^{1/3}
 \min\Big\{2^{m_*-m},2^{(m-m_*)/4}\Big\}.
\]
Using the increasing term for $m\leq m_*$ and the decreasing term
for $m>m_*$, we obtain
\begin{align*}
 \sum_{\substack{m\geq0\\2^m(2^j/\lambda)^{1/3}>1}}
 D_{j,l}(2^m)^{\frac1{3d+2}}
 &\lesssim 2^{-\frac l{2(3d+2)}}\Big(\frac{2^j}{\lambda}\Big)^{\frac1{3(3d+2)}}
 \Big[
 \sum_{0\leq m\leq m_*}2^{\frac{m-m_*}{4(3d+2)}}
 +\sum_{\substack{m\geq0\\m>m_*}}2^{\frac{m_*-m}{3d+2}}
 \Big]\\
 &\quad\lesssim 2^{-\frac l{2(3d+2)}}\Big(\frac{2^j}{\lambda}\Big)^{\frac1{3(3d+2)}}.
\end{align*}
Both geometric sums are uniformly bounded. Combining the two ranges of
$m$ in \eqref{angular-sum}, we obtain
\[
 \|f_{j,l}^\sigma\|_{L^{q_d}(\Omega)}
 \lesssim\lambda^{\mu(d,q_d)}
 \Big[2^{-\frac{j+l}{4(3d+2)}}
 +2^{-\frac l{2(3d+2)}}\Big(\frac{2^j}{\lambda}\Big)^{\frac1{3(3d+2)}}\Big]
 \|f_j\|_{L^2(\Omega)},
\]
which proves \eqref{eq:shell-estimate}.
\end{proof}

\subsection{Proof of Proposition \ref{prop:moment}}\label{sp:sec:four}
We begin with a standard nonstationary phase estimate.
\begin{lemma}
For fixed $j,l$ and $\sigma=\pm1$, Let $A$ be a product of $\iota$ factors, each equal to
$b_{n,k}^{\sigma,l}$ or $\overline{b_{n,k}^{\sigma,l}}$ with
$(n,k)\in\mathcal I_{j,\lambda}$ and $\iota=2$ or $\iota=4$. Let $\mathcal K$ be the intersection
of the corresponding shells.
Let $\phi$ be a real $C^3$ phase near $\mathcal K$ and $T\geq0$.
Suppose that for $T$ sufficiently large we have on $\mathcal K$
\[
 |\phi'(r)|\gtrsim\frac{T}{\delta_{j,l}},\,\,\,\,
 |\partial_r^a\phi'(r)|\lesssim\frac{T}{\delta_{j,l}^{a+1}},
 \,\, a=1,2.
\]
Then
\begin{equation}\label{eq:IntByParts2}
 \Big|\int_0^\infty e^{i\sigma\phi(r)}A(r)\,dr\Big|
 \lesssim\Big(\frac{\lambda}{2^j}\Big)^{\iota/6}
 \delta_{j,l}^{1-\iota/4}(1+T)^{-2}.
\end{equation}
\end{lemma}

We first apply \eqref{eq:IntByParts2} to establish almost orthogonality
for the radial factors in \eqref{eq:fMl}.

\begin{lemma}\label{sp:lem:radial-synthesis}
Let $j$ be a block index in \eqref{eq:scales-intro}, $0\leq l\leq l_*(j)$ and
$\sigma=\pm1$. For each $(n,k)\in\mathcal I_{j,\lambda}$, let
$c_{n,k}\in\mathbb C$. For $u$ as in \eqref{eq:trace}, we have
\[
 u(r,0)=\sum_{(n,k)\in\mathcal I_{j,\lambda}} c_{n,k}
 b_{n,k}^{\sigma,l}(r)e^{i\sigma\Theta_{n,k}(r)}.
\]
Then
\begin{equation}\label{eq:radial-synthesis}
 \|u(\cdot,0)\|_{L^2(dr)}^2
 \lesssim\sum_{(n,k)\in\mathcal I_{j,\lambda}}|c_{n,k}|^2.
\end{equation}
\end{lemma}
\begin{proof}
Expanding the square, we obtain
\begin{equation}\label{oscillatory-integral}
 \|u(\cdot,0)\|_{L^2(dr)}^2
 =\sum_{(n,k),(m,k')\in\mathcal I_{j,\lambda}}
 c_{n,k}\overline{c_{m,k'}}\,G_{n,k;m,k'},
\end{equation}
where 
\begin{align*}
 G_{n,k;m,k'}
 &=\int_{\mathbb R}
 e^{i\sigma(\Theta_{n,k}(r)-\Theta_{m,k'}(r))}
 b_{n,k}^{\sigma,l}(r)
 \overline{b_{m,k'}^{\sigma,l}(r)}\,dr.
\end{align*}

We claim that
\begin{equation}\label{eq:radial-gram}
 |G_{n,k;m,k'}|
 \lesssim
 \Bigl(\frac{\lambda}{2^j}\Bigr)^{1/3}\sqrt{\delta_{j,l}}\,
 \bigl(1+\sqrt{\delta_{j,l}}\,|n-m|\bigr)^{-2}.
\end{equation}
Let $\mathcal K:=\mathcal S_{n,k}^{j,l}\cap\mathcal S_{m,k'}^{j,l}$. 
We may therefore assume $\mathcal K\ne\varnothing$.
Write
\begin{equation}\label{eq:radial-gram-integral}
 G_{n,k;m,k'}=\int_{\mathbb R}e^{i\sigma\phi(r)}B(r)\,dr,
\end{equation}
where
\[
 B(r)=b_{n,k}^{\sigma,l}(r)\overline{b_{m,k'}^{\sigma,l}(r)},\quad
 \phi(r)=\Theta_{n,k}(r)-\Theta_{m,k'}(r).
\]
Using \eqref{eq:p}, we have
\[
 \phi'=-\frac{\lambda_{n,k}^2-\lambda_{m,k'}^2-(n-m)(n+m+d-2)r^{-2}}
 {p_{n,k}+p_{m,k'}}.
\]
Since $\lambda\leq\lambda_{n,k},\lambda_{m,k'}\leq\lambda+1$, we have
$|\lambda_{n,k}^2-\lambda_{m,k'}^2|\leq 2\lambda+1$.
It follows from $n+m+d-2\sim\lambda$ and $r\sim1$ that
\[
 \Big|\lambda_{n,k}^2-\lambda_{m,k'}^2
 -(n-m)(n+m+d-2)r^{-2}\Big|
 \sim\lambda|n-m|
\]
provided $|n-m|$ is sufficiently large.

On $\mathcal S_{n,k}^{j,l}$, we have $r-r_{n,k}\sim\delta_{j,l}$
and $r+r_{n,k}\sim1$. By \eqref{eq:momentum-factorization},
\[
 p_{n,k}(r)=\lambda_{n,k}(r-r_{n,k})^{1/2}
 \frac{(r+r_{n,k})^{1/2}}{r}.
\]
Hence, by Leibniz's rule, for $0\leq a\leq2$,
\[
 |\partial_r^a p_{n,k}(r)|
 \lesssim_a\lambda\sum_{b=0}^a(r-r_{n,k})^{1/2-b}
 \lesssim_a\lambda\delta_{j,l}^{1/2-a}.
\]
The same estimate holds for $p_{m,k'}$ on $\mathcal S_{m,k'}^{j,l}$.
Since $p_{n,k}+p_{m,k'}\sim\lambda\sqrt{\delta_{j,l}}$
on $\mathcal K$, differentiating the identity
$(p_{n,k}+p_{m,k'})(p_{n,k}+p_{m,k'})^{-1}=1$,
we obtain
\[
 \Big|\partial_r^a\Big(\frac{1}{p_{n,k}+p_{m,k'}}\Big)\Big|
 \lesssim_a\frac{1}{\lambda\delta_{j,l}^{a+1/2}},
 \qquad 0\leq a\leq2.
\]
 Therefore, we obtain
\begin{equation}\label{eq:radial-phase-separation}
 \begin{aligned}
 |\phi'(r)|&\gtrsim\frac{|n-m|}{\sqrt{\delta_{j,l}}},
 \qquad |n-m|\geq C,\\
 |\partial_r^a\phi'(r)|&\lesssim
 \frac{1+|n-m|}{\delta_{j,l}^{a+1/2}},
 \qquad 0\leq a\leq2.
 \end{aligned}
\end{equation}
With $T=\sqrt{\delta_{j,l}}\,|n-m|$, \eqref{eq:radial-phase-separation}
gives the required phase bounds for large $T$, since $\delta_{j,l}\leq1$.
Applying \eqref{eq:IntByParts2} to \eqref{eq:radial-gram-integral}
with $\iota=2$ proves \eqref{eq:radial-gram}.

We now sum \eqref{eq:radial-gram} over $(m,k')$ for fixed $(n,k)$.
To this end, we decompose the sum according to the size of
$\sqrt{\delta_{j,l}}\,|n-m|$ and obtain
\begin{align*}
 \sum_{(m,k')\in\mathcal I_{j,\lambda}}|G_{n,k;m,k'}|
 &=\sum_{s=0}^\infty
 \sum_{\substack{(m,k')\in\mathcal I_{j,\lambda}\\
 s\leq\sqrt{\delta_{j,l}}\,|n-m|<s+1}}
 |G_{n,k;m,k'}|\\
 &\lesssim
 \Bigl(\frac{\lambda}{2^j}\Bigr)^{1/3}\sqrt{\delta_{j,l}}
 \sum_{s=0}^\infty(1+s)^{-2}
 \sum_{\substack{(m,k')\in\mathcal I_{j,\lambda}\\
 s\leq\sqrt{\delta_{j,l}}\,|n-m|<s+1}}1.
\end{align*}
For each integer $s\geq0$, the condition
\begin{align*}
 s\leq\sqrt{\delta_{j,l}}\,|n-m|<s+1
\end{align*}
implies that
\begin{align*}
 m\in\Bigl(n-\frac{s+1}{\sqrt{\delta_{j,l}}},
 n-\frac{s}{\sqrt{\delta_{j,l}}}\Bigr]
 \cup\Bigl[n+\frac{s}{\sqrt{\delta_{j,l}}},
 n+\frac{s+1}{\sqrt{\delta_{j,l}}}\Bigr).
\end{align*}
Since both intervals have length $\delta_{j,l}^{-1/2}$, then by
\eqref{eq:packing} we have
\begin{align*}
 \#\bigl\{(m,k')\in\mathcal I_{j,\lambda}:
 s\leq\sqrt{\delta_{j,l}}\,|n-m|<s+1\bigr\}
 \lesssim
 1+\Bigl(\frac{2^j}{\lambda}\Bigr)^{1/3}\delta_{j,l}^{-1/2}.
\end{align*}
Consequently, summing over $s$ we obtain
\begin{align*}
 \sum_{(m,k')\in\mathcal I_{j,\lambda}}|G_{n,k;m,k'}|
 &\lesssim
 \Bigl(\frac{\lambda}{2^j}\Bigr)^{1/3}\sqrt{\delta_{j,l}}
 \Big[1+
 \Bigl(\frac{2^j}{\lambda}\Bigr)^{1/3}\delta_{j,l}^{-1/2}\Big]
 \sum_{s\geq0}(1+s)^{-2}\\
 &\lesssim
 1+\Bigl(\frac{\lambda}{2^j}\Bigr)^{1/3}\sqrt{\delta_{j,l}}
 \lesssim1.
\end{align*}
The last inequality follows from \eqref{eq:delta} since $C_0$ and $M_0$
are fixed. Thus applying Schur's test to \eqref{oscillatory-integral} proves
\eqref{eq:radial-synthesis}.
\end{proof}

Expanding $|u(r,\tau)|^2$ using \eqref{eq:trace}, we find that the term
corresponding to $(n,k)$ and $(m,k')$ has frequency $\frac{n-m}{L}$
in the $\tau$ variable:
\[
 e^{i\nu\frac{\tau}{L}}\overline{e^{i\mu\frac{\tau}{L}}}
 =e^{i(n-m)\frac{\tau}{L}}.
\]
Thus we can localize $n-m$ in the $\tau$ frequency variable before
using the radial oscillation to separate the values of $n+m$.

\begin{proof}[Proof of Proposition~\ref{prop:moment}]
For every $L\geq1$, Lemma~\ref{sp:lem:radial-synthesis} applied with coefficients
$c_{n,k}e^{i\nu\frac{\tau}{L}}$ gives
\begin{equation}\label{rad2}
 \sup_{|\tau|\leq1}\|u(\cdot,\tau)\|_{L^2(dr)}^2
 \lesssim\|c\|_{\ell^2}^2.
\end{equation}
For fixed $r$, let $\mathcal J(r)$ be the set of pairs in
$\mathcal I_{j,\lambda}$ for which $b_{n,k}^{\sigma,l}(r)\ne0$.
The count \eqref{eq:strip-count} also holds on the extended shells
for $r>1$, since $r\sim1$ and $|r-r_{n,k}|\leq2\delta_{j,l}$ there.
By Cauchy--Schwarz, \eqref{eq:symbol} and \eqref{eq:strip-count},
\[
\begin{aligned}
 |u(r,\tau)|^2
 &\leq \|c\|_{\ell^2}^2
 \sum_{(n,k)\in\mathcal J(r)}|b_{n,k}^{\sigma,l}(r)|^2\lesssim \|c\|_{\ell^2}^2\,\lambda^{2/3}2^{j/3}\delta_{j,l}
 \Big(\frac{\lambda}{2^j}\Big)^{1/3}\delta_{j,l}^{-1/2}
 =\lambda\sqrt{\delta_{j,l}}\,\|c\|_{\ell^2}^2.
\end{aligned}
\]
In particular, by \eqref{eq:delta},
\begin{equation}\label{unified-sup}
 \|u\|_{L^\infty(dr\,d\tau)}^2
 \lesssim\Big(\frac{\lambda}{2^j}\Big)^{2/3}2^{j-l/2}
 \|c\|_{\ell^2}^2.
\end{equation}
Combining this with \eqref{rad2} gives the first bound in \eqref{rad4}.

\medskip
\noindent\textbf{Near and far pairs.}
To prove the second bound in \eqref{rad4}, set
\begin{equation}\label{moment:threshold}
 H_0=\Big[\lambda\delta_{j,l}
 \Big(\Big(\frac{\lambda}{2^j}\Big)^{\frac13}+L\Big)\Big]^{\frac12}.
\end{equation}
Since
\[
 \frac{H_0}{\sqrt{\delta_{j,l}}}
 =\Big[\lambda\Big(\Big(\frac{\lambda}{2^j}\Big)^{\frac13}+L\Big)\Big]^{\frac12}
 =\Big(\frac{\lambda}{2^j}\Big)^{\frac23}
 \Big[2^j\Big(1+L\Big(\frac{2^j}{\lambda}\Big)^{\frac13}\Big)\Big]^{\frac12},
\]
it suffices to show that
\begin{equation}\label{eq:translated-reduction}
 \big\|u\big\|_{L^4(dr\,d\tau)}^2
 \lesssim\Big(\frac{H_0}{\sqrt{\delta_{j,l}}}\Big)^{\frac12}
 \|c\|_{\ell^2}^2.
\end{equation}

For this purpose, we decompose $[0,\infty)$ into consecutive half-open
intervals $I$ of length $H_0$ and define
\begin{align*}
	 u_I(r,\tau)&=\sum_{\substack{(n,k)\in\mathcal I_{j,\lambda}\\ n\in I}}
 c_{n,k}b_{n,k}^{\sigma,l}(r)e^{i\sigma\Theta_{n,k}(r)}e^{i\nu\frac{\tau}{L}}.
\end{align*}
Then
\begin{align*}
 |u(r,\tau)|^2
 &=\sum_{I\sim I'}u_I(r,\tau)\overline{u_{I'}(r,\tau)}
 +\sum_{I\not\sim I'}u_I(r,\tau)\overline{u_{I'}(r,\tau)}.
\end{align*}
Here $I\sim I'$ means that $I$ and $I'$ are identical or adjacent.
By \eqref{eq:delta} and \eqref{moment:threshold}, we have
\[
 \Big(\frac{2^j}{\lambda}\Big)^{\frac23}H_0^2\geq
 \lambda\delta_{j,l}\Big(\frac{2^j}{\lambda}\Big)^{\frac13}
 \gtrsim 2^{\frac j3}\geq1.
\]
Applying \eqref{eq:packing}, we find that
\[
 \#\{(n,k)\in\mathcal I_{j,\lambda}:n\in I\}
 \lesssim\Big(\frac{2^j}{\lambda}\Big)^{\frac13}H_0.
\]
By Cauchy--Schwarz and \eqref{eq:symbol},
\[
 \|u_I\|_{L^\infty(dr\,d\tau)}^2
 \leq \sum_{\substack{(n,k)\in\mathcal I_{j,\lambda}\\n\in I}}
 \|b_{n,k}^{\sigma,l}\|_{L^\infty(dr)}^2
 \sum_{\substack{(n,k)\in\mathcal I_{j,\lambda}\\ n\in I}}|c_{n,k}|^2
 \lesssim\frac{H_0}{\sqrt{\delta_{j,l}}}
 \sum_{\substack{(n,k)\in\mathcal I_{j,\lambda}\\ n\in I}}|c_{n,k}|^2 .
\]
Since for each $I$ there are at most three $I'$ such that $I\sim I'$,
\eqref{rad2} and Cauchy--Schwarz give
\begin{align}
 &\Big\|\sum_{I\sim I'}u_I\overline{u_{I'}}\Big\|_{L^2(dr\,d\tau)}
 \leq\sum_{I\sim I'}\|u_I\|_{L^\infty(dr\,d\tau)}
 \|u_{I'}\|_{L^2(dr\,d\tau)}
 \lesssim\Big(\frac{H_0}{\sqrt{\delta_{j,l}}}\Big)^{\frac12}
 \|c\|_{\ell^2}^2 .
 \label{moment:near}
\end{align}

Next, we consider the sum over $I\not\sim I'$. Interchanging $I$ and
$I'$ and taking complex conjugates, we may assume $n>m$ for
$n\in I$, $m\in I'$. Then $n-m\geq H_0$. For $H=2^hH_0$, $h\in\mathbb N_0$,
let $\mathcal P_H$ consist of the pairs $(n,m)$ with $n\in I$,
$m\in I'$, $I\not\sim I'$, for which
\[
 (n,k),(m,k')\in\mathcal I_{j,\lambda},\quad
 \mathcal S_{n,k}^{j,l}\cap\mathcal S_{m,k'}^{j,l}\ne\varnothing,
 \quad H\leq n-m<2H.
\]
Here $k,k'$ are uniquely determined by $n,m$, respectively, in
$\mathcal I_{j,\lambda}$. For each $(n,m)\in\mathcal P_H$, the two shells
must intersect for the product of the amplitudes to be nonzero. By
\eqref{eq:shell} we have
$|r_{n,k}-r_{m,k'}|\leq\tfrac32\delta_{j,l}$. By \eqref{eq:caustic}
and $|\lambda_{n,k}-\lambda_{m,k'}|\leq1$, we obtain
\[
 \begin{aligned}
 H\leq n-m&\leq \sqrt{V_n(1)}-\sqrt{V_m(1)}\\
 &=\lambda_{n,k}r_{n,k}-\lambda_{m,k'}r_{m,k'}
 \lesssim\lambda\delta_{j,l}+1\lesssim\lambda\delta_{j,l}.
\end{aligned}
\]
We claim that
\begin{equation}\label{pairK}
\begin{aligned}
 &\Big\|\sum_{(n,m)\in\mathcal P_H} c_{n,k}\overline{c_{m,k'}}
 b_{n,k}^{\sigma,l}\overline{b_{m,k'}^{\sigma,l}}
 e^{i\sigma(\Theta_{n,k}-\Theta_{m,k'})}
 e^{i(n-m)\frac{\tau}{L}}\Big\|_{L^2(dr\,d\tau)}^2\\
 &\qquad\lesssim\frac{\lambda\sqrt{\delta_{j,l}}}{H}
 \Big(\Big(\frac{\lambda}{2^j}\Big)^{\frac13}+L\Big)
 \sum_{(n,m)\in\mathcal P_H}|c_{n,k}|^2|c_{m,k'}|^2 .
\end{aligned}
\end{equation}

To see how \eqref{pairK} implies \eqref{eq:translated-reduction}, note that
\[
 \frac{\lambda\sqrt{\delta_{j,l}}}{H}
 \Big(\Big(\frac{\lambda}{2^j}\Big)^{1/3}+L\Big)
 =\frac{H_0}{\sqrt{\delta_{j,l}}}\frac{H_0}{H}.
\]
The sum of $|c_{n,k}|^2|c_{m,k'}|^2$ over $\mathcal P_H$ is at most
$\|c\|_{\ell^2}^4$. Taking square roots in \eqref{pairK}, summing over
$H=2^hH_0$, and using \eqref{moment:near}, we get
\[
 \big\|u\big\|_{L^4(dr\,d\tau)}^2
 \lesssim\Big(\frac{H_0}{\sqrt{\delta_{j,l}}}\Big)^{1/2}
 \Big(1+\sum_{h\geq1}2^{-h/2}\Big)\|c\|_{\ell^2}^2.
\]

\medskip
\noindent\textbf{Almost orthogonality in $\tau$.}
To prove \eqref{pairK}, we decompose
$[H,2H)$ into consecutive half-open intervals $J$ of length
$\min\{L,\delta_{j,l}^{-\frac12}\}$, allowing a shorter last interval.
For each $J$, define
\begin{align*}
 G_J(r,\tau)=\sum_{\substack{(n,m)\in\mathcal P_H\\n-m\in J}}
 c_{n,k}\overline{c_{m,k'}}\,
 b_{n,k}^{\sigma,l}(r)\overline{b_{m,k'}^{\sigma,l}(r)}
 e^{i\sigma(\Theta_{n,k}(r)-\Theta_{m,k'}(r))}
 e^{i(n-m)\frac{\tau}{L}}.
\end{align*}
Let $\chi\in\mathcal S(\mathbb R)$ satisfy $|\chi|\geq1$ on $[-1,1]$ and
$\operatorname{supp}\widehat\chi\subset[-1,1]$. For instance, we can take $\widehat\chi$ to be a nonnegative even
smooth function supported in $[-\frac12,\frac12]$ satisfying
\[
 \int_{\mathbb R}\widehat\chi(\xi)\,d\xi
 \geq\frac{\sqrt{2\pi}}{\cos(1/2)}.
\] 
For each $r$, by taking the Fourier transform in $t$, we obtain
\[
\mathcal F_\tau(\chi G_J)(r,\xi)
=\sum_{\substack{(n,m)\in\mathcal P_H\\n-m\in J}}
c_{n,k}\overline{c_{m,k'}}
b_{n,k}^{\sigma,l}(r)\overline{b_{m,k'}^{\sigma,l}(r)}
e^{\mathrm i\sigma(\Theta_{n,k}(r)-\Theta_{m,k'}(r))}
\widehat\chi\Big(\xi-\frac{n-m}{L}\Big).
\]
Since $\operatorname{supp}\chi\in[-1,1]$, it holds
\[
 \operatorname{supp}\mathcal F_\tau(\chi G_J)(r,\cdot)
\subset\bigcup_{n-m\in J}
\Big[\frac{n-m}{L}-1,\frac{n-m}{L}+1\Big]
\subset\frac JL+[-1,1].
\]
where we use the Minkowski sum of two sets.
Thus for each $\xi$, we have
\begin{align*}
 \#\Big\{J:\xi\in\frac{J}{L}+[-1,1]\Big\}
 &\leq\#\big\{J:J\cap L[\xi-1,\xi+1]\ne\varnothing\big\}\\
 &\lesssim 1+\frac{L}{\min\{L,\delta_{j,l}^{-\frac12}\}}
 \lesssim1+L\sqrt{\delta_{j,l}}.
\end{align*}
By Plancherel's theorem and Cauchy--Schwarz, we obtain
\begin{align}
 \int_0^\infty\int_{-1}^1\Big|\sum_J G_J\Big|^2d\tau\,dr
 &\le\int_0^\infty\int_\R
 \Big|\sum_J\mathcal F_\tau(\chi G_J)(r,\xi)\Big|^2d\xi\,dr\notag\\
 &\lesssim(1+L\sqrt{\delta_{j,l}})
 \sum_J\int_\R|\chi(\tau)|^2\|G_J(\cdot,\tau)\|_{L^2(dr)}^2d\tau .
 \label{moment:time}
\end{align}

For each fixed $\tau$ we expand
\begin{align*}
 \|G_J(\cdot,\tau)\|_{L^2(dr)}^2
 =\sum_{\substack{(n,m),(n',m')\in\mathcal P_H\\ n-m,n'-m'\in J}}
 c_{n,k}\overline{c_{m,k'}}\,\overline{c_{n',k''}}c_{m',k'''}
 e^{i(n-m-n'+m')\frac{\tau}{L}}I_{n,m,n',m'},
\end{align*}
where
\[
 I_{n,m,n',m'}=\int_0^\infty\Psi(r)e^{i\sigma\Phi(r)}\,dr,\qquad
 \Psi(r)=b_{n,k}^{\sigma,l}\overline{b_{m,k'}^{\sigma,l}}\,
 \overline{b_{n',k''}^{\sigma,l}}b_{m',k'''}^{\sigma,l},
\]
and
\[
 \Phi(r)=\Theta_{n,k}(r)-\Theta_{m,k'}(r)
 -\Theta_{n',k''}(r)+\Theta_{m',k'''}(r).
\]

\medskip
\noindent\textbf{Step 1. Linearization of the radial phase.}
For pairs $(n,m),(n',m')\in\mathcal P_H$ with $n-m,n'-m'\in J$, set
\[
 z=n+m,\quad w=n-m,\quad z'=n'+m',\quad w'=n'-m'.
\]
Let $\mathcal K:=\mathcal S_{n,k}^{j,l}\cap\mathcal S_{m,k'}^{j,l}
 \cap\mathcal S_{n',k''}^{j,l}\cap\mathcal S_{m',k'''}^{j,l}$. By \eqref{eq:symbol}, $\operatorname{supp}\Psi\subseteq\mathcal K$.
On $\mathcal K$
we claim that
\begin{equation}\label{moment:phase4}
 \Phi'(r)= A_r\frac{H(z-z')}{\lambda\delta_{j,l}^{\frac32}}
 + B_r\frac{w-w'}{\sqrt{\delta_{j,l}}}+\mathcal R(r),
\end{equation}
where $0<c\leq A_r,B_r\leq C$ and, for $b=0,1,2$,
\begin{align}\label{eq:bound-phase}
 |\partial_r^b A_r|+|\partial_r^b B_r|\lesssim\delta_{j,l}^{-b},
 \quad |\partial_r^b\mathcal R(r)|\lesssim\delta_{j,l}^{-b-\frac12}.
\end{align}

By \eqref{eq:p},
\[
 \Phi'(r)=-(p_{n,k}-p_{m,k'}-p_{n',k''}+p_{m',k'''}).
\]
For $x$ in the interval spanned by $n,m,n',m'$, set
\[
 a(x):=r_x(\lambda^2),\quad p(r,x):=p_x(r,\lambda^2).
\]
On $\mathcal K$, \eqref{eq:shell} gives $r-r_{n,k}\sim\delta_{j,l}$.
By \eqref{eq:caustic},
\[
 |a(n)-r_{n,k}|=r_{n,k}\frac{|\lambda_{n,k}-\lambda|}{\lambda}
 \leq\lambda^{-1}\ll\delta_{j,l}.
\]
The same estimate holds for the other three modes. Since $a$ is increasing,
$r-a(x)\sim\delta_{j,l}$ throughout the interval spanned by $n,m,n',m'$.
 In particular, by \eqref{eq:momentum-factorization},
$p(r,x)\sim p_{n,k}(r)\sim\lambda\sqrt{\delta_{j,l}}$.
The direct differentiation yields that \[
\big|\partial_r^h p(r,x)^\alpha\big|
\lesssim\delta_{j,l}^{-h}p(r,x)^\alpha,
\]
for each fixed $\alpha\in\R$ and $h\in\Bbb N$.

The error in replacing $\lambda_{n,k}$ by $\lambda$ is
\begin{equation}\label{moment:replace}
 E_{n,k}(r)=p_{n,k}(r)-p(r,n)
 =\frac{\lambda_{n,k}^2-\lambda^2}{p_{n,k}(r)+p(r,n)}.
\end{equation}
We also define
\[
 F_r(z,w):=p\Big(r,\frac{z+w}{2}\Big)
 -p\Big(r,\frac{z-w}{2}\Big).
\]
Then $F_r(z,w)=p(r,n)-p(r,m)$, and
\[
 \Phi'(r)=F_r(z',w')-F_r(z,w)+\mathcal R(r),
\]
where the remainder is
\[
 \mathcal R(r)=-E_{n,k}(r)+E_{m,k'}(r)
 +E_{n',k''}(r)-E_{m',k'''}(r).
\]
Since $|\lambda_{n,k}^2-\lambda^2|\lesssim\lambda$ and
$p_{n,k}(r)+p(r,n)\sim\lambda\sqrt{\delta_{j,l}}$, differentiating
\eqref{moment:replace} for each of the four modes gives
\[
 |\partial_r^b\mathcal R(r)|\lesssim\delta_{j,l}^{-b-1/2},
 \qquad b=0,1,2.
\]

To estimate $F_r(z',w')-F_r(z,w)$, set
\[
 z_t=tz+(1-t)z',\quad w_t=tw+(1-t)w',\quad 0\leq t\leq1.
\]
Since $w,w'\in J\subset[H,2H)$, we have $w_t\sim H$. For
each sign, $\frac{z_t\pm w_t}{2}$ is a convex combination of
$\frac{z\pm w}{2}$ and $\frac{z'\pm w'}{2}$. Thus all arguments of
$p(r,\cdot)$ along the segment lie in the interval $[\min\{n,m,n',m'\},\max\{n,m,n',m'\}]$.

Using $x\sim\lambda$ and $p(r,x)\sim\lambda\sqrt{\delta_{j,l}}$, we obtain
\begin{equation}\label{derp}
\begin{aligned}
 -\partial_xp(r,x)&=\frac{2x+d-2}{2r^2p(r,x)}
 \sim\delta_{j,l}^{-\frac12},\\
 -\partial_x^2p(r,x)&=\frac{1}{r^2p(r,x)}
 +\frac{(2x+d-2)^2}{4r^4p(r,x)^3}
 =\frac{4\lambda^2r^2+1}{4r^4p(r,x)^3}
 \sim\frac1{\lambda\delta_{j,l}^{\frac32}}.
\end{aligned}
\end{equation}
Consequently, uniformly in $t\in[0,1]$,
\[
\begin{aligned}
 -\partial_z F_r(z_t,w_t)
 &=\frac12\int_{\frac{z_t-w_t}{2}}^{\frac{z_t+w_t}{2}}
 (-\partial_x^2p)(r,x)\,dx
 \sim\frac H{\lambda\delta_{j,l}^{\frac32}},\\
 -\partial_w F_r(z_t,w_t)
 &=\frac12\sum_{\pm}(-\partial_xp)
 \Big(r,\frac{z_t\pm w_t}{2}\Big)
 \sim\delta_{j,l}^{-\frac12}.
\end{aligned}
\]
Applying the fundamental theorem of calculus along the segment gives
\[
\begin{aligned}
 F_r(z',w')-F_r(z,w)
 ={}&(z-z')\int_0^1(-\partial_zF_r)(z_t,w_t)\,dt+(w-w')\int_0^1(-\partial_w F_r)(z_t,w_t)\,dt.
\end{aligned}
\]
We therefore set
\[
\begin{aligned}
 A_r&=\frac{\lambda\delta_{j,l}^{\frac32}}H
 \int_0^1(-\partial_zF_r)(z_t,w_t)\,dt\sim1,\\
 B_r&=\sqrt{\delta_{j,l}}
 \int_0^1(-\partial_w F_r)(z_t,w_t)\,dt\sim1.
\end{aligned}
\]
Differentiating \eqref{derp} in $r$ gives, for $b=1,2$,
\[
 |\partial_r^b\partial_xp|\lesssim\delta_{j,l}^{-b-\frac12},
 \mbox{ and }
 |\partial_r^b\partial_x^2p|\lesssim\frac1{\lambda\delta_{j,l}^{b+\frac32}}.
\]
Applying these bounds  gives
$|\partial_r^b A_r|+|\partial_r^b B_r|\lesssim\delta_{j,l}^{-b}$,
completing the proof of \eqref{eq:bound-phase}.

\medskip
\noindent\textbf{Step 2. Decay of the radial interaction $I_{n,m,n',m'}$.}
We claim that
\begin{equation}\label{moment:gram4}
 |I_{n,m,n',m'}|
 \lesssim\Big(\frac{\lambda}{2^j}\Big)^{\frac23}
 \Big(1+\frac{H|z-z'|}{\lambda\sqrt{\delta_{j,l}}}\Big)^{-2}.
\end{equation}
Set $T=H|z-z'|/(\lambda\sqrt{\delta_{j,l}})$. Since $w,w'\in J$,
we can verify that $\sqrt{\delta_{j,l}}\,|w-w'|\leq\sqrt{\delta_{j,l}}\,|J|\leq1$.
Applying $\delta_{j,l}\leq1$ in \eqref{moment:phase4}, we obtain
\[
 |\Phi'(r)|\ge\frac{cT-C}{\delta_{j,l}},\,\,\,|\partial_r^a\Phi'(r)|\lesssim\frac{1+T}{\delta_{j,l}^{a+1}}.
 \qquad a=1,2.
\]
Thus, for $T$ sufficiently large,
\[
 |\Phi'(r)|\gtrsim\frac{T}{\delta_{j,l}},\qquad
 |\partial_r^a\Phi'(r)|\lesssim\frac{T}{\delta_{j,l}^{a+1}},
 \qquad a=1,2.
\]
Applying \eqref{eq:IntByParts2} with $\iota=4$ gives
\eqref{moment:gram4}.

\medskip
\noindent\textbf{Step 3. The counting argument.}
For each fixed pair $(n,m)\in\mathcal P_H$ with $n-m\in J$ and
$s\in\mathbb N_0$, consider the pairs $(n',m')\in\mathcal P_H$
for which
$
 w'\in J$
and $ s\leq\frac{H|z-z'|}{\lambda\sqrt{\delta_{j,l}}}<s+1.$
The points $(z',w')$ lie in the union of two rectangles of side
lengths $\frac{\lambda\sqrt{\delta_{j,l}}}{H}$ and $|J|$.
Cover these rectangles in the $(z',w')$-plane by squares of side
$\Big(\frac{\lambda}{2^j}\Big)^{\frac13}$. Since
$n'=\frac{z'+w'}2$ and $m'=\frac{z'-w'}2$, each square
restricts both $n'$ and $m'$ to intervals of length at most
$\Big(\frac{\lambda}{2^j}\Big)^{\frac13}$. By \eqref{eq:packing},
each such square contains only $O(1)$ pairs. Counting the squares gives
\begin{align*}
 \#\Big\{(n',m')\in\mathcal P_H:w'\in J,\quad
 s\leq\frac{H|z-z'|}{\lambda\sqrt{\delta_{j,l}}}<s+1\Big\}\lesssim
 \Big(1+\Big(\frac{2^j}{\lambda}\Big)^{\frac13}|J|\Big)
 \Big(1+\Big(\frac{2^j}{\lambda}\Big)^{\frac13}
 \frac{\lambda\sqrt{\delta_{j,l}}}{H}\Big).
\end{align*}
Since $H\lesssim\lambda\delta_{j,l}$, we have
\[
 \Big(\frac{2^j}{\lambda}\Big)^{\frac13}
 \frac{\lambda\sqrt{\delta_{j,l}}}{H}
 \gtrsim\Big(\frac{2^j}{\lambda}\Big)^{\frac13}\delta_{j,l}^{-\frac12}
 \gtrsim1.
\]
Thus we can absorb the constant term in the second factor.

\medskip
\noindent\textbf{Step 4. Summation by Schur's test.}
Combining Steps~2 and~3, we obtain
\begin{align*}
 \sup_{\substack{(n,m)\in\mathcal P_H\\ n-m\in J}}
 \sum_{\substack{(n',m')\in\mathcal P_H\\ n'-m'\in J}}
 |I_{n,m,n',m'}|
 &\lesssim\Big(\frac{\lambda}{2^j}\Big)^{\frac23}
 \Big(1+\Big(\frac{2^j}{\lambda}\Big)^{\frac13}|J|\Big)
 \Big(\frac{2^j}{\lambda}\Big)^{\frac13}
 \frac{\lambda\sqrt{\delta_{j,l}}}{H}\sum_{s\geq0}(1+s)^{-2}\\
 &\lesssim\Big(\frac{\lambda}{2^j}\Big)^{\frac13}
 \Big(1+\Big(\frac{2^j}{\lambda}\Big)^{\frac13}|J|\Big)
 \frac{\lambda\sqrt{\delta_{j,l}}}{H}.
\end{align*}
Since $I_{n,m,n',m'}=\overline{I_{n',m',n,m}}$, applying Schur's test to
the sequence $(|c_{n,k}c_{m,k'}|)_{(n,m)\in\mathcal P_H,\,n-m\in J}$
gives, uniformly in $\tau$,
\begin{align*}
 \|G_J(\cdot,\tau)\|_{L^2(dr)}^2
 &\leq\sum_{\substack{(n,m),(n',m')\in\mathcal P_H\\ n-m,n'-m'\in J}}
 |I_{n,m,n',m'}|\,|c_{n,k}c_{m,k'}|\,|c_{n',k''}c_{m',k'''}|\\
 &\lesssim\Big(\frac{\lambda}{2^j}\Big)^{\frac13}
 \Big(1+\Big(\frac{2^j}{\lambda}\Big)^{\frac13}|J|\Big)
 \frac{\lambda\sqrt{\delta_{j,l}}}{H}
 \sum_{\substack{(n,m)\in\mathcal P_H\\ n-m\in J}}|c_{n,k}|^2|c_{m,k'}|^2 .
\end{align*}

\medskip
\noindent\textbf{Step 5. Summation over $J$.}
Since $|J|\le\min\{L,\delta_{j,l}^{-\frac12}\}$ and
$\sqrt{\delta_{j,l}}\lesssim(\frac{2^j}{\lambda})^{\frac13}$, we have
\begin{align*}
 &(1+L\sqrt{\delta_{j,l}})
 \Big(1+\Big(\frac{2^j}{\lambda}\Big)^{\frac13}|J|\Big)\le 1+L\sqrt{\delta_{j,l}}+2L\Big(\frac{2^j}{\lambda}\Big)^{\frac13}
 \lesssim 1+L\Big(\frac{2^j}{\lambda}\Big)^{\frac13}.
\end{align*}
Since the intervals $J$ are disjoint, we have
\[
 \sum_J\sum_{\substack{(n,m)\in\mathcal P_H\\ n-m\in J}}
 |c_{n,k}|^2|c_{m,k'}|^2
 =\sum_{(n,m)\in\mathcal P_H}|c_{n,k}|^2|c_{m,k'}|^2.
\]
Combining \eqref{moment:time} and Step~4 with the preceding estimates,
we obtain
\begin{align*}
 \Big\|\sum_J G_J\Big\|_{L^2(dr\,d\tau)}^2
 &\quad\lesssim
 \Big(\frac{\lambda}{2^j}\Big)^{\frac13}
 \Big(1+L\Big(\frac{2^j}{\lambda}\Big)^{\frac13}\Big)
 \frac{\lambda\sqrt{\delta_{j,l}}}{H}\sum_{(n,m)\in\mathcal P_H}
 |c_{n,k}|^2|c_{m,k'}|^2\\
 &\quad=\frac{\lambda\sqrt{\delta_{j,l}}}{H}
 \Big[\Big(\frac{\lambda}{2^j}\Big)^{\frac13}+L\Big]
 \sum_{(n,m)\in\mathcal P_H}|c_{n,k}|^2|c_{m,k'}|^2 .
\end{align*}
This proves \eqref{pairK} and hence \eqref{rad4}.

\medskip
\noindent\textbf{Interpolation.}
For $d\geq3$, by H\"older's inequality, \eqref{rad2}, \eqref{rad4} and
\eqref{unified-sup} yield
\begin{align*}
 \|u\|_{L^{q_d}(dr\,d\tau)}^{3d+2}
 &\leq \|u\|_{L^2(dr\,d\tau)}^{3d-9}\|u\|_{L^4(dr\,d\tau)}^{10}
 \|u\|_{L^\infty(dr\,d\tau)}\\
 &\lesssim\Big(\frac{\lambda}{2^j}\Big)^2\|c\|_{\ell^2}^{3d+2}
 2^{j/2-l/4}\min\Big\{
 2^{j-l/2},
 \Big[2^j\Big(1+L\Big(\frac{2^j}{\lambda}\Big)^{1/3}\Big)\Big]^{1/2}
 \Big\}^{5/2}.
\end{align*}
which  proves \eqref{radq}.
\end{proof}

\subsection{Proof of Proposition \ref{lem:caps}}\label{sec:angular}
To prove Proposition~\ref{lem:caps}, we rescale each Whitney pair.
We next state the vector-valued bilinear oscillatory integral estimate, which the proof will postponed to the appendix.

Let $L\geq1$ and $\Lambda$ be a finite
index set. For $i=1,2$ and  each $n\in\Lambda$, we define 
\begin{equation}\label{Ti-1}
 T_{i,n}f_{i,n}(z)=\int_{\R^{d-2}}e^{iL\phi_{i,n}(z,\xi)}
        \mathfrak a_{i,n}(z,\xi) f_{i,n}(\xi)\,d\xi.
\end{equation}
Let $T_if_i=(T_{i,n}f_{i,n})_n$ be the vector-valued oscillatory integral operator and we define the norm by
\[
|T_i f_i(z)|=\Big(\sum_n |T_{i,n}f_{i,n}(z)|^2\Big)^{\frac12},\,\,
 \|f_i\|_{L^2(\ell^2)}^2=\sum_n\|f_{i,n}\|_{L^2(\R^{d-2})}^2 .
\]
Suppose that the amplitudes $\mathfrak{a}_{i,n}$ with $i=1,2$ are smooth, supported in   $B(0,\kappa)$ and $B(e_1,\kappa)$ respectively. Here $e_1=(1,0,\ldots,0)$ and $\kappa>0$ is sufficiently small. We assume that
\begin{equation}\label{phase-near-1}
 \Big\|\phi(x,s,\xi)
  -\Big(x\cdot\xi+\frac{s}{2}|\xi|^2\Big)\Big\|_{C^3}
 \leq\kappa,\qquad
 \frac12\leq c_{i,n}\leq 2 .
\end{equation}
The phases are real and all higher derivatives of the phases and all derivatives of the amplitudes are bounded uniformly.

Under the above assumptions on phase and amplitude functions, we have the following theorem. The proof will be given in Appendix. 
\begin{theorem}\label{lem:vector-1}
For any  $p>\frac{d+1}{d-1}$ we have
\begin{equation}\label{vec:bound}
 \Big\|
 \Big(\sum_n|T_{1,n}f_{1,n}|^2\Big)^{\frac12}
 \Big(\sum_m|T_{2,m}f_{2,m}|^2\Big)^{\frac12}
 \Big\|_{L^p(\R^{d-1})}
 \lesssim_p L^{-\frac{d-1}{p}}\|f_1\|_{L^2(\ell^2)}\|f_2\|_{L^2(\ell^2)}.
\end{equation}
\end{theorem}
\begin{proof}[Proof of Proposition~\ref{lem:caps}]
Fix $t$ and a Whitney pair $Q_1\sim Q_2$. Write
$\varrho=\varrho(Q_1,Q_2)$ and take $L=\lambda\varrho^2\geq1$.\vspace{2mm}
\noindent\textbf{Step 1. Rescaling of the Whitney pair.}
We cover the $x$-coordinate by the cubes
$x_{\boldsymbol{\mu}}+\varrho[-\frac12,\frac12)^{d-2}$,
where $x_{\boldsymbol{\mu}}=\varrho\boldsymbol{\mu}$ and
$\boldsymbol{\mu}\in\mathbb Z^{d-2}$. 
  We set
$
 x=x_{\boldsymbol{\mu}}+\varrho y$, $u=-\tan s$ and $\xi=\varrho\eta.$
 Under the new coordinate $u$, it follows from \eqref{sphere-phase} that 
\begin{equation}\label{new-coordinate}
\varphi=s+x\cdot\xi+\frac u2\big(|\xi|^2-(x\cdot\xi)^2\big)+O(|\xi|^3).\end{equation}
For $i=1,2$, let
\[
 (\mathbf1_{Q_i}g_{n,k})^\sharp(t,\eta)
 =\varrho^{\frac{d-2}{2}}\mathbf1_{Q_i}(\varrho\eta)g_{n,k}(t,\varrho\eta).
\]
Then the $L^2$ norm is preserved:
\begin{align*}
 \|(\mathbf1_{Q_i}g_{n,k})^\sharp(t,\cdot)\|_{L^2(\R^{d-2})}^2
 &=\varrho^{d-2}\int_{\varrho^{-1}Q_i}|g_{n,k}(t,\varrho\eta)|^2\,d\eta=\|\mathbf1_{Q_i}g_{n,k}(t,\cdot)\|_{L^2(\R^{d-2})}^2.
\end{align*}
With $s=-\arctan u$, it follows  that
\begin{equation}\label{rescaled}
\begin{aligned}
 \phi(y,u,\eta)
 &:=
 \frac{\varphi(x_{\boldsymbol{\mu}}+\varrho y,s,\varrho\eta)
       -s-\varrho x_{\boldsymbol{\mu}}\cdot\eta}{\varrho^2}
 y\cdot\eta+\frac u2\big(|\eta|^2-(x_{\boldsymbol{\mu}}\cdot\eta)^2\big)
 +O(\varrho).
\end{aligned}
\end{equation}
and hence $\phi_{i,n}:=c_{i,n}\phi$ with $c_{i,n}=\frac{\nu}{\lambda}$.
 Let $\psi\in C_c^\infty((-\frac32,\frac32))$ satisfy $0\leq\psi\leq1$ and $\psi\equiv1$ on $[-1,1]$. Set
\[
\zeta(y,u):=\psi(2u)\prod_{j=1}^{d-2}\psi(y_j).
\]
Then
\[
\operatorname{supp}\zeta
\subset\Big\{(y,u):|y|<2,\ |u|<\frac34\Big\},
\]
and
\[
\zeta(y,u)=1\quad\text{for}\quad
|y|\leq1,\quad |u|\leq\frac12.
\]
By taking the support of $a_{i,n}$ in the $s$-variable sufficiently small, we may assume that $|\tan s|\leq\frac12$. Then,
we have $\zeta(y,u)=1$ on the region under consideration.  
By multiplying the cut-off function $\zeta(y,u)$, we take
\begin{align*}
\mathfrak a_{i,n}(y,u,\eta)
&=\zeta(y,u)a_{i,n}
(x_{\boldsymbol{\mu}}+\varrho y,-\arctan u,t,\varrho\eta)\\
&=\zeta(y,u)a_n
(x_{\boldsymbol{\mu}}+\varrho y,-\arctan u,t,\varrho\eta)
\chi_i(\varrho\eta).
\end{align*}
Using the product rule, we have the derivative bound 
\[
|\partial_y^\alpha\partial_u^b\partial_\eta^\beta
\mathfrak a_{i,n}(y,u,\eta)|
\lesssim1.
\]
We next define the vector-valued function by
\begin{align*}
 f_{i,n}(\eta)
 &:=e^{i\nu\varrho x_{\boldsymbol{\mu}}\cdot\eta}
 (\mathbf1_{Q_i}g_{n,k})^\sharp(t,\eta)=\varrho^{\frac{d-2}{2}}
 e^{iL\frac{\nu}{\lambda}\boldsymbol{\mu}\cdot\eta}
 \mathbf1_{Q_i}(\varrho\eta)g_{n,k}(t,\varrho\eta).
\end{align*}
Putting these together, we have
\begin{align*}
&T_{i,n}^{\lambda,t}\big(\mathbf1_{Q_i}g_{n,k}(t,\cdot)\big)
(x_{\boldsymbol{\mu}}+\varrho y,s)\\
&=\lambda^{\frac{d-2}{2}}\varrho^{d-2}
\int_{\mathbb R^{d-2}}
e^{i\nu\varphi(x_{\boldsymbol{\mu}}+\varrho y,s,\varrho\eta)}
a_{i,n}(x_{\boldsymbol{\mu}}+\varrho y,s,t,\varrho\eta)
\mathbf1_{Q_i}(\varrho\eta)g_{n,k}(t,\varrho\eta)\,d\eta\\
&=(\lambda\varrho)^{\frac{d-2}{2}}e^{i\nu s}
\int_{\mathbb R^{d-2}}e^{iL\phi_{i,n}(y,u,\eta)}
\mathfrak a_{i,n}(y,u,\eta)f_{i,n}(\eta)\,d\eta\\
&=(\lambda\varrho)^{\frac{d-2}{2}}e^{i\nu s}
T_{i,n}f_{i,n}(y,u).
\end{align*}

Now, we verify the conditions of phase and amplitude functions needed in Theorem \ref{lem:vector-1}.
Fix $\kappa>0$, for nonadjacent pairs $\varrho\sim Ah$, so we may
take $A$ sufficiently large that $2C_dh/\varrho\leq C'_d/A\leq\kappa$. By the choice of
$\chi_i$ and the fact that $c_{Q_1}=0$, $c_{Q_2}=\varrho e_1$, we have
\begin{align*}
 \operatorname{supp}_\eta\mathfrak a_{1,n}
 &\subset\varrho^{-1}\operatorname{supp}\chi_1
 \subset B(0,2C_dh/\varrho)\subset B(0,\kappa),\\
 \operatorname{supp}_\eta\mathfrak a_{2,n}
 &\subset\varrho^{-1}\operatorname{supp}\chi_2
 \subset B(e_1,2C_dh/\varrho)\subset B(e_1,\kappa).
\end{align*}
By the choice of $c_0$, on $\mathcal I_{j,\lambda}$ we get
$\frac78\leq r_{n,k}\leq\nu/\lambda\leq2$.
Thanks to Taylor's formula, the remaind term in \eqref{rescaled} is $O(\varrho)$ under $C^3$ norm 
on $|y|<3$, $|u|<1$, $|\eta|<2$.
Therefore,
\begin{align*}
 \Big\|\phi-
 \Big(y\cdot\eta+\frac u2|\eta|^2\Big)\Big\|_{C^3}
 &\leq\big\|u(x_{\boldsymbol{\mu}}\cdot\eta)^2\big\|_{C^3}
     +C\varrho\leq C\big(|x_{\boldsymbol{\mu}}|^2+\varrho\big)\leq\kappa.
\end{align*}

For adjacent pairs at the last generation we have instead $L=1$ and
\[
 \operatorname{supp}_\eta\mathfrak a_{1,n}
 \cup\operatorname{supp}_\eta\mathfrak a_{2,n}\subset B(0,C'_dA).
\]
In both cases, Taylor's formula and the assumptions on $a_{i,n}$ give
\[
 |\partial_{y,u,\eta}^{\beta}\phi_{i,n}|
 +|\partial_{y,u,\eta}^{\beta}\mathfrak a_{i,n}|
 \lesssim1
\]
for every multi-index $\beta$.

\medskip
\noindent\textbf{Step 2. The estimate on a fixed spatial cube associated to $\boldsymbol{\mu}$.}
For $d\geq3$ and nonadjacent pairs, applying Theorem \ref{lem:vector-1}
with $c_{i,n}=\nu/\lambda$ and $p=\frac{q_d}{2}$ yields
\begin{equation}\label{caps:fixed-cube}
\begin{aligned}
 &\Big\||T_1f_1||T_2f_2|
 \Big\|_{L^{\frac{q_d}{2}}(dy\,du)}\lesssim L^{-\frac{2(d-1)}{q_d}}
 \prod_{i=1}^2\|f_i\|_{L^2(\ell^2)}.
\end{aligned}
\end{equation}
For adjacent pairs at the last generation, by Cauchy--Schwarz in $\eta$,
\begin{align*}
 |T_{i,n}f_{i,n}(y,u)|
 &\leq\Big(\int_{B(0,C'_dA)}|\mathfrak a_{i,n}(y,u,\eta)|^2\,d\eta\Big)^{\frac12}
       \|f_{i,n}\|_{L^2(\R^{d-2})}\\
 &\lesssim \mathbf1_{\operatorname{supp}\zeta}(y,u)\|f_{i,n}\|_{L^2(\R^{d-2})}.
\end{align*}
Consequently, we get
\begin{align*}
 \big\||T_1 f_1|\,|T_2 f_2|\big\|_{L^{\frac{q_d}{2}}(dy\,du)}
 &\lesssim|\operatorname{supp}\zeta|^{\frac2{q_d}}
 \prod_{i=1}^2\|f_i\|_{L^2(\ell^2)}
 \lesssim L^{-\frac{2(d-1)}{q_d}}\prod_{i=1}^2\|f_i\|_{L^2(\ell^2)}.
\end{align*}
Thus we have completed the proof of \eqref{caps:fixed-cube}. 

\medskip
\noindent\textbf{Step 3. A weighted estimate on each spatial cube.}
We now sum over the cubes centered at $x_{\boldsymbol{\mu}}$. By the Fourier inversion formula, we have
\begin{align*}
(\mathbf1_{Q_i}g_{n,k})^\sharp(t,\eta)
&=\frac1{(2\pi)^{d-2}}\int_{\mathbb R^{d-2}}
e^{i\eta\cdot v}
\widehat{(\mathbf1_{Q_i}g_{n,k})^\sharp}(t,v)\,dv\\
&=\frac1{(2\pi)^{d-2}}
\sum_{\ell\in\mathbb Z^{d-2}}
\int_{L(\ell+[-\frac12,\frac12)^{d-2})}
e^{i\eta\cdot v}
\widehat{(\mathbf1_{Q_i}g_{n,k})^\sharp}(t,v)\,dv\\
&=:\sum_{\ell\in\mathbb Z^{d-2}}
(\mathbf1_{Q_i}g_{n,k})^\sharp_\ell(t,\eta).
\end{align*}

By Plancherel's theorem,
\begin{align}\label{caps:plancherel}
\sum_{\ell\in\mathbb Z^{d-2}}
\|(\mathbf1_{Q_i}g_{n,k})^\sharp_\ell(t,\cdot)\|_{L^2(\mathbb R^{d-2})}^2
&=\frac1{(2\pi)^{d-2}}
\sum_{\ell\in\mathbb Z^{d-2}}
\int_{L(\ell+[-\frac12,\frac12)^{d-2})}
\big|\widehat{(\mathbf1_{Q_i}g_{n,k})^\sharp}(t,v)\big|^2\,dv\notag\\
&=\|(\mathbf1_{Q_i}g_{n,k})^\sharp(t,\cdot)\|_{L^2(\mathbb R^{d-2})}^2.
\end{align}
Since
\[
 \mathcal F_\eta\Big(e^{iL\frac{\nu}{\lambda}\boldsymbol{\mu}\cdot\eta}
 (\mathbf1_{Q_i}g_{n,k})^\sharp_\ell(t,\eta)\Big)(v)
 =\widehat{(\mathbf1_{Q_i}g_{n,k})^\sharp_\ell}
 \Big(t,v-L\frac{\nu}{\lambda}\boldsymbol{\mu}\Big),
\]
the Fourier supports for fixed $n$ and $\boldsymbol{\mu}$ lie in the
disjoint cubes $L(\ell+\frac{\nu}{\lambda}\boldsymbol{\mu}
+[-\frac12,\frac12)^{d-2})$ for different $\ell$. Write $f_{i,n}=f_{i,n}^{\mathrm{loc}}+f_{i,n}^{\mathrm{far}}$ in $L^2(\R^{d-2})$, where
\begin{align*}
 f_{i,n}^{\mathrm{loc}}(\eta)
 &=e^{iL\frac{\nu}{\lambda}\boldsymbol{\mu}\cdot\eta}
 \sum_{|\ell+\frac{\nu}{\lambda}\boldsymbol{\mu}|\leq C_0}
      (\mathbf1_{Q_i}g_{n,k})^\sharp_\ell(t,\eta),\\
 f_{i,n}^{\mathrm{far}}(\eta)
 &=e^{iL\frac{\nu}{\lambda}\boldsymbol{\mu}\cdot\eta}
 \sum_{|\ell+\frac{\nu}{\lambda}\boldsymbol{\mu}|> C_0}
      (\mathbf1_{Q_i}g_{n,k})^\sharp_\ell(t,\eta).
\end{align*}
By orthogonality,
\begin{align*}
 \|f_i^{\mathrm{loc}}\|_{L^2(\ell^2)}^2
 &=\sum_{n,k}\sum_{|\ell+\frac{\nu}{\lambda}\boldsymbol{\mu}|\leq C_0}
 \|(\mathbf1_{Q_i}g_{n,k})^\sharp_\ell(t,\cdot)\|_{L^2(\R^{d-2})}^2\lesssim\sum_{n,k}\sum_\ell
 \frac{\|(\mathbf1_{Q_i}g_{n,k})^\sharp_\ell(t,\cdot)\|_{L^2(\R^{d-2})}^2}
 {(1+|\ell+\frac{\nu}{\lambda}\boldsymbol{\mu}|)^d}.
\end{align*}
Applying \eqref{caps:fixed-cube} to $f_1^{\mathrm{loc}}$ and $f_2^{\mathrm{loc}}$,
we obtain
\begin{equation}\label{caps:local-product}
\begin{aligned}
 \big\||T_1 f_1^{\mathrm{loc}}|\,|T_2 f_2^{\mathrm{loc}}|
       \big\|_{L^{\frac{q_d}{2}}(dy\,du)}
 &\lesssim L^{-\frac{2(d-1)}{q_d}}
       \prod_{i=1}^2\|f_i^{\mathrm{loc}}\|_{L^2(\ell^2)}\\
 &\quad\lesssim L^{-\frac{2(d-1)}{q_d}}
 \prod_{i=1}^2\Big(\sum_{n,k}\sum_\ell
 \frac{\|(\mathbf1_{Q_i}g_{n,k})^\sharp_\ell(t,\cdot)\|_{L^2(\R^{d-2})}^2}
 {(1+|\ell+\frac{\nu}{\lambda}\boldsymbol{\mu}|)^d}\Big)^{\frac12}.
\end{aligned}
\end{equation}

Now we estimate the contributions including at least one $f_i^{\operatorname{far}}$.
Suppose that $|\ell+\frac{\nu}{\lambda}\boldsymbol{\mu}|>C_0$.
By the definition \eqref{Ti-1},
\begin{align*}
 &T_{i,n}\Big(e^{iL\frac{\nu}{\lambda}\boldsymbol{\mu}\cdot\eta}
      (\mathbf1_{Q_i}g_{n,k})^\sharp_\ell(t,\eta)\Big)(y,u)\\
 &\quad=\frac1{(2\pi)^{d-2}}
 \int_{L(\ell+[-\frac12,\frac12)^{d-2})}
 \widehat{(\mathbf1_{Q_i}g_{n,k})^\sharp_\ell}(t,v)
 \int_{\R^{d-2}} e^{i\Phi(\eta)}
 \mathfrak a_{i,n}(y,u,\eta)\,d\eta\,dv,
\end{align*}
where
\[
 \Phi(\eta)=L\phi_{i,n}(y,u,\eta)
 +\Big(v+L\frac{\nu}{\lambda}\boldsymbol{\mu}\Big)\cdot\eta.
\]
Recall that $
v\in L\big(\ell+\big[-\frac12,\frac12\big)^{d-2}\big),$ we have
 $|v-L\ell|\leq\frac{\sqrt{d-2}}2 L$. Then we obtain 
\begin{align*}
 |\nabla_\eta\Phi(\eta)|
 &\geq L\Big|\ell+\frac{\nu}{\lambda}\boldsymbol{\mu}\Big|
       -|v-L\ell|-L|\nabla_\eta\phi_{i,n}(y,u,\eta)|\\
 &\geq L\Big(\Big|\ell+\frac{\nu}{\lambda}\boldsymbol{\mu}\Big|
        -\frac{\sqrt{d-2}}2-C_{d,A}\Big)\gtrsim L\Big(1+\Big|\ell+\frac{\nu}{\lambda}\boldsymbol{\mu}\Big|\Big)
\end{align*}
on the support of the amplitude, provided $C_0$ is sufficiently large.
Moreover, for $|\beta|\geq2$,
\[
 |\partial_\eta^\beta\Phi(\eta)|
 =L|\partial_\eta^\beta\phi_{i,n}(y,u,\eta)|\lesssim_\beta L.
\]
It follows by the product rule that for every multi-index $\beta$,
\[
 \Big|\partial_\eta^\beta\Big(\frac{\nabla_\eta\Phi}{|\nabla_\eta\Phi|^2}\Big)\Big|
 \lesssim_\beta\Big[L\Big(1+\Big|\ell+\frac{\nu}{\lambda}\boldsymbol{\mu}\Big|\Big)\Big]^{-1}.
\]
Using
$\frac{\nabla_\eta\Phi}{i|\nabla_\eta\Phi|^2}\cdot\nabla_\eta e^{i\Phi}=e^{i\Phi}$
and integrating by parts $N$ times, we obtain
\begin{align*}
 \Big|\int_{\R^{d-2}}e^{i\Phi(\eta)}\mathfrak a_{i,n}(y,u,\eta)\,d\eta\Big|
 &\lesssim_N\Big[L\Big(1+\Big|\ell+\frac{\nu}{\lambda}\boldsymbol{\mu}\Big|\Big)\Big]^{-N}
 \sum_{|\beta|\leq N}\|\partial_\eta^\beta\mathfrak a_{i,n}(y,u,\cdot)\|_{L^1(\R^{d-2})}\\
 &\lesssim_N\Big[L\Big(1+\Big|\ell+\frac{\nu}{\lambda}\boldsymbol{\mu}\Big|\Big)\Big]^{-N}.
\end{align*}
By Cauchy--Schwarz in $v$ and Plancherel's theorem,
\begin{align*}
 &\Big|T_{i,n}\Big(e^{iL\frac{\nu}{\lambda}\boldsymbol{\mu}\cdot\eta}
      (\mathbf1_{Q_i}g_{n,k})^\sharp_\ell(t,\eta)\Big)(y,u)\Big|\\
 &\quad\lesssim_N
 \frac{L^{-N}}{(1+|\ell+\frac{\nu}{\lambda}\boldsymbol{\mu}|)^N}
 \int_{L(\ell+[-\frac12,\frac12)^{d-2})}
 |\widehat{(\mathbf1_{Q_i}g_{n,k})^\sharp_\ell}(t,v)|\,dv\\
 &\quad\lesssim_N
 \frac{L^{\frac{d-2}{2}-N}}{(1+|\ell+\frac{\nu}{\lambda}\boldsymbol{\mu}|)^N}
 \|(\mathbf1_{Q_i}g_{n,k})^\sharp_\ell(t,\cdot)\|_{L^2(\R^{d-2})}.
\end{align*}
Fix $M\geq\frac{2(d-1)}{q_d}$ and take $N>M+2d$. Since
\[
 \sup_{n,\boldsymbol{\mu}}\sum_{\ell\in\mathbb Z^{d-2}}
 \Big(1+\Big|\ell+\frac{\nu}{\lambda}\boldsymbol{\mu}\Big|\Big)^{-2N+d}
 \lesssim 1+\sum_{h\geq0}2^{h(d-2)}2^{-h(2N-d)}\lesssim_N1,
\]
Cauchy--Schwarz in $\ell$ gives
\begin{align*}
 |T_{i,n}f_{i,n}^{\mathrm{far}}(y,u)|^2
 &\lesssim_N L^{d-2-2N}
 \Big(\sum_\ell
 \frac{\|(\mathbf1_{Q_i}g_{n,k})^\sharp_\ell(t,\cdot)\|_{L^2(\R^{d-2})}}
 {(1+|\ell+\frac{\nu}{\lambda}\boldsymbol{\mu}|)^N}\Big)^2\\
 &\lesssim_M L^{-2M}\sum_\ell
 \frac{\|(\mathbf1_{Q_i}g_{n,k})^\sharp_\ell(t,\cdot)\|_{L^2(\R^{d-2})}^2}
 {(1+|\ell+\frac{\nu}{\lambda}\boldsymbol{\mu}|)^d}.
\end{align*}
For the localized part, Cauchy--Schwarz in $\eta$ gives
\[
 |T_{i,n}f_{i,n}^{\mathrm{loc}}(y,u)|
 \leq\|\mathfrak a_{i,n}(y,u,\cdot)\|_{L^2(\R^{d-2})}
 \|f_{i,n}^{\mathrm{loc}}\|_{L^2(\R^{d-2})}
 \lesssim\|f_{i,n}^{\mathrm{loc}}\|_{L^2(\R^{d-2})}.
\]
Summing the squares in $n$ and using Step~3, we conclude that
\begin{align*}
 &\|T_i f_i^{\mathrm{loc}}\|_{L^\infty_{y,u}(\ell^2)}
   +L^M\|T_i f_i^{\mathrm{far}}\|_{L^\infty_{y,u}(\ell^2)}\lesssim_M\Big(\sum_{n,k}\sum_\ell
 \frac{\|(\mathbf1_{Q_i}g_{n,k})^\sharp_\ell(t,\cdot)\|_{L^2(\R^{d-2})}^2}
 {(1+|\ell+\frac{\nu}{\lambda}\boldsymbol{\mu}|)^d}\Big)^{\frac12}.
\end{align*}
Hence, by the support condition on $\zeta$,
\begin{align*}
 &\big\||T_1 f_1^{\mathrm{loc}}|\,|T_2 f_2^{\mathrm{far}}|\big\|_{L^{\frac{q_d}{2}}(dy\,du)}
 +\big\||T_1 f_1^{\mathrm{far}}|\,|T_2 f_2^{\mathrm{loc}}|\big\|_{L^{\frac{q_d}{2}}(dy\,du)}\\
 &\quad+\big\||T_1 f_1^{\mathrm{far}}|\,|T_2 f_2^{\mathrm{far}}|\big\|_{L^{\frac{q_d}{2}}(dy\,du)}\\
 &\lesssim_M |\operatorname{supp}\zeta|^{\frac2{q_d}}(2L^{-M}+L^{-2M})
 \prod_{i=1}^2\Big(\sum_{n,k}\sum_\ell
 \frac{\|(\mathbf1_{Q_i}g_{n,k})^\sharp_\ell(t,\cdot)\|_{L^2(\R^{d-2})}^2}
 {(1+|\ell+\frac{\nu}{\lambda}\boldsymbol{\mu}|)^d}\Big)^{\frac12}\\
 &\lesssim L^{-\frac{2(d-1)}{q_d}}
 \prod_{i=1}^2\Big(\sum_{n,k}\sum_\ell
 \frac{\|(\mathbf1_{Q_i}g_{n,k})^\sharp_\ell(t,\cdot)\|_{L^2(\R^{d-2})}^2}
 {(1+|\ell+\frac{\nu}{\lambda}\boldsymbol{\mu}|)^d}\Big)^{\frac12}.
\end{align*}

\medskip
\noindent\textbf{Step 4. Summation over the spatial cubes.}
By the triangle inequality in $\ell^2$,
\[
 |T_i f_i(y,u)|\leq |T_i f_i^{\mathrm{loc}}(y,u)|
                     +|T_i f_i^{\mathrm{far}}(y,u)|.
\]
Combining the preceding estimates with \eqref{caps:local-product} and using
$dx\,ds=\varrho^{d-2}(1+u^2)^{-1}\,dy\,du$, we obtain
\begin{align*}
 &\Big\|\prod_{i=1}^2\Big(\sum_{n,k}
 \big|T_{i,n}^{\lambda,t}\big(\mathbf1_{Q_i}g_{n,k}(t,\cdot)\big)(x,s)\big|^2
 \Big)^{\frac12}\Big\|_{L^{\frac{q_d}{2}}(\{|x-x_{\boldsymbol{\mu}}|\leq\varrho/2\}\times\R)}\\
 &\quad\leq(\lambda\varrho)^{d-2}\varrho^{\frac{2(d-2)}{q_d}}
     \big\||T_1 f_1|\,|T_2 f_2|\big\|_{L^{\frac{q_d}{2}}(dy\,du)}\\
 &\quad\lesssim(\lambda\varrho)^{d-2}\varrho^{\frac{2(d-2)}{q_d}}
 L^{-\frac{2(d-1)}{q_d}}
 \prod_{i=1}^2\Big(\sum_{n,k}\sum_\ell
 \frac{\|(\mathbf1_{Q_i}g_{n,k})^\sharp_\ell(t,\cdot)\|_{L^2(\R^{d-2})}^2}
 {(1+|\ell+\frac{\nu}{\lambda}\boldsymbol{\mu}|)^d}\Big)^{\frac12}.
\end{align*}
For fixed $n$ and $\ell$, since $\nu/\lambda\geq\frac78$, we have
\[
 \#\Big\{\boldsymbol{\mu}\in\mathbb Z^{d-2}:
 \Big|\ell+\frac{\nu}{\lambda}\boldsymbol{\mu}\Big|\leq 2^h\Big\}
 \lesssim_d 2^{h(d-2)},\qquad h\geq0.
\]
Consequently,
\[
 \sup_{n,\ell}\sum_{\boldsymbol{\mu}\in\mathbb Z^{d-2}}
 \Big(1+\Big|\ell+\frac{\nu}{\lambda}\boldsymbol{\mu}\Big|\Big)^{-d}
 \lesssim 1+\sum_{h\geq0}2^{h(d-2)}2^{-hd}\lesssim1.
\]
It follows from Cauchy--Schwarz in $\boldsymbol{\mu}$ and \eqref{caps:plancherel}
 that
\begin{align*}
 &\sum_{\boldsymbol{\mu}}\prod_{i=1}^2\Big(\sum_{n,k}\sum_\ell
 \frac{\|(\mathbf1_{Q_i}g_{n,k})^\sharp_\ell(t,\cdot)\|_{L^2(\R^{d-2})}^2}
 {(1+|\ell+\frac{\nu}{\lambda}\boldsymbol{\mu}|)^d}\Big)^{\frac12}\\
 &\quad\leq \prod_{i=1}^2\Big(\sum_{n,k}\sum_\ell
 \|(\mathbf1_{Q_i}g_{n,k})^\sharp_\ell(t,\cdot)\|_{L^2(\R^{d-2})}^2
 \sum_{\boldsymbol{\mu}}\Big(1+\Big|\ell+\frac{\nu}{\lambda}\boldsymbol{\mu}\Big|\Big)^{-d}
 \Big)^{\frac12}\\
 &\quad\lesssim\prod_{i=1}^2
 \Big(\sum_{n,k}\|\mathbf1_{Q_i}g_{n,k}(t,\cdot)\|_{L^2(\R^{d-2})}^2\Big)^{\frac12}.
\end{align*}
Summing the estimates over the cubes, we obtain
\begin{align*}
 &\Big\|\prod_{i=1}^2\Big(\sum_{n,k}
 \big|T_{i,n}^{\lambda,t}\big(\mathbf1_{Q_i}g_{n,k}(t,\cdot)\big)(x,s)\big|^2
 \Big)^{\frac12}\Big\|_{L^{\frac{q_d}{2}}(dx\,ds)}\\
 &\quad\leq\sum_{\boldsymbol{\mu}}
 \Big\|\prod_{i=1}^2\Big(\sum_{n,k}
 \big|T_{i,n}^{\lambda,t}\big(\mathbf1_{Q_i}g_{n,k}(t,\cdot)\big)(x,s)\big|^2
 \Big)^{\frac12}\Big\|_{L^{\frac{q_d}{2}}(\{|x-x_{\boldsymbol{\mu}}|_\infty\leq\varrho/2\}\times\R)}\\
 &\quad\lesssim\lambda^{\frac{3(d-2)}{3d+2}}(\lambda\varrho^2)^{-\frac2{3d+2}}
 \prod_{i=1}^2\Big(\sum_{n,k}
 \|\mathbf1_{Q_i}g_{n,k}(t,\cdot)\|_{L^2(\R^{d-2})}^2\Big)^{\frac12}.
\end{align*}
This proves \eqref{bilinear}.
\end{proof}

\appendix
\section{A vector-valued bilinear oscillatory integral estimate }
\label{sec:common-phase}

Let $d\geq3$, $L\geq1$, $z=(x,s)\in\R^{d-2}\times\R$ and $\xi\in\R^{d-2}$.
For $i=1,2$ and $n$ in a finite index set, let
\begin{equation}\label{common:operator}
 T_{i,n}f_{i,n}(z)=\int_{\R^{d-2}}e^{iL\phi_{i,n}(z,\xi)}
 \mathfrak a_{i,n}(z,\xi)f_{i,n}(\xi)\,d\xi,\qquad
 \phi_{i,n}=c_{i,n}\phi,\qquad \tfrac12\leq c_{i,n}\leq2 .
\end{equation}
The two index sets may differ. Write $\vec T_i\vec f_i=(T_{i,n}f_{i,n})_n$,
$|\vec F(z)|=(\sum_n|F_n(z)|^2)^{1/2}$ and
$\|\vec F\|_{L^p_z\ell^2}=\|\,|\vec F|\,\|_{L^p_z}$. In particular,
$\|\vec f_i\|_{L^2_\xi\ell^2}^2=\sum_n\|f_{i,n}\|_{L^2_\xi}^2$.
The amplitudes are supported in a fixed bounded patch in $z$, with
$\operatorname{supp}_\xi\mathfrak a_{1,n}\subset B(0,\kappa)$ and
$\operatorname{supp}_\xi\mathfrak a_{2,m}\subset B(e_1,\kappa)$, where
$e_1=(1,0,\ldots,0)$. On fixed neighborhoods of these patches assume that
the phase function satisfies
\begin{equation}\label{common:phase}
 \Big\|\phi(x,s,\xi)-\Big(x\cdot\xi+\frac{s}{2}|\xi|^2\Big)\Big\|_{C^3}
 \leq\kappa
\end{equation}
for $\kappa>0$ sufficiently small. We also need that the higher derivatives of $\phi$ and all
derivatives of the amplitudes are uniformly bounded.

\begin{theorem}
      \label{common:theorem}
      For $p>p_0=\frac{d+1}{d-1}$ and $\vec f_i=(f_{i,n})_n$,
      \begin{equation}\label{common:vector}
      \Big\|\Big(\sum_n|T_{1,n}f_{1,n}|^2\Big)^{1/2}
            \Big(\sum_m|T_{2,m}f_{2,m}|^2\Big)^{1/2}\Big\|_{L^p_z}
      \lesssim_p L^{-\frac{d-1}{p}}
      \|\vec f_1\|_{L^2_\xi\ell^2}\|\vec f_2\|_{L^2_\xi\ell^2}.
      \end{equation}
\end{theorem}

\subsection{Localized bilinear estimates}
We denote the rescaled operator by $\vec T_i^L\vec f_i(z)=\big(T_{i,n}^L f_{i,n}(z)\big)_n=\vec T_i\vec f_i(z/L)$ where
\begin{align*}
 T_{i,n}^L f_{i,n}(z)
 &=\int_{\R^{d-2}}e^{i\phi^L_{i,n}(z,\xi)}
       \mathfrak a^L_{i,n}(z,\xi)f_{i,n}(\xi)\,d\xi,
\end{align*}
and 
\begin{align*}
	 \phi^L(z,\xi)&=L\phi(z/L,\xi),\quad
 \phi^L_{i,n}=c_{i,n}\phi^L,\quad
 \mathfrak a^L_{i,n}(z,\xi)=\mathfrak a_{i,n}(z/L,\xi).
\end{align*}
By the change of variables $w=z/L$, \eqref{common:vector} is equivalent to
\begin{equation}\label{rescale-target}
 \big\|\,|\vec T_1^L\vec f_1|\,|\vec T_2^L\vec f_2|\,\big\|_{L^p_z}
 \lesssim_p\prod_{i=1}^2\|\vec f_i\|_{L^2_\xi\ell^2}.
\end{equation}
Write $G(z,\xi)=\nabla_\xi\phi^L(z,\xi)$. For $z=(x,s)$ and $w=(x',s')$
in the rescaled region, integration along the segment from $w$ to $z$
in \eqref{common:phase} gives
\begin{equation}\label{G-diff}
 \begin{aligned}
 G(z,\xi)-G(w,\xi)&=x-x'+(s-s')\xi+O(\kappa|z-w|),\\
 \partial_\xi G(z,\xi)-\partial_\xi G(w,\xi)&=(s-s')I+O(\kappa|z-w|).
 \end{aligned}
\end{equation}
For each $\xi$ in the frequency patch and $v\in\R^{d-2}$, define the curve
\[
 \gamma_{\xi,v}^L:=\{(x,s):G(x,s,\xi)=v\}.
\]
Since $\partial_xG=I+O(\kappa)$, the implicit function theorem and
\eqref{G-diff} allow us to parametrize this curve, wherever it lies in
the rescaled patch, by $\gamma_{\xi,v}^L(s)=(x_{\xi,v}^L(s),s)$, where
\begin{equation}\label{central-curve}
 G(x_{\xi,v}^L(s),s,\xi)=v,\mbox{ and }
 \frac{d}{ds}x_{\xi,v}^L(s)
 =-(\partial_xG)^{-1}\partial_sG=-\xi+O(\kappa).
\end{equation}

\begin{lemma}
For $i=1,2$ we have
\begin{equation}\label{fixed-s}
 \sup_s\big(\|\vec T_i^L\vec f_i(\cdot,s)\|_{L^2_x\ell^2}
 +\|\vec T_i^L\vec f_i\|_{L^\infty_x\ell^2}\big)
 \lesssim\|\vec f_i\|_{L^2_\xi\ell^2}.
\end{equation}
\end{lemma}

\begin{proof}
We begin with the  $L^2_x\ell^2$ bound. Fixing $s,n$ and consider
$T_{i,n}^L(s)f_{i,n}(x):=T_{i,n}^Lf_{i,n}(x,s)$,
the kernel of $T_{i,n}^L(s)T_{i,n}^L(s)^*$ is given by
\begin{align*}
 K_{i,n}^L(x,x';s)
 &=\int_{\R^{d-2}}
 e^{\mathrm i(\phi_{i,n}^L(x,s,\xi)-\phi_{i,n}^L(x',s,\xi))}
 \mathfrak a_{i,n}^L(x,s,\xi)
 \overline{\mathfrak a_{i,n}^L(x',s,\xi)}\,d\xi.
\end{align*}
By \eqref{G-diff} with $s'=s$, we have
\begin{align*}
 &\nabla_\xi\big(\phi_{i,n}^L(x,s,\xi)
 -\phi_{i,n}^L(x',s,\xi)\big)
 =c_{i,n}(x-x')+O(\kappa|x-x'|).
\end{align*}
Since $\frac12\leq c_{i,n}\leq2$, taking $\kappa$ sufficiently
small, we obtain
\[
 \big|\nabla_\xi\big(\phi_{i,n}^L(x,s,\xi)
 -\phi_{i,n}^L(x',s,\xi)\big)\big|\sim|x-x'|.
\]
Moreover, by the uniform bounds for the mixed derivatives of
the phase, for every multi-index $\beta$ we have
\begin{align*}
 &\big|\partial_\xi^\beta
 \big(G(x,s,\xi)-G(x',s,\xi)\big)\big|
 =\Big|\int_0^1
 (x-x')\cdot\nabla_x\partial_\xi^\beta G
 \big(x'+t(x-x'),s,\xi\big)\,dt\Big|
 \lesssim_\beta|x-x'|.
\end{align*}
Consequently, for $x\neq x'$,
\[
 \Big|\partial_\xi^\beta\Big(
 \frac{G(x,s,\xi)-G(x',s,\xi)}
 {|G(x,s,\xi)-G(x',s,\xi)|^2}\Big)\Big|
 \lesssim_\beta |x-x'|^{-1}.
\]
For $|x-x'|\geq1$, integrating by parts $N$ times in $\xi$
with the operator
\[
 \frac{G(x,s,\xi)-G(x',s,\xi)}
 {\mathrm i c_{i,n}|G(x,s,\xi)-G(x',s,\xi)|^2}
 \cdot\nabla_\xi
\]
and using the uniform bounds for the derivatives of the
amplitudes, we obtain
\[
 |K_{i,n}^L(x,x';s)|\lesssim_N |x-x'|^{-N}.
\]
For $|x-x'|\leq1$, we estimate the integral directly.
Thus, for every $N\geq0$,
\[
 |K_{i,n}^L(x,x';s)|\lesssim_N(1+|x-x'|)^{-N}.
\]
Taking $N>d-2$, we have
\[
 \sup_x\int_{\R^{d-2}}|K_{i,n}^L(x,x';s)|\,dx'
 +\sup_{x'}\int_{\R^{d-2}}|K_{i,n}^L(x,x';s)|\,dx
 \lesssim1.
\]
It follows from Schur's test that
\[
 \|T_{i,n}^L(s)\|_{L^2_\xi\to L^2_x}^2
 =\|T_{i,n}^L(s)T_{i,n}^L(s)^*\|_{L^2_x\to L^2_x}
 \lesssim1.
\]
Since the above estimate is uniform in $s$ and $n$, we obtain
\begin{align*}
 \sup_s\|\vec T_i^L\vec f_i(\cdot,s)\|_{L^2_x\ell^2}^2
 =\sup_s\sum_n
 \|T_{i,n}^L(s)f_{i,n}\|_{L^2_x}^2\lesssim\sum_n\|f_{i,n}\|_{L^2_\xi}^2
 =\|\vec f_i\|_{L^2_\xi\ell^2}^2.
\end{align*}

	For the second bound, Cauchy--Schwarz gives
\[
 \sup_z\sum_n|T_{i,n}^L f_{i,n}(z)|^2
 \leq\sum_n\sup_z\|\mathfrak a^L_{i,n}(z,\cdot)\|_2^2\|f_{i,n}\|_2^2
 \lesssim\|\vec f_i\|_{L^2_\xi\ell^2}^2.\qedhere
\]
\end{proof}

By the standard epsilon-removal lemmas, it suffices to prove the following proposition.

\begin{proposition}
  \label{prop:local-vector}
  For any $\varepsilon>0$, $1\leq R\leq L$ and any cube $Q_R$ of side length $R$, we have
  \begin{equation}\label{vec:local}
  \big\|\,|\vec{T}_1^L\vec{f}_1|\,|\vec{T}_2^L\vec{f}_2|\,\big\|_{L^{p_0}(Q_R)}
  \lesssim_\varepsilon R^\varepsilon\|\vec{f}_1\|_{L^2_\xi\ell^2}\|\vec{f}_2\|_{L^2_\xi\ell^2}.
  \end{equation}
\end{proposition}

Following \cite{Tao}, this proposition follows from the following induction.

\begin{proposition}
  \label{prop:inductive}
  Let $a>0$ and suppose that
  \begin{equation}\label{induct}
  \big\|\,|\vec{T}_1^L\vec{f}_1|\,|\vec{T}_2^L\vec{f}_2|\,\big\|_{L^{p_0}(Q_R)}
  \lesssim_a R^a \|\vec{f}_1\|_{L^2_\xi\ell^2}\|\vec{f}_2\|_{L^2_\xi\ell^2}
  \end{equation}
  holds uniformly for all admissible families of operators, $1\leq R\leq L$,
  and all cubes $Q_R$ of side length $R$.
  Then there is a constant $C_d$, independent of $a$ and $\delta$, such that
  for every $0<\delta<\frac1{100}$ we have
  \begin{equation}\label{improve-a}
  \big\|\,|\vec{T}_1^L\vec{f}_1|\,|\vec{T}_2^L\vec{f}_2|\,\big\|_{L^{p_0}(Q_R)}
  \lesssim_{a,\delta}
  \big(R^{(1-\delta)a}+R^{C_d\delta}\big) \|\vec{f}_1\|_{L^2_\xi\ell^2}\|\vec{f}_2\|_{L^2_\xi\ell^2}.
  \end{equation}
\end{proposition}

\begin{proof}[Proof of Proposition~\ref{prop:local-vector} assuming Proposition~\ref{prop:inductive}]
The $L^\infty_z\ell^2$ bound in \eqref{fixed-s} gives \eqref{induct}
with $a=(d-1)/p_0$ since $|Q_R|=R^{d-1}$.
Let $a_*=\inf\{a>0:\eqref{induct}\text{ holds}\}$.
 By \eqref{improve-a},
letting $a\downarrow a_*$ gives $a_*\leq\max\{(1-\delta)a_*,C_d\delta\}$. If $a_*>0$, take $0<\delta<\min\{1/100,a_*/C_d\}$ to obtain a
contradiction. Thus $a_*=0$, which proves \eqref{vec:local}.
\end{proof}

\subsection{The wave packet decomposition}
Without loss of generality, we may assume that $\phi^L(0,\xi)=0$ and take
$R^{-1/2}\ll\kappa$. As in \cite[Lemma~4.1]{Tao}, we use cubes $\theta$
of side $R^{-1/2}$ centered on $R^{-1/2}\mathbb Z^{d-2}$. In family $i$, write $T=(\theta,v_T)\in\mathbb T_i$, $\xi_T=\operatorname{center}(\theta)$ and $v_T\in R^{1/2}\mathbb Z^{d-2}$.
The central curve associated with each tube $T$ is
$\gamma_T^L:=\gamma_{\xi_T,v_T}^L$. 

\begin{lemma}[Wave packet decomposition]\label{lem:packet}
For each $i,n$, there exist functions $f_{T,n}$ supported in
$2\theta$ and coefficients $b_{T,n}$ such that
\begin{equation}\label{wp-exp}
 f_{i,n}=\sum_{T\in\mathbb T_i}b_{T,n}f_{T,n},\quad
 \sum_{T\in\mathbb T_i}|b_{T,n}|^2=\|f_{i,n}\|_2^2.
\end{equation}
Setting $\psi_{T,n}=T_{i,n}^L f_{T,n}$, we obtain
\[
 T_{i,n}^L f_{i,n}
 =\sum_{T\in\mathbb T_i}b_{T,n}\psi_{T,n}.
\]
For arbitrary finitely supported coefficients $\vec b_T=(b_{T,n})_n$
and $\mathbb U_i\subseteq\mathbb T_i$ we have
\begin{equation}\label{wp-parseval}
 \sum_n\Big\|\sum_{T\in\mathbb U_i} b_{T,n}f_{T,n}\Big\|_2^2
 \leq \sum_{T\in\mathbb U_i}|\vec b_T|^2,\mbox{ and }
 |\vec b_T|^2:=\sum_n|b_{T,n}|^2.
\end{equation}

For $z\in 2Q_R$, every multi-index $\alpha$ and every $N\geq0$,
\begin{equation}\label{wp-decay}
 \big|\partial_z^\alpha(e^{-ic_{i,n}\phi^L(z,\xi_T)}\psi_{T,n}(z))\big|
 \lesssim_{\alpha,N}R^{-\frac{d-2}{4}-\frac{|\alpha|}2}
 \Big(1+\frac{|G(z,\xi_T)-v_T|}{R^{1/2}}\Big)^{-N}.
\end{equation}
\end{lemma}



For $\mathbb U_i\subseteq\mathbb T_i$, we set
\[
 \vec F_i(\mathbb U_i):=\Big(\sum_{T\in\mathbb U_i}b_{T,n}\psi_{T,n}\Big)_n.
\]
By \eqref{fixed-s} and \eqref{wp-parseval},
\begin{equation}\label{wp-subset}
 \sup_s\|\vec F_i(\mathbb U_i)(\cdot,s)\|_{L^2_x\ell^2}
 +\|\vec F_i(\mathbb U_i)\|_{L^\infty_z\ell^2}
 \lesssim\Big(\sum_{T\in\mathbb U_i}|\vec b_T|^2\Big)^{1/2}.
\end{equation}
Following Tao \cite{Tao}, we can reduce 
Proposition \ref{prop:inductive} to the following proposition. Indeed, applying \eqref{packet-improve} to finite partial sums in \eqref{wp-exp}
and passing to the limit by \eqref{wp-subset} proves
Proposition~\ref{prop:inductive}.
\begin{proposition}\label{prop:packet-inductive}
Assume \eqref{induct} for some $a>0$. Let $\mathbb T_i$ be finite
subcollections of the packets above with arbitrary coefficients $\vec b_T$.
For $0<\delta<1/100$ we have
\begin{equation}\label{packet-improve}
 \Big\|\prod_{i=1}^2|\vec F_i(\mathbb T_i)|\Big\|_{L^{p_0}(Q_R)}
 \lesssim_{a,\delta}\big(R^{(1-\delta)a}+R^{C_d\delta}\big)
 \prod_{i=1}^2\Big(\sum_{T\in\mathbb T_i}|\vec b_T|^2\Big)^{\frac12}.
\end{equation}
\end{proposition}

\subsection{Bilinear incidences}
Let $\mathbb T_1$ and $\mathbb T_2$ be the finite families of tubes
in Proposition~\ref{prop:packet-inductive}.
Fix $0<\delta<1/100$. We may cover $Q_R$ by about $O(R^{C\delta})$ finitely overlapping spacetime balls $B$ of radius $R^{1-\delta}$ and let $\mathbb{B}$ denote the
collection of such balls. To continue the argument we must decompose $B$ into much smaller balls to fully exploit the spatial localization of the tubes $T$. Specifically, we cover $Q_R$ by a finitely overlapping collection $\mathbb{Q}$ of balls of radius $\sqrt{R}$. We write $\mathbb Q=\bigsqcup_{B\in\mathbb B}\mathbb Q_B$
and $z_Q=(x_Q,s_Q)$ for the center of $Q$. For a subfamily $\mathbb U_i\subseteq\mathbb T_i$
define
\begin{equation}\label{thick-tube}
 R^\delta T=\{z\in Q_R:|G(z,\xi_T)-v_T|\leq 4\sqrt d\, R^{1/2+\delta}\},
\end{equation}
and 
\begin{equation*}
 \mathbb U_i[Q]=\{T\in\mathbb U_i:z_Q\in R^\delta T\}.
\end{equation*}
For fixed $n,m$, the frequency of the product $\psi_{T,n}\psi_{S,m}$
at $z_Q$ is
\begin{equation}\label{freq-sum}
 \zeta_{T,S}(z_Q)=c_{1,n}\nabla_z\phi^L(z_Q,\xi_T)
                 +c_{2,m}\nabla_z\phi^L(z_Q,\xi_S).
\end{equation}
We then define the weighted bilinear incidences by
\begin{equation}
      \label{bi-def}
      \mathcal{BI}_Q(\mathbb U_1,\mathbb U_2)
      =\sum_{n,m}\!
      \sum_{\substack{(T,S),(T',S')\in\mathbb U_1[Q]\times\mathbb U_2[Q]\\
      |\zeta_{T,S}(z_Q)-\zeta_{T',S'}(z_Q)|\leq R^{-1/2}}}
      |b_{T,n}b_{S,m}b_{T',n}b_{S',m}|.
\end{equation}
For $T=T'$ and $S=S'$, the contribution of the diagonal
terms is given by
\[
 \sum_{T\in\mathbb U_1[Q]}\sum_{S\in\mathbb U_2[Q]}
 |\vec b_T|^2|\vec b_S|^2
 =\Big(\sum_{T\in\mathbb U_1[Q]}|\vec b_T|^2\Big)
 \Big(\sum_{S\in\mathbb U_2[Q]}|\vec b_S|^2\Big).
\]
After excluding tubes related to $B$, the sum over $Q\in\mathbb Q_B$
is bounded by the product of the two total masses up to $R^{C_d\delta}$.

\begin{lemma}\label{lem:incidences}
There is a relation $\sim$ between $\mathbb T_1$ and $\mathbb B$ such that,
with $\mathbb T_i^{\nsim}[B]=\{T\in\mathbb T_i:T\nsim B\}$,
\begin{align}
 \sup_{B\in\mathbb B}\sum_{Q\in\mathbb Q_B}
 \mathcal{BI}_Q(\mathbb T_1^{\nsim}[B],\mathbb T_2)
 &\lesssim R^{C_d\delta}
 \prod_{i=1}^2\Big(\sum_{T\in\mathbb T_i}|\vec b_T|^2\Big),\label{bi-bound}\\
 \bigl|\{B\in\mathbb B:T\sim B\}\bigr|&\lesssim_d1,\,\,T\in\mathbb T_1.\label{few-B}
\end{align}
\end{lemma}

\begin{proof}
      We define a measure $\mu_2$ on $\mathbb Q$ by
      \begin{equation}\label{mu-q}
      \mu_2(Q)=\sum_{S\in\mathbb T_2[Q]}|\vec b_S|^2.
      \end{equation}
      Set $\mathbb Q[T]=\{Q\in\mathbb Q:z_Q\in R^\delta T\}$. For $T\in\mathbb T_1$ choose $B(T)\in\mathbb B$ such that
      \[
      \mu_2(\mathbb Q_B\cap\mathbb Q[T])
      \leq\mu_2(\mathbb Q_{B(T)}\cap\mathbb Q[T])\quad\forall B\in\mathbb B.
      \]
      We write $T\sim B$ if $B\subset 10B(T)$. This definition immediately implies \eqref{few-B}.

      \bigskip

Fix $B\in\mathbb B$ and let $\mathbb U_1=\mathbb T_1^{\nsim}[B]$. To deduce \eqref{bi-bound}, we recall from \eqref{bi-def} that
\[
\mathcal{BI}_Q(\mathbb T_1^{\nsim}[B],\mathbb T_2)
=\sum_{n,m}
\sum_{\substack{
(T,S),(T',S')\in\mathbb U_1[Q]\times\mathbb T_2[Q]\\
|\zeta_{T,S}(z_Q)-\zeta_{T',S'}(z_Q)|\leq R^{-1/2}
}}
|b_{T,n}b_{S,m}b_{T',n}b_{S',m}|.
\]
In order to simplify the notations, we write
\[
\begin{aligned}
      \mathcal I
      &=\mathbb U_1[Q]\times\mathbb T_2[Q],\quad a_{T,S}=|b_{T,n}b_{S,m}|,\quad M_T=\mu_2(\mathbb Q[T]),\\
      \Omega
      &=
      \left\{
      (T,S,T',S')\in\mathcal I^2:
      |\zeta_{T,S}(z_Q)-\zeta_{T',S'}(z_Q)|
      \leq R^{-1/2}
      \right\}.
\end{aligned}
\]
Then $\mathcal{BI}_Q(\mathbb T_1^{\nsim}[B],\mathbb T_2)=\sum\limits_{\Omega}a_{T,S}a_{T',S'}$. Note that $M_T=\mu_2(\mathbb Q[T])\geq|\vec b_S|^2>0$
for every $T$. Apply Cauchy--Schwarz to obtain
\[
\begin{aligned}
\sum_{\Omega}a_{T,S}a_{T',S'}
&=
\sum_{\Omega}
\left(a_{T,S}\sqrt{\frac{M_{T'}}{M_T}}\right)
\left(a_{T',S'}\sqrt{\frac{M_T}{M_{T'}}}\right)\\
&\leq
\underbrace{
\left(
\sum_{\Omega}
a_{T,S}^2\frac{M_{T'}}{M_T}
\right)^{1/2}
}_{\mathrm{I}}
\underbrace{
\left(
\sum_{\Omega}
a_{T',S'}^2\frac{M_T}{M_{T'}}
\right)^{1/2}
}_{\mathrm{II}}.
\end{aligned}
\]
By symmetry, we have $I=II$, whence
\begin{equation}
      \label{eq:symmetry}
      \sum_{\Omega}a_{T,S}a_{T',S'}\leq
      \sum_{\Omega}
      \frac{a_{T,S}^2}{M_T}M_{T'}.
\end{equation}
For fixed $Q\in\mathbb Q_B$ and $\zeta\in\R^{d-1}$, we define 
\[
 \mathcal P(\zeta)=
 \{(T,S)\in\mathbb U_1[Q]\times\mathbb T_2[Q]:
        |\zeta_{T,S}(z_Q)-\zeta|\leq R^{-1/2}\}.
\]
Then \eqref{eq:symmetry} implies that
\begin{equation}\label{weighted-cs}
\begin{aligned}
 \mathcal{BI}_Q(\mathbb T_1^{\nsim}[B],\mathbb T_2)
 &\leq\sum_{n,m}
 \sum_{(T,S)\in\mathbb U_1[Q]\times\mathbb T_2[Q]}
 \frac{|b_{T,n}b_{S,m}|^2}{\mu_2(\mathbb Q[T])}
 \sum_{(T',S')\in\mathcal P(\zeta_{T,S}(z_Q))}\mu_2(\mathbb Q[T']).
\end{aligned}
\end{equation}

\bigskip

Next we estimate the sum $\sum \mu_2(\mathbb Q[T])$. If $T\in\mathbb T_1^{\nsim}[B]$ and $Q\in\mathbb Q_B$, then\footnote{Indeed, since $B\not\subset 10B(T)$, we have
$\operatorname{dist}(B,B(T))\geq \tfrac74 R^{1-\delta}$.
Thus $B(z_Q,R^{1-\delta})$ misses $B(T)$. By maximality, the mass inside $B(z_Q,R^{1-\delta})$ is bounded by a constant times the mass in $B(T)$, which occurs in the sum on the right of \eqref{distant}.
}
\begin{equation}\label{distant}
 \mu_2(\mathbb Q[T])
 \lesssim_d\sum_{\substack{Q'\in\mathbb Q[T]\\|z_{Q'}-z_Q|\geq R^{1-\delta}}}
 \mu_2(Q').
\end{equation}
For $S_0\in\mathbb T_2$, let 
\[
 A(S_0)=\bigl|\{(T,S,Q'):(T,S)\in\mathcal P(\zeta),\ Q'\in\mathbb Q[T],\
 z_{Q'}\in R^\delta S_0,\ |z_{Q'}-z_Q|\geq R^{1-\delta}\}\bigr|.
\]
By \eqref{mu-q} and \eqref{distant},
\begin{equation}\label{double-incidence}
 \sum_{(T,S)\in\mathcal P(\zeta)}\mu_2(\mathbb Q[T])
 \lesssim_d\sum_{S_0\in\mathbb T_2}|\vec b_{S_0}|^2 A(S_0).
\end{equation}
We shall claim that
\begin{equation}\label{crossing}
 A(S_0)\lesssim R^{C_d\delta}
\end{equation}
for each $S_0$, as in \cite[Lemma~8.1]{Tao}. Given two triples $(T_1,S_1,Q_1),(T_2,S_2,Q_2)\in A(S_0)$, we note that they satisfy the following three conditions.
\begin{enumerate}
 \item\label{cond:common-Q} Both pairs of thickened tubes pass through the center of the cube $Q$.
 \[
  z_Q\in R^\delta T_i\cap R^\delta S_i,\qquad i=1,2.
 \]
 \item\label{cond:matching} $\big|\zeta_{T_1,S_1}(z_Q)-\zeta_{T_2,S_2}(z_Q)\big|\leq 2R^{-1/2}$.
 \item\label{cond:far-S} Far from $Q$, both $R^\delta T_1$ and $R^\delta T_2$ intersect the same tube $R^\delta S_0$.
 \[
  z_{Q_i}\in R^\delta T_i\cap R^\delta S_0,\,\,
  |z_{Q_i}-z_Q|\geq R^{1-\delta},\,\, i=1,2.
 \]
\end{enumerate}

 \begin{figure}[H]
  \centering
  \resizebox{\linewidth}{!}{\input{central-curve.tex}}
  \caption{The cube centers need only lie in the intersections of the shaded tubes.
  The arrow shows the spatial displacement from $\gamma_{\xi,v}^L(s)$ to $w=(x,s)$.}
  \label{fig:central-curve}
 \end{figure}
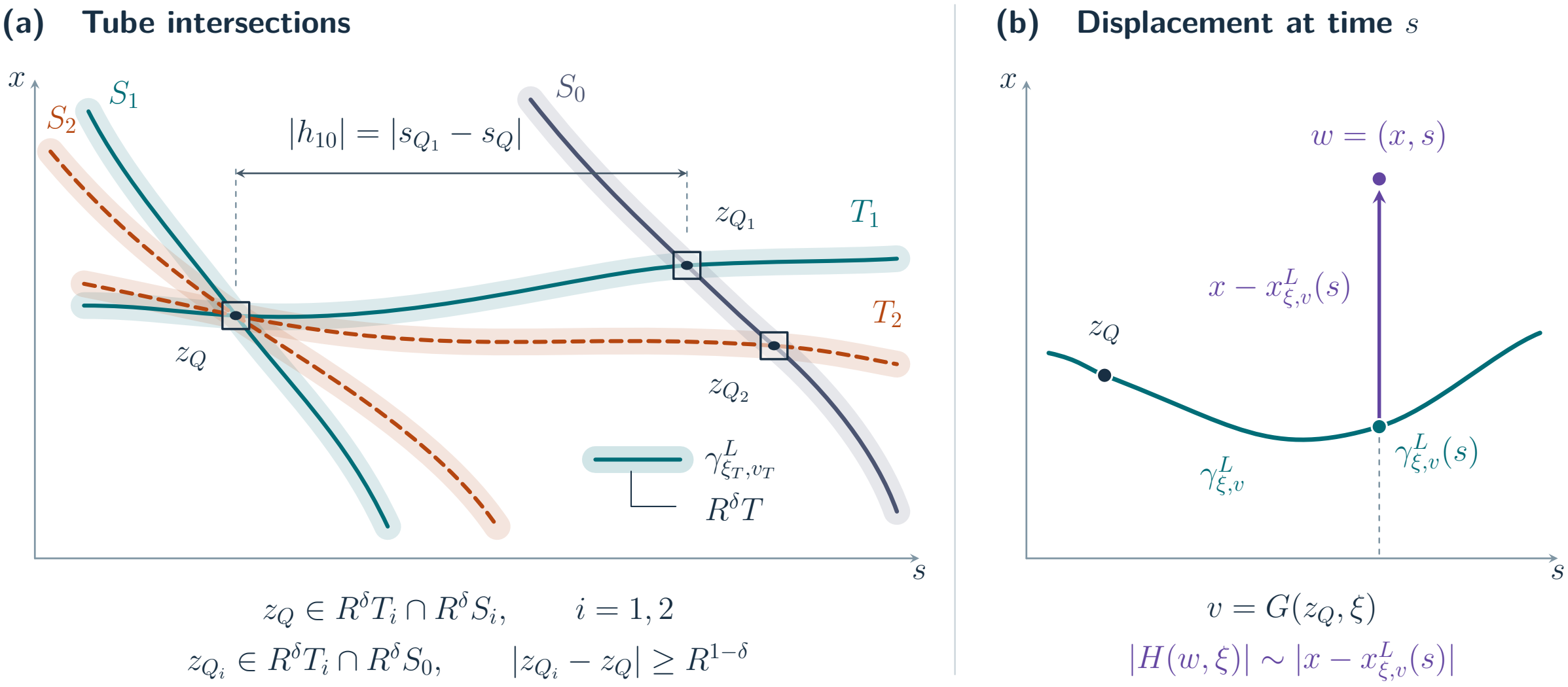

We first determine the distance between $Q_1$ and $Q_2$. To this end, we write $h_{10}=s_{Q_1}-s_Q, h_{20}=s_{Q_2}-s_Q$ and $h_{12}=s_{Q_1}-s_{Q_2}$. By condition~\eqref{cond:far-S}, both $z_{Q_1}$ and $z_{Q_2}$ lie in
 $R^\delta S_0$. Hence $|G(z_{Q_i},\xi_{S_0})-v_{S_0}|\lesssim R^{1/2+\delta}$
 for $i=1,2$. Subtracting and applying the first identity in \eqref{G-diff} gives
 \[
  |x_{Q_1}-x_{Q_2}+h_{12}\xi_{S_0}|
  \lesssim R^{1/2+\delta}+\kappa|z_{Q_1}-z_{Q_2}|.
 \]
 Since $|\xi_{S_0}|\lesssim 1$, we can absorb the last term to obtain
 \[
  |z_{Q_1}-z_{Q_2}|\lesssim |h_{12}|+R^{1/2+\delta}.
 \]
 Similarly, we have
 \begin{align*}
  |z_{Q_1}-z_Q|&\lesssim |h_{10}|+R^{1/2+\delta}\\
  |z_{Q_2}-z_Q|&\lesssim |h_{20}|+R^{1/2+\delta}.    
 \end{align*}

Next we estimate the angular between $T_1$ and $T_2$. To compare the two tubes through $Q$, put $H(w,\xi)=G(w,\xi)-G(z_Q,\xi)$.
By conditions~\eqref{cond:common-Q} and~\eqref{cond:far-S},
$z_Q,z_{Q_i}\in R^\delta T_i$ for $i=1,2$, so
\[
 |H(z_{Q_1},\xi_{T_1})|+|H(z_{Q_2},\xi_{T_2})|\lesssim R^{1/2+\delta}.
\]
The bound for $|z_{Q_1}-z_Q|$ above and condition~\eqref{cond:far-S} give
\begin{equation}\label{separation}
 |h_{10}|\sim |z_{Q_1}-z_Q|\geq R^{1-\delta}.
\end{equation}
Thus \eqref{G-diff} gives
$\partial_\xi H(z_{Q_1},\xi)=h_{10}I+O(\kappa|h_{10}|)$ uniformly on the first cap.
Integrating along the segment from $\xi_{T_2}$ to $\xi_{T_1}$ gives
\begin{equation}\label{eq:H-diff1}
 H(z_{Q_1},\xi_{T_1})-H(z_{Q_1},\xi_{T_2})
 =h_{10}(\xi_{T_1}-\xi_{T_2})
 +O\big(\kappa|h_{10}||\xi_{T_1}-\xi_{T_2}|\big).
\end{equation}
Without loss of generality, assume
that the first and second caps are centered at $0$ and $e_1$, respectively.
By \eqref{G-diff} and the bounds along $S_0$ above,
\begin{align}\label{eq:H-diff}
 H(z_{Q_1},\xi_{T_2})-H(z_{Q_2},\xi_{T_2})
 &=x_{Q_1}-x_{Q_2}+h_{12}\xi_{T_2}+O(\kappa|z_{Q_1}-z_{Q_2}|)\notag\\
 &=h_{12}(\xi_{T_2}-\xi_{S_0})+O(R^{1/2+\delta}+\kappa|h_{12}|)\notag\\
 &=-h_{12}e_1+O(R^{1/2+\delta}+\kappa|h_{12}|),
\end{align}
since $\xi_{T_2}=O(\kappa)$ and $\xi_{S_0}=e_1+O(\kappa)$.
Adding \eqref{eq:H-diff1} and \eqref{eq:H-diff} together, we have 
\begin{equation}\label{cross-diff}
 \big|h_{10}(\xi_{T_1}-\xi_{T_2})-h_{12}e_1\big|
 \lesssim R^{1/2+\delta}
 +\kappa\big(|h_{10}||\xi_{T_1}-\xi_{T_2}|+|h_{12}|\big).
\end{equation}

Since $\partial_\xi\nabla_x\phi^L(z_Q,\xi)=I+O(\kappa)$ and
$c_{1,n},c_{2,m}\sim 1$, the spatial components of \eqref{freq-sum}
and condition~\eqref{cond:matching} give
\begin{equation}\label{eq:preceding-1}
|\xi_{S_1}-\xi_{S_2}|\lesssim |\xi_{T_1}-\xi_{T_2}|+R^{-1/2}.
\end{equation}
To estimate $e_1\cdot(\xi_{T_1}-\xi_{T_2})$, we take the inner
product of $(e_1,-1)$ with the difference of the two sums of phase
gradients in \eqref{freq-sum} corresponding to $(T_1,S_1)$ and
$(T_2,S_2)$.
Indeed, by \eqref{common:phase},
\[
 \nabla_\xi\big((e_1,-1)\cdot\nabla_z\phi^L(z_Q,\xi)\big)
 =\begin{cases}
 e_1+O(\kappa) & \text{on the first cap},\\
 O(\kappa) & \text{on the second cap}.
 \end{cases}
\]
Thus the second cap contributes at most $O(\kappa|\xi_{S_1}-\xi_{S_2}|)$.
Using condition~\eqref{cond:matching} and \eqref{eq:preceding-1}, we obtain
\begin{equation}\label{projection}
 \big|e_1\cdot(\xi_{T_1}-\xi_{T_2})\big|
 \lesssim R^{-1/2}+\kappa|\xi_{T_1}-\xi_{T_2}|.
\end{equation}

Taking the component along $e_1$ in \eqref{cross-diff} and using
\eqref{projection} with $|h_{10}|\lesssim R$ gives
\[
 |h_{12}|\lesssim R^{1/2+\delta}
 +\kappa\big(|h_{10}||\xi_{T_1}-\xi_{T_2}|+|h_{12}|\big).
\]
By \eqref{cross-diff}, the same bound holds for
$|h_{10}||\xi_{T_1}-\xi_{T_2}|$. Combining the above estimates, we obtain
\begin{align*}
 |h_{12}|+|h_{10}||\xi_{T_1}-\xi_{T_2}|
 &\leq CR^{1/2+\delta}
 +C\kappa\big(|h_{12}|+|h_{10}||\xi_{T_1}-\xi_{T_2}|\big).
\end{align*}
Taking $\kappa$ sufficiently small so that $C\kappa\leq1/2$
and absorbing the last term into the left hand side, we have
\[
 |h_{12}|+|h_{10}||\xi_{T_1}-\xi_{T_2}|
 \lesssim R^{1/2+\delta}.
\]
The bound for $|z_{Q_1}-z_{Q_2}|$ along $S_0$ and \eqref{separation} now give
\[
 |z_{Q_1}-z_{Q_2}|\lesssim R^{1/2+\delta},\quad
 |\xi_{T_1}-\xi_{T_2}|\lesssim R^{-1/2+2\delta}.
\]
Fix one such triple and let $z_1$ be the center of the corresponding
cube. By the above estimate, the center $z_2$ of the cube
corresponding to any other such triple satisfies
$|z_1-z_2|\lesssim R^{1/2+\delta}$.
Since the centers of distinct cubes are separated by a distance
at least $cR^{1/2}$, the number of possible choices of $z_2$
is at most $O(R^{(d-1)\delta})$. 
For fixed $T$, the spatial coordinates of
\eqref{freq-sum} and \eqref{common:phase} give $|\xi_S-\xi_{S'}|\lesssim R^{-1/2}$
for any two admissible $S,S'$. 

The $R^{1/2}$-spacing of $v_T$ in \eqref{thick-tube} gives
\begin{equation}\label{wp-lattice-count}
 \bigl|\{T\in\mathbb T_i[Q]:\xi_T=\operatorname{center}(\theta)\}\bigr|
 \lesssim R^{(d-2)\delta}.
\end{equation}
Thus, \eqref{wp-lattice-count} leaves
$O(R^{(d-2)\delta})$ choices of $S$. Counting $Q'$, $\xi_T$, $v_T$ and $S$
in turn gives
\[
 A(S_0)\lesssim
 \underbrace{R^{(d-1)\delta}}_{Q'}
 \underbrace{R^{2(d-2)\delta}}_{\xi_T}
 \underbrace{R^{(d-2)\delta}}_{v_T}
 \underbrace{R^{(d-2)\delta}}_{S}.
\]
This proves \eqref{crossing}. Then \eqref{double-incidence} implies that
      \begin{equation}\label{count}
      \sum_{(T,S)\in\mathcal P(\zeta)}\mu_2(\mathbb Q[T])
      \lesssim R^{C_d\delta}\sum_{S_0\in\mathbb T_2}|\vec b_{S_0}|^2 .
      \end{equation}

      Summing the remaining factor in \eqref{weighted-cs} over $n,m$ and $Q$ gives
      \begin{equation}\label{mass-cancellation}
      \sum_{Q\in\mathbb Q_B}\sum_{n,m}
      \sum_{(T,S)\in\mathbb U_1[Q]\times\mathbb T_2[Q]}
      \frac{|b_{T,n}b_{S,m}|^2}{\mu_2(\mathbb Q[T])}
      =\sum_{\substack{T\in\mathbb T_1^{\nsim}[B]\\\mu_2(\mathbb Q[T])>0}}
      |\vec b_T|^2\frac{\mu_2(\mathbb Q_B\cap\mathbb Q[T])}{\mu_2(\mathbb Q[T])}
      \leq\sum_{T\in\mathbb T_1}|\vec b_T|^2.
      \end{equation}
      This together with \eqref{weighted-cs} and \eqref{count} proves \eqref{bi-bound}.
\end{proof}

\subsection{From incidences to the wave packet estimate}
\begin{lemma}\label{lem:far}
For $B\in\mathbb B$ and any $\mathbb U_i\subseteq\mathbb T_i$,
\begin{equation}\label{far-goal}
 \int_B\prod_{i=1}^2|\vec F_i(\mathbb U_i)|^2\,dz
 \lesssim_\delta R^{-\frac{d-3}{2}}
 \sum_{Q\in\mathbb Q_B}\mathcal{BI}_Q(\mathbb U_1,\mathbb U_2)
 +R^{-d-1}\prod_{i=1}^2\Big(\sum_{T\in\mathbb U_i}|\vec b_T|^2\Big).
\end{equation}
\end{lemma}

\begin{proof}
      Since $B=\bigsqcup_{Q\in\mathbb Q_B}Q$, we have
      \[
      \int_B\prod_{i=1}^2|\vec F_i(\mathbb U_i)|^2\,dz
      =
      \sum_{Q\in\mathbb Q_B}
      \int_Q\prod_{i=1}^2|\vec F_i(\mathbb U_i)|^2\,dz.
      \]
      For fix $Q$, we set $\mathbb V_i=\mathbb U_i\setminus\mathbb U_i[Q]$. Then $\vec F_i(\mathbb U_i)=\vec F_i(\mathbb U_i[Q])+
      \vec F_i(\mathbb V_i[Q])$. It follows that
      \[
      \begin{aligned}
      \int_B\prod_{i=1}^2|\vec F_i(\mathbb U_i)|^2\,dz
      &\lesssim
      \underbrace{\sum_{Q\in\mathbb Q_B}
      \int_Q|\vec F_1(\mathbb U_1[Q])|^2
      |\vec F_2(\mathbb U_2[Q])|^2\,dz}_{\mathrm I}\\
      &\quad+
      \underbrace{\sum_{Q\in\mathbb Q_B}
      \int_Q|\vec F_1(\mathbb V_1[Q])|^2
      |\vec F_2(\mathbb U_2[Q])|^2\,dz}_{\mathrm{II}}\\
      &\quad+
      \underbrace{\sum_{Q\in\mathbb Q_B}
      \int_Q|\vec F_1(\mathbb U_1[Q])|^2
      |\vec F_2(\mathbb V_2[Q])|^2\,dz}_{\mathrm{III}}\\
      &\quad+
      \underbrace{\sum_{Q\in\mathbb Q_B}
      \int_Q|\vec F_1(\mathbb V_1[Q])|^2
      |\vec F_2(\mathbb V_2[Q])|^2\,dz}_{\mathrm{IV}}.
      \end{aligned}
      \]

      Fix $Q\in\mathbb Q_B$, it suffices to
      consider the wave packets whose thickened tubes contain $z_Q$, since the
      remaining packets contribute only to the error term in \eqref{far-goal}.
      To see this, we first estimate
      the contribution of $\mathbb V_i=\mathbb U_i\setminus\mathbb U_i[Q]$.
      For $T\in\mathbb V_i$ and $z\in Q$, \eqref{G-diff} and \eqref{thick-tube} give
      \[
      |G(z,\xi_T)-v_T|\sim |G(z_Q,\xi_T)-v_T|>4\sqrt d\,R^{1/2+\delta}.
      \]
      Thus, \eqref{wp-decay} implies that
      \[
      \sup_{z\in Q}|\psi_{T,n}(z)|^2
      \lesssim_N
      R^{-\frac{d-2}{2}}
      \left(1+\frac{|G(z_Q,\xi_T)-v_T|}{R^{1/2}}\right)^{-2N}.
      \]
      For fixed $\xi_T=\xi$, we write $k=R^{-1/2}v_T\in\mathbb Z^{d-2}$. Each annulus $\{k:2^jR^\delta\leq |k-R^{-1/2}G(z_Q,\xi)|<2^{j+1}R^\delta\}$ contains at most
      $O((2^jR^\delta)^{d-2})$ lattice points. Thus,
      for $N>d$,
      \[
      \sum_{\substack{T\in\mathbb V_i\\ \xi_T=\xi}}\sup_{z\in Q}|\psi_{T,n}(z)|^2
      \lesssim_N R^{-(d-2)/2}\sum_{j\geq0}(2^jR^\delta)^{d-2-2N}
      \lesssim_N R^{-(d-2)/2}R^{-\delta(2N-d+2)}.
      \]
      Summing over the $O(R^{(d-2)/2})$ frequency centers $\{\xi_T\}$ and choosing
      $N$ so that $\delta(2N-d+2)\geq 2d$, we obtain uniformly in $n$
      \[
      \sum_{T\in\mathbb V_i}\sup_{z\in Q}|\psi_{T,n}(z)|^2\lesssim_\delta R^{-2d}.
      \]
      Cauchy--Schwarz in $T$ for each $n$ now gives
      \begin{equation}\label{wp-tail}
      \begin{aligned}
      \sup_{z\in Q}|\vec F_i(\mathbb V_i)(z)|^2
      &\leq \sum_n\Big(\sum_{T\in\mathbb V_i}|b_{T,n}|^2\Big)
                  \Big(\sum_{T\in\mathbb V_i}\sup_{z\in Q}|\psi_{T,n}(z)|^2\Big)\lesssim_\delta R^{-2d}\sum_{T\in\mathbb U_i}|\vec b_T|^2.
      \end{aligned}
      \end{equation}
      Using \eqref{wp-subset} for the other factor, integrating over $Q$ and
      summing over $Q\in\mathbb Q_B$ gives the error in \eqref{far-goal}:
      \[
      \begin{aligned}
      \mathrm{II}+\mathrm{III}+\mathrm{IV}
      &\lesssim_\delta
      \sum_{Q\in\mathbb Q_B}|Q|R^{-2d}
      \prod_{i=1}^2\sum_{T\in\mathbb U_i}|\vec b_T|^2
      \lesssim_\delta R^{-d-1}
      \prod_{i=1}^2\sum_{T\in\mathbb U_i}|\vec b_T|^2.
      \end{aligned}
      \]

      \bigskip
      It remains to prove
      \[I=\int_Q\prod_{i=1}^2
      |\vec F_i(\mathbb U_i[Q])|^2\,dz
      \lesssim
      R^{-\frac{d-3}{2}}
      \mathcal{BI}_Q(\mathbb U_1,\mathbb U_2).
      \]
      By definition, we have
      \[
      \begin{aligned}
      \int_Q\prod_{i=1}^2
      |\vec F_i(\mathbb U_i[Q])|^2\,dz
      &=\sum_{n,m}\int_Q
      \Big|\sum_{T\in\mathbb U_1[Q]}b_{T,n}\psi_{T,n}\Big|^2
      \Big|\sum_{S\in\mathbb U_2[Q]}b_{S,m}\psi_{S,m}\Big|^2dz\\
      &=\sum_{n,m}\int_Q
      \Big|
      \sum_{\substack{T\in\mathbb U_1[Q]\\S\in\mathbb U_2[Q]}}
      b_{T,n}b_{S,m}\psi_{T,n}\psi_{S,m}
      \Big|^2dz\\
      &=\sum_{n,m}\sum_{T,S,T',S'}b_{T,n}b_{S,m}
      \overline{b_{T',n}b_{S',m}}\int_Q
      \psi_{T,n}\psi_{S,m}
      \overline{\psi_{T',n}\psi_{S',m}}\,dz.
      \end{aligned}
      \]
      Fix $n,m$ and then take $(T,S),(T',S')\in\mathbb U_1[Q]\times\mathbb U_2[Q]$. For a smooth cutoff $\chi_Q\geq\mathbf1_Q$ supported in $2Q$ with $|\partial^\alpha\chi_Q|\lesssim R^{-|\alpha|/2}$ we have
      \begin{equation}\label{packet-inner}
      \Big|\int\chi_Q\psi_{T,n}\psi_{S,m}
            \overline{\psi_{T',n}\psi_{S',m}}\,dz\Big|
      \lesssim R^{-\frac{d-3}{2}}
      (1+R^{1/2}|\zeta_{T,S}(z_Q)-\zeta_{T',S'}(z_Q)|)^{-N}.
      \end{equation}
      Indeed, by \eqref{wp-decay} we know that $\psi_{T,n}(z)$ is of the form $e^{ic_{1,n}\phi^L(z,\xi_T)}
      A_{T,n}(z)$ with $A_{T,n}(z)$ satisfies
      \[
      |\partial_z^\alpha A_{T,n}(z)|
      \lesssim
      R^{-\frac{d-2}{4}-\frac{|\alpha|}{2}}.
      \]
      Then it follows that
      \[\psi_{T,n}(z)\psi_{S,m}(z)
      =e^{i\Phi_{T,S}(z)}
      A_{T,n}(z)A_{S,m}(z),
      \]
      where $\Phi_{T,S}(z)=c_{1,n}\phi^L(z,\xi_T)+c_{2,m}\phi^L(z,\xi_S)$. Therefore, $\nabla_z\Phi_{T,S}(z_Q)=\zeta_{T,S}(z_Q)$. Write $z=z_Q+R^{1/2}w$, Taylor's formula at $w=0$ gives 
      \[
      \begin{aligned}
      \Phi_{T,S}(z_Q+R^{1/2}w)
      ={}&\Phi_{T,S}(z_Q)+R^{1/2}w\cdot\zeta_{T,S}(z_Q)+\cdots
      \end{aligned}
      \]
      Thus,
      \[
      \psi_{T,n}(z_Q+R^{1/2}w)
      \psi_{S,m}(z_Q+R^{1/2}w)
      =
      e^{iR^{1/2}w\cdot\zeta_{T,S}(z_Q)}
      A_{T,S}(w),
      \]
      with $|\partial_w^\alpha A_{T,S}(w)|\lesssim_\alpha R^{-\frac{d-2}{2}}$. Set $\Delta\zeta=\zeta_{T,S}(z_Q)-\zeta_{T',S'}(z_Q)$ then we have
      \[
      \begin{aligned}
      \int\chi_Q\psi_{T,n}\psi_{S,m}
      \overline{\psi_{T',n}\psi_{S',m}}\,dz
      &=
      R^{\frac{d-1}{2}}
      \int e^{iR^{1/2}w\cdot\Delta\zeta}
      \chi_Q(z_Q+R^{1/2}w)
      A_{T,S}(w)\overline{A_{T',S'}(w)}\,dw.
      \end{aligned}
      \]
      Integration by parts now gives \eqref{packet-inner}.

      Partition frequency space into half-open cubes $\omega$ of diameter
      $R^{-1/2}$ with centers $\zeta_\omega$. Put
      \[
      a_\omega
      =\sum_{(T,S)\in\mathcal P_\omega}
      |b_{T,n}b_{S,m}|,
      \]
      where $\mathcal P_\omega=\left\{(T,S)\in\mathbb U_1[Q]\times\mathbb U_2[Q]:\zeta_{T,S}(z_Q)\in\omega\right\}$.
      Expanding the square against $\chi_Q$ and grouping the pairs by $\omega,\omega'$ gives
      \[
      \begin{aligned}
      \int_Q
      \left|\sum_{T,S}
      b_{T,n}b_{S,m}\psi_{T,n}\psi_{S,m}\right|^2dz
      &\lesssim R^{-\frac{d-3}{2}}
      \sum_{T,S,T',S'}
      \frac{|b_{T,n}b_{S,m}b_{T',n}b_{S',m}|}
      {(1+R^{1/2}|\zeta_{T,S}-\zeta_{T',S'}|)^N}\\
      &\lesssim R^{-\frac{d-3}{2}}
      \sum_{\omega,\omega'}
      \frac{a_\omega a_{\omega'}}
      {(1+R^{1/2}|\zeta_\omega-\zeta_{\omega'}|)^N}.
            \end{aligned}
      \]
      Thus \eqref{packet-inner} and Schur's test give
      \begin{equation}\label{orthogonal}
      \begin{aligned}
      &\sum_{n,m}\int_Q
      \Big|\sum_{(T,S)\in\mathbb U_1[Q]\times\mathbb U_2[Q]}
      b_{T,n}b_{S,m}\psi_{T,n}\psi_{S,m}\Big|^2\,dz\\
      &\qquad\lesssim R^{-\frac{d-3}{2}}\sum_{n,m}\sum_\omega a_\omega(Q,n,m)^2
      \leq R^{-\frac{d-3}{2}}\mathcal{BI}_Q(\mathbb U_1,\mathbb U_2).
      \end{aligned}
      \end{equation}
      Summing over $Q\in\mathbb Q_B$ proves \eqref{far-goal}.
\end{proof}

\begin{proof}[Proof of Proposition~\ref{prop:packet-inductive}]
      Apply Lemma~\ref{lem:incidences} to $(\mathbb T_1,\mathbb T_2)$ and
      $(\mathbb T_2,\mathbb T_1)$ separately. Put
      $\mathbb T_i^{\sim}[B]=\{T\in\mathbb T_i:T\sim B\}$ and we split $\vec F_i(\mathbb T_i)=\vec F_i(\mathbb T_i^{\sim}[B])+\vec F_i(\mathbb T_i^{\nsim}[B])$ for $i=1,2$. Then we have
      \[
      \begin{aligned}
      \vec F_1(\mathbb T_1)\otimes\vec F_2(\mathbb T_2)
      ={}&\underbrace{
      \vec F_1(\mathbb T_1^{\sim}[B])
      \otimes\vec F_2(\mathbb T_2^{\sim}[B])
      }_{\text{Local term}}\\
      &+\underbrace{
      \vec F_1(\mathbb T_1^{\nsim}[B])
      \otimes\vec F_2(\mathbb T_2)
      }_{\text{Global term I}}\\
      &+\underbrace{
      \vec F_1(\mathbb T_1^{\sim}[B])
      \otimes\vec F_2(\mathbb T_2^{\nsim}[B])
      }_{\text{Global term II}}.
      \end{aligned}
      \]
      Use the triangle inequality in $\ell^2_{n,m}$ for the tensor product $\vec F_1(\mathbb T_1)\otimes\vec F_2(\mathbb T_2)$ and then in $L^{p_0}$ to obtain
      \[
      \begin{aligned}
      \big\|\,|\vec F_1(\mathbb T_1)|\,|\vec F_2(\mathbb T_2)|\,\big\|_{L^{p_0}(B)}
      \leq{}&
      \big\|\,|\vec F_1(\mathbb T_1^{\sim}[B])|\,
      |\vec F_2(\mathbb T_2^{\sim}[B])|\,\big\|_{L^{p_0}(B)}\\
      &+\big\|\,|\vec F_1(\mathbb T_1^{\nsim}[B])|\,
      |\vec F_2(\mathbb T_2)|\,\big\|_{L^{p_0}(B)}\\
      &+\big\|\,|\vec F_1(\mathbb T_1^{\sim}[B])|\,
      |\vec F_2(\mathbb T_2^{\nsim}[B])|\,\big\|_{L^{p_0}(B)}.
      \end{aligned}
      \]

\emph{Local term.} Since $\ell(B)\leq R^{1-\delta}$, \eqref{induct}, \eqref{wp-parseval} and Cauchy--Schwarz in $B$ give
\begin{equation}\label{induction-near}
 \sum_{B\in\mathbb B}
 \Big\|\prod_{i=1}^2|\vec F_i(\mathbb T_i^{\sim}[B])|\Big\|_{L^{p_0}(B)}\lesssim R^{(1-\delta)a}
 \prod_{i=1}^2\Big(\sum_{B\in\mathbb B}
 \sum_{T\in\mathbb T_i^{\sim}[B]}|\vec b_T|^2\Big)^{1/2}
 \lesssim R^{(1-\delta)a}
 \prod_{i=1}^2\Big(\sum_{T\in\mathbb T_i}|\vec b_T|^2\Big)^{1/2},
\end{equation}
where the last inequality uses \eqref{few-B}.

\emph{Global terms.}
Interchanging the families if necessary, take
$\mathbb U_1=\mathbb T_1^{\nsim}[B]$ and any $\mathbb U_2\subseteq\mathbb T_2$.
Cauchy--Schwarz in $x$ and \eqref{wp-subset}, integrated over the
$s$-projection of $B$, give
\begin{equation}\label{global-l1}
 \Big\|\prod_{i=1}^2|\vec F_i(\mathbb U_i)|\Big\|_{L^1(B)}
 \lesssim R\prod_{i=1}^2\Big(\sum_{T\in\mathbb T_i}|\vec b_T|^2\Big)^{1/2}.
\end{equation}
Lemma~\ref{lem:far} and \eqref{bi-bound} yield
\begin{equation}\label{global-l2}
 \Big\|\prod_{i=1}^2|\vec F_i(\mathbb U_i)|\Big\|_{L^2(B)}
 \lesssim R^{-\frac{d-3}{4}+C_d\delta}
 \prod_{i=1}^2\Big(\sum_{T\in\mathbb T_i}|\vec b_T|^2\Big)^{1/2}.
\end{equation}
Interpolating \eqref{global-l1} and \eqref{global-l2} costs only
$R^{C_d\delta}$. Summing over $|\mathbb B|\lesssim R^{(d-1)\delta}$ cubes and adding
\eqref{induction-near} proves \eqref{packet-improve} after increasing $C_d$.
\end{proof}

\end{document}

%% file: central-curve.tex
\begin{tikzpicture}[x=1pt,y=-1pt,inner sep=0pt,outer sep=0pt,>=stealth,
  line cap=round,line join=round,font=\fontsize{14.4}{17}\selectfont,
  heading/.style={anchor=west,font=\sffamily\bfseries\fontsize{14.4}{17}\selectfont},
  axis/.style={draw=guide,line width=.8pt,->},
  dashed guide/.style={draw=guide,line width=.75pt,dash pattern=on 2pt off 3pt},
  second pair/.style={dash pattern=on 5pt off 3.5pt}]
\definecolor{ink}{HTML}{182F43}
\definecolor{guide}{HTML}{8096A4}
\definecolor{first}{HTML}{006D77}
\definecolor{second}{HTML}{B54610}
\definecolor{shared}{HTML}{4B5471}
\definecolor{offset}{HTML}{6345A1}
\tikzset{every node/.style={text=ink}}
\draw[guide!40,line width=.7pt] (427,0)--(427,300);
\node[heading] at (0,9) {(a)\quad Tube intersections};
\node[heading] at (445,9) {(b)\quad Displacement at time $s$};

\begin{scope}[yshift=-8pt,yscale=.75]
 \draw[axis] (15,320)--(15,34) node[left=4pt] {$x$};
 \draw[axis] (15,320)--(411,320) node[below=3pt] {$s$};
 \coordinate (Q) at (105,175);
 \coordinate (Q1) at (307,145);
 \coordinate (Q2) at (346,193);
 \def\Tone{(37,169) .. controls (63,169) and (78,173) .. (Q)
   .. controls (187,181) and (258,149) .. (Q1)
   .. controls (346,142) and (376,143) .. (401,141)}
 \def\Ttwo{(37,156) .. controls (60,162) and (83,169) .. (Q)
   .. controls (205,202) and (251,184) .. (Q2)
   .. controls (371,195.4) and (388,201) .. (401,204)}
 \def\Sone{(39,53) .. controls (55,95) and (81,133) .. (Q)
   .. controls (129,217) and (154,247) .. (173,301)}
 \def\Stwo{(22,77) .. controls (47,117) and (74,147) .. (Q)
   .. controls (136,203) and (194,246) .. (222,301)}
 \def\Szero{(237,46) .. controls (260,85) and (280,111) .. (Q1)
   .. controls (320.5,162) and (331,176) .. (Q2)
   .. controls (370,220.2) and (392,258) .. (401,292)}
 \foreach \curve/\shade in {\Tone/first,\Ttwo/second,\Sone/first,\Stwo/second,\Szero/shared}
   \draw[\shade,opacity=.14,line width=12pt] \curve;
 \draw[first,line width=1.8pt] \Tone \Sone;
 \draw[second,second pair,line width=1.8pt] \Ttwo \Stwo;
 \draw[shared,line width=1.9pt] \Szero;
 \foreach \point in {Q,Q1,Q2}{
   \draw[ink,line width=1pt,fill=white,fill opacity=.55]
     ([shift={(-6pt,-8pt)}]\point) rectangle ([shift={(6pt,8pt)}]\point);
   \fill[ink] (\point) circle[radius=2.7pt];
 }
 \node at (85,201) {$z_Q$};
 \node at (329,117) {$z_{Q_1}$};
 \node at (326,220) {$z_{Q_2}$};
 \node[text=first] at (387,114) {$T_1$};
 \node[text=second] at (397,174) {$T_2$};
 \node[text=first] at (55,43) {$S_1$};
 \node[text=second] at (27,58) {$S_2$};
 \node[text=shared] at (255,39) {$S_0$};
 \draw[dashed guide] (105,157)--(105,85) (307,125)--(307,85);
 \draw[ink!80,<->,line width=.8pt] (105,90)--(307,90);
 \node at (181,67) {$|h_{10}|=|s_{Q_1}-s_Q|$};
 \draw[first!18,line width=12pt] (266,261)--(304,261);
 \draw[first,line width=1.8pt] (266,261)--(304,261);
 \draw[ink,line width=.6pt] (282,268)--(282,289)--(302,289);
 \node[anchor=west] at (315,261) {$\gamma_{\xi_T,v_T}^L$};
 \node[anchor=west] at (315,289) {$R^\delta T$};
\end{scope}
\node at (209,271) {$z_Q\in R^\delta T_i\cap R^\delta S_i,\qquad i=1,2$};
\node at (209,294) {$z_{Q_i}\in R^\delta T_i\cap R^\delta S_0,\qquad |z_{Q_i}-z_Q|\geq R^{1-\delta}$};

\draw[axis] (459,248)--(459,34) node[left=4pt] {$x$};
\draw[axis] (459,248)--(697,248) node[below=3pt] {$s$};
\coordinate (base) at (494,166);
\coordinate (ref) at (617,189);
\coordinate (w) at (617,78);
\draw[dashed guide] (ref)--(617,248);
\draw[first,line width=2pt] (469,156) .. controls (483,159) and (486,163) .. (base)
  .. controls (552,188) and (567,204) .. (ref)
  .. controls (641,181.8) and (669,155) .. (689,147);
\draw[offset,->,line width=1.6pt] (ref)--(617,83);
\foreach \point/\shade in {base/ink,ref/first,w/offset}
  \filldraw[fill=\shade,draw=white,line width=.9pt] (\point) circle[radius=3.4pt];
\node at (494,147) {$z_Q$};
\node[text=first] at (547,211) {$\gamma_{\xi,v}^L$};
\node[text=first,anchor=west] at (624,201) {$\gamma_{\xi,v}^L(s)$};
\node[text=offset] at (617,59) {$w=(x,s)$};
\node[text=offset,anchor=east] at (605,127) {$x-x_{\xi,v}^L(s)$};
\node at (578,271) {$v=G(z_Q,\xi)$};
\node[text=offset] at (578,294) {$|H(w,\xi)|\sim |x-x_{\xi,v}^L(s)|$};
\end{tikzpicture}%